\documentclass[a4paper, reqno, twoside, 10pt]{amsart}

\usepackage{amsmath,amssymb,amscd,mathtools}
\usepackage{booktabs,mathrsfs,array}
\usepackage{enumitem}
\usepackage[T1]{fontenc}
\usepackage{microtype}
\usepackage{newtxtext,newtxmath}
\usepackage{helvet}% selects Helvetica as sans-serif font
\usepackage{courier}% selects Courier as typewriter font

\usepackage[hidelinks]{hyperref}

\newtheorem{theorem}{Theorem}[section]
\newtheorem{maintheorem}{Theorem}

\newtheorem{lemma}[theorem]{Lemma}
\newtheorem*{lemma*}{Lemma}
\newtheorem{proposition}[theorem]{Proposition}
\newtheorem*{proposition*}{Proposition}
\newtheorem{corollary}[theorem]{Corollary}

\newtheorem*{conjecture*}{Conjecture}

\theoremstyle{definition}

\newtheorem*{definition*}{Definition}

\newtheorem*{remark*}{Remark}

\numberwithin{equation}{section}

\DeclareMathOperator{\Hom}{Hom}
\DeclareMathOperator{\Ext}{Ext}

\DeclareMathOperator{\id}{id}

\DeclareMathOperator{\Supp}{Supp}
\DeclareMathOperator{\rank}{rank}
\DeclareMathOperator{\Aut}{Aut}

\hypersetup{pdftitle={Smoothing components of cusp singularities}, pdfauthor={Heesang Park and Dongsoo Shin}, pdfsubject={Deformations of cusp singularities and periods of anticanonical pairs}, pdfkeywords={cusp singularities, smoothing components, anticanonical pairs, Milnor fibers, rational double points, period maps}}

\begin{document}
\title[Smoothing components of cusp singularities]{Smoothing components of cusp singularities}

\author[H. Park]{Heesang Park}

\address{Department of Mathematics, Konkuk University, Seoul, Republic of Korea}

\email{HeesangPark@konkuk.ac.kr}

\author[D. Shin]{Dongsoo Shin}

\address{Department of Mathematics, Chungnam National University, Daejeon, Republic of Korea}

\email{dsshin@cnu.ac.kr}



\begin{abstract}
We classify the smoothing components of a cusp singularity \((V,0)\) lying over a given deformation type of labeled Looijenga pairs and describe their geometry and topology. We prove that any two smoothing components corresponding to the same deformation type of oriented Looijenga pairs are isomorphic via an automorphism of the semi-universal deformation space of \((V,0)\). Every configuration of rational double points realized on a nearby fiber over one such component is realized on a nearby fiber over every component of that type.

Suppose now that the dual cycle has at least four components. Let \((Y,D)\) be a labeled Looijenga pair arising from a smoothing of \((V,0)\), and let \(\sigma\) be its deformation type. Let \(R \subset \operatorname{Pic}Y\) be the sublattice generated by the classes of the components of \(D\). Fix a point \(p_i\) in the smooth locus of \(D\) on each component \(D_i\). The extended period \(\Phi\) restricts to a fixed character \(\eta\) on \(R\). We prove that its restriction to the saturation \(R^{\mathrm{sat}}\) of \(R\) gives a bijection between the smoothing components of type \(\sigma\) and the extensions of \(\eta\) to \(R^{\mathrm{sat}}\). The number of these components equals \([R^{\mathrm{sat}}:R]\), which is also the order of the first homology group of the Milnor fiber. The corresponding Milnor fibers are diffeomorphic. After identifying their boundaries with the link of \((V,0)\) by a common trivialization, we distinguish the components by the kernels of the inclusion-induced maps on first homology.

For each extension of \(\eta\) to \(R^{\mathrm{sat}}\), let \(C\) be the corresponding smoothing component. After passage to the quotient by changes of marking, the extended period map identifies the discriminant complement in \(C\) near the origin with the analytic quotient \(\mathcal{D}_H^\circ/(\Lambda \rtimes \Gamma)\). Here \(\Lambda = R^\perp \subset \operatorname{Pic}Y\), \(\Gamma\) is the monodromy group on the Picard lattice of the compactified fiber, and \(\mathcal{D}_H^\circ\) is obtained by removing the affine root hyperplanes from a region of sufficiently large height in a tube domain. We show that \(\Lambda \rtimes \Gamma\) is also the monodromy group on the second homology of the Milnor fiber and determine its action explicitly.
\end{abstract}

\maketitle

\section{Introduction}\label{sec:introduction}

Let \((V,0)\) be a cusp singularity over \(\mathbb{C}\) with semi-universal deformation space \(B\). A \emph{smoothing component} of \((V,0)\) is an irreducible component of \(B_{\mathrm{red}}\) at \(0\) whose general fiber is smooth. Looijenga's compactification associates to each smoothing component the deformation type of a Looijenga pair. This correspondence need not be injective. Given a deformation type of Looijenga pairs, we study how the corresponding smoothing components are related, how many there are, and to what extent their geometry and topology are determined by the Looijenga pairs.

Let \(D\) be the exceptional cycle of the minimal resolution of the dual cusp. Looijenga~\cite{Loo} proved that if \((V,0)\) is smoothable, then \(D\) occurs as an anticanonical divisor on a smooth rational surface \(Y\). Such a pair \((Y,D)\) is called a \emph{Looijenga pair}. Looijenga conjectured that the existence of such a pair implies that \((V,0)\) is smoothable. Friedman and Miranda~\cite[Theorem~(2.5)]{FM} characterized smoothability in terms of Type~III anticanonical pairs. Gross, Hacking and Keel~\cite[Theorem~0.5]{Mirror} proved Looijenga's conjecture by mirror symmetry, and Engel~\cite[Theorem~2.3]{Engel} gave an independent proof using integral-affine geometry.

Suppose that \((V,0)\) is smoothable. For each smoothing component \(C\), let \([(Y,D)]\) denote the deformation type of the associated pair. Engel and Friedman~\cite[Theorem~0.2 and the paragraph following it]{EF} proved that the map
\[
 C \mapsto [(Y,D)]
\]
is surjective if one forgets the identification of the boundary with \(D\). They observed that a fiber of this map may contain several smoothing components and suggested that these components should be isomorphic.

Li~\cite[\S 2]{Li}, citing Conjecture~6.2.5 of Engel's thesis, discusses a conjectural bijection between isomorphism classes of smoothing components and deformation types of Looijenga pairs with boundary \(D\).

We study the fibers of \(C \mapsto [(Y,D)]\) on the set of individual smoothing components. We prove that two such components are isomorphic if their associated pairs are deformation equivalent as oriented pairs (Theorem~\ref{main:iso}). When \(D\) has at least four components, we count the smoothing components corresponding to each deformation type of labeled pairs and distinguish them using the inclusions of the link into their Milnor fibers (Theorem~\ref{main:count}). Under the same assumption on \(D\), we describe the discriminant complement near \(0\) on each smoothing component (Theorem~\ref{main:period}) and compute the monodromy on the second homology of its Milnor fiber.

\subsection{Isomorphisms of smoothing components}

Let \(d\) be the number of irreducible components of \(D\). Fix an orientation of its dual graph and label the components \(D_1,\ldots,D_d\) in cyclic order. Deformation equivalence of \emph{oriented} pairs allows cyclic permutations of the labels. For \emph{labeled} pairs we require that the orientation and each label be preserved.

Let \(P\) be the surface obtained by contracting the two cycles on the Inoue--Hirzebruch surface associated to \((V,0)\). The resulting singularities at \(p\) and \(e\) are \((V,0)\) and its dual, respectively. We may take \(B\) to be the subspace of the base of the universal deformation of \(P\) parametrizing deformations locally trivial at \(e\) (Section~\ref{sec:compact}). Thus every automorphism of \(P\) fixing \(p\) and \(e\) induces an automorphism of \(B\).

For a smoothing component \(C\), let \(C^s\) be the complement of the discriminant in \(C\). Resolving the singularity at \(e\) in the family over \(C^s\) gives a family of pairs with fixed boundary \(D\). Denote the pair over \(b \in C^s\) by \((Y_b,D)\). The \emph{labeled deformation type} of \(C\) is that of \((Y_b,D)\) for any \(b \in C^s\). Allowing cyclic permutations of the labels gives the \emph{oriented deformation type} of \(C\).

\begin{maintheorem}[Section~\ref{subsec:labeled} for \(d \le 3\) and Theorem~\ref{th:main} for \(d \ge 4\)]\label{main:iso}
If \(C_1\) and \(C_2\) have the same oriented deformation type, an automorphism of \(P\) fixing \(p\) and \(e\) induces an automorphism of \(B\) carrying \(C_1\) onto \(C_2\).
\end{maintheorem}

In particular, \(C_1\) and \(C_2\) are isomorphic at \(0\) with their reduced analytic structures. We make no normality assumption on either component. We do not address whether isomorphic smoothing components necessarily have the same oriented deformation type.

For \(d \le 5\), Looijenga~\cite{Loo} described the possible adjacencies to configurations of rational double points. For arbitrary \(d\), Engel and Friedman~\cite[Theorem~0.9 and Remark~0.10]{EF} gave a lattice criterion for such a configuration to occur on some smoothing component of a given deformation type. They conjectured that it then occurs on every component of that type. The automorphism in Theorem~\ref{main:iso} carries an arc realizing the configuration on \(C_1\) to an arc realizing it on \(C_2\), since it is induced by an automorphism of \(P\). This proves the conjecture for each oriented deformation type. For \(d \ge 4\) we also construct the arc directly on any prescribed component of that type (Corollary~\ref{co:adj}).

\subsection{Counting and distinguishing smoothing components}\label{subsec:count-intro}

We next ask how many distinct smoothing components give rise to a given deformation type and how to distinguish them when they are isomorphic. Consider the cusp for which the components of the dual cycle have self-intersections
\[
 (-3,-2,-2,-2,-2,-2,-2,-2).
\]
Simonetti~\cite[Theorem~3.2]{Sim} distinguished the two deformation types of Looijenga pairs with this boundary cycle by the fundamental group of \(Y\setminus D\). Each gives a single labeled deformation type (Lemma~\ref{le:octagon-types}). We prove that one type occurs on a single smoothing component and the other on two isomorphic components (Proposition~\ref{pr:octagon}). The latter two have diffeomorphic Milnor fibers. To distinguish them, we keep track of the inclusion of the link into each Milnor fiber. The two maps on first homology have different kernels, as shown in the table following Corollary~\ref{co:octagon-adj}.

For \(d \le 3\) the cusp is a hypersurface singularity and has a unique smoothing component (Section~\ref{subsec:labeled}). Throughout the rest of the introduction we assume \(d \ge 4\). Fix a deformation type \(\sigma\) of labeled Looijenga pairs arising from a smoothing of \((V,0)\), and denote by \(\mathcal{C}_\sigma\) the set of smoothing components of type \(\sigma\).

Choose a pair \((Y,D)\) of type \(\sigma\). Let \(L = \operatorname{Pic}Y\) with its intersection form and let \(R\) be the sublattice generated by the classes \([D_1],\ldots,[D_d]\). Write \(R^{\mathrm{sat}}\) for the saturation of \(R\) in \(L\) and put
\[
 R^{\mathrm{sat}} = L \cap R_{\mathbb{Q}},\quad I_\sigma = R^{\mathrm{sat}}/R.
\]
For \(C \in \mathcal{C}_\sigma\) let \(F_C\) be a Milnor fiber. Identify \(\partial F_C\) with the link \(M_V\) of \((V,0)\) by the boundary trivialization of Section~\ref{sec:compact}. Put
\[
 K_C = \ker\left(H_1(M_V,\mathbb{Z}) \to H_1(F_C,\mathbb{Z})\right).
\]

\begin{maintheorem}[Corollaries~\ref{co:count} and~\ref{co:kernel}]\label{main:count}
The set \(\mathcal{C}_\sigma\) is a torsor under \(\Hom(I_\sigma,\mathbb{C}^*)\), and for every \(C \in \mathcal{C}_\sigma\) we have
\[
 \#\mathcal{C}_\sigma = [R^{\mathrm{sat}}:R] = |H_1(F_C,\mathbb{Z})|.
\]
Two components \(C_1,C_2 \in \mathcal{C}_\sigma\) coincide if and only if \(K_{C_1} = K_{C_2}\).
\end{maintheorem}

Thus \(\mathcal{C}_\sigma\) consists of a single component if and only if \(R\) is primitive in \(L\). The Milnor fibers of all components of type \(\sigma\) are diffeomorphic by Theorem~\ref{th:main}. If \(C_1\) and \(C_2\) are distinct components of this type, however, no diffeomorphism \(F_{C_1} \to F_{C_2}\) induces the identity on \(H_1(M_V,\mathbb{Z})\) under the given boundary identifications. Corollary~\ref{co:kernel} describes all the subgroups that occur as \(K_C\).

For \(d \ge 4\), let \(k\) be the number of distinct labeled deformation types obtained from \(\sigma\) by cyclic permutations preserving the self-intersection numbers of the \(D_i\). There are \(k\cdot |I_\sigma|\) smoothing components of the corresponding oriented deformation type. Indeed, Lemma~\ref{le:rotate} realizes each such permutation by an automorphism of \(P\), and relabeling leaves the lattice \(R\) unchanged.

The total number of smoothing components is \(\sum_{\sigma \in \Sigma_V}|I_\sigma|\), where \(\Sigma_V\) is the set of labeled deformation types arising from smoothings of \((V,0)\).

\subsection{The extended period}

The extended period connects the count in Theorem~\ref{main:count} with the geometry of each smoothing component. Its restriction to \(R^{\mathrm{sat}}\) determines the component \(C \in \mathcal{C}_\sigma\). On each \(C\), the full extended period gives an analytic description of a covering of \(C^s\) near \(0\).

Put \(\Lambda = R^\perp \subset L\). The \emph{generic ample cone} of \((Y,D)\) is the ample cone of a very general deformation of the pair, viewed by parallel transport as a cone in \(L_{\mathbb{R}}\). For \(b \in C^s\), a \emph{marking} is an isometry \(m\colon L \to \operatorname{Pic}Y_b\) preserving the labeled boundary classes and the generic ample cone.

On each \(D_i\) fix a point \(p_i\) in the smooth locus of \(D\). For \(\ell \in L\) let \(A_b(\ell)\) be the line bundle of class \(m(\ell)\). Following Gross, Hacking and Keel~\cite[Definition~1.11(3)]{GHK}, we define the \emph{extended period} \(\Phi = \Phi_{b,m}\) by
\[
 \Phi(\ell) = A_b(\ell)^{-1}|_D \otimes \mathcal{O}_D\left(\sum_i(\ell,D_i)p_i\right) \in \operatorname{Pic}^0D \simeq \mathbb{C}^*.
\]
The orientation of \(D\) determines the last isomorphism. We specify our conventions in~\eqref{eq:Phi} and~\eqref{int}.

The product structure near \(D\) fixes the character \(\eta = \Phi|_R\). By Lemma~\ref{le:character}, the restriction \(\xi_C = \Phi|_{R^{\mathrm{sat}}}\) is independent of the marking and constant on \(C^s\). We prove in Theorem~\ref{th:full} that the map
\[
 \mathcal{C}_\sigma \to \{\xi \in \Hom(R^{\mathrm{sat}},\mathbb{C}^*):\xi|_R = \eta\},\quad C \mapsto \xi_C
\]
is a bijection. The characters of \(I_\sigma\) act simply transitively on these extensions by multiplication, giving the action in Theorem~\ref{main:count}.

For the dual cycle \((-3,-2,-2,-2,-2,-2,-2,-2)\) in Section~\ref{subsec:count-intro}, the two indices \([R^{\mathrm{sat}}:R]\) are one and two. In the second case let \(w \in R^{\mathrm{sat}}\) represent the nonzero class in \(I_\sigma\). The two isomorphic components correspond to the two choices of \(\xi_C(w)\), the square roots of \(\eta(2w)\). We compute their kernels \(K_C\) in Section~\ref{sec:octagon}.

\subsection{The discriminant complement and monodromy}

We now turn to the geometry and topology of an individual smoothing component. Fixing \(C \in \mathcal{C}_\sigma\) amounts to fixing the character \(\xi_C\) on \(R^{\mathrm{sat}}\). We study how the extended period \(\Phi_{b,m}\) varies subject to this restriction. This gives an analytic description of \(C^s\) near \(0\) and identifies the group acting on the period domain with the image of monodromy on \(H_2(F_C,\mathbb{Z})\).

The restriction \(q = \Phi|_\Lambda\) is independent of the points \(p_i\). For a local choice of marking it gives local coordinates on \(C^s\) near \(0\) (Lemma~\ref{le:torelli}). In the example of Section~\ref{subsec:count-intro}, there are distinct pairs \((b,m)\) on the same component with the same period \(q\). For periods in the region defined below, we compute the number of such pairs in Corollary~\ref{co:degree}. The full extended period determines both \(b\) and \(m\) near \(0\), even as \(b\) ranges over the discriminant complements of all components of type \(\sigma\) (Proposition~\ref{pr:separation}).

Hacking and Keating~\cite[Conjecture~1.7 and Remark~1.8]{HK} conjectured that \(C^s\) is isomorphic to a quotient of the complement of an affine hyperplane arrangement in a tube domain. They attribute the case \(d \le 5\) to Looijenga~\cite{Loo}. We give an analytic description of \(C^s\) near \(0\) by imposing a lower bound on the height in this tube domain (Theorem~\ref{main:period}).

Write \(\mathcal{A}_{\mathrm{gen}}\) for the generic ample cone of \((Y,D)\) and take its closure in the component of the positive cone containing it. Put
\[
 \mathcal{K} = \operatorname{int}_{\Lambda_{\mathbb{R}}}(\overline{\mathcal{A}}_{\mathrm{gen}} \cap \Lambda_{\mathbb{R}}).
\]
A \emph{root} of the pair is a class \(\alpha \in \Lambda\) of square \(-2\) represented, after parallel transport to some deformation of the pair, by a smooth rational curve disjoint from the boundary. Let \(\mathcal{R}\) be the set of roots. Writing \(q(a) = e^{2\pi i(z,a)}\) for \(a \in \Lambda\) and \(z \in \Lambda_{\mathbb{C}}\), we have \(q(\alpha) = 1\) if and only if \((z,\alpha) \in \mathbb{Z}\). Put
\[
 \mathcal{D}^o = (\Lambda_{\mathbb{R}}+i\mathcal{K}) \setminus \bigcup_{\alpha \in \mathcal{R}, k \in \mathbb{Z}}\{z:(z,\alpha) = k\}.
\]
Let \(\Gamma\) be the group of isometries of \(L\) fixing each \([D_i]\) and preserving both \(\mathcal{A}_{\mathrm{gen}}\) and the chosen component of the positive cone. The group \(G = \Lambda \rtimes \Gamma\) acts on \(\mathcal{D}^o\) by \((v,g)z = v+gz\).

To describe neighborhoods of \(0\) in terms of periods, define \(y_q \in \Lambda_{\mathbb{R}}\) by \((a,y_q) = -\log|q(a)|\) for \(a \in \Lambda\). Thus \(y_q = 2\pi\operatorname{Im}z\) when \(q(a) = e^{2\pi i(z,a)}\). Let \(\mathcal{K}^*\) be the dual cone of \(\mathcal{K}\) with respect to the intersection form. For \(y \in \mathcal{K}\) and \(H > 0\) put
\[
 h(y) = \min_{0 \ne v \in \mathcal{K}^* \cap \Lambda}(v,y),\quad
 \mathcal{D}_H^o = \{z \in \mathcal{D}^o:h(2\pi\operatorname{Im}z) > H\}.
\]
Denote by \(T_H^o\) the image of \(\mathcal{D}_H^o\) under the exponential map \(z \mapsto [a \mapsto e^{2\pi i(z,a)}]\). For \(C \in \mathcal{C}_\sigma\) let \(U_H(C)\) consist of the points of \(C^s\) whose period belongs to \(T_H^o\) in some, hence every, marking.

\begin{maintheorem}[Proposition~\ref{pr:cover}, Theorem~\ref{th:group} and Corollary~\ref{co:homotopy}]\label{main:period}
For all sufficiently large \(H\) there are compatible analytic isomorphisms
\[
 U_H(C) \simeq \mathcal{D}_H^o/G.
\]
The sets \(U_H(C)\) are cofinal among the intersections of \(C^s\) with neighborhoods of \(0\). Each \(U_H(C)\) is homeomorphic to \(\mathcal{D}^o/G\).
\end{maintheorem}

The quotient \(\mathcal{D}_H^o/G\) depends only on \(\sigma\). In particular, all the extensions of \(\eta\) to \(R^{\mathrm{sat}}\) lead to the same analytic model for the discriminant complement.

Rescaling the imaginary part of \(z\) gives the homeomorphism from \(U_H(C)\) to \(\mathcal{D}^o/G\). In both the family of sets \(U_H(C)\) for large \(H\) and the family of discriminant complements in sufficiently small concentric balls, the inclusions are homotopy equivalences. Comparing the two families shows that the discriminant complement in a sufficiently small ball in \(C\) has the homotopy type of \(\mathcal{D}^o/G\) (Corollary~\ref{co:homotopy}).

Let \(\widetilde{U}_H(C)\) be the covering of \(U_H(C)\) whose points are the pairs \((b,m)\) with \(b \in U_H(C)\) and \(m\) a marking at \(b\). Choose an extension of \(\xi_C\) to \(L\) trivial on \(\Lambda\). With this choice, the extended period identifies \(\widetilde{U}_H(C)\) with \(\mathcal{D}_H^o/\Lambda\). By Theorem~\ref{th:group}, taking the quotient by changes of marking gives \(U_H(C) \simeq \mathcal{D}_H^o/G\). Restriction to \(\Lambda\) and the projection \((b,m) \mapsto b\) give the two maps
\[
 \mathcal{D}_H^o/\Lambda \to \mathcal{D}_H^o/\Lambda^\vee,\quad
 \mathcal{D}_H^o/\Lambda \to \mathcal{D}_H^o/G,
\]
where \(\Lambda^\vee\) is the dual lattice. Under the exponential isomorphism \(\mathcal{D}_H^o/\Lambda^\vee \simeq T_H^o\), the first map is the period map \(q_C\colon \widetilde{U}_H(C) \to T_H^o\). The degree of this map on a single component and the number of components of type \(\sigma\) satisfy
\[
 (\#\mathcal{C}_\sigma)^2\deg q_C = |\det Q_D|,
\]
where \(Q_D = ((D_i,D_j))\) (Corollary~\ref{co:degree}). For the cycle in Section~\ref{subsec:count-intro}, we have \(|\det Q_D| = 8\). For the type of index one there is a single component \(C\) with \(\deg q_C = 8\). For the type of index two there are two components, and \(\deg q_C = 2\) for each of them.

The projection \(\widetilde{U}_H(C) \to U_H(C)\) is a regular covering with group \(\Gamma\), the image of the monodromy representation on \(\operatorname{Pic}Y_b\). The group \(G = \Lambda \rtimes \Gamma\) in the quotient description of Theorem~\ref{main:period} is precisely the image of the monodromy representation on \(H_2(F_C,\mathbb{Z})\). In a suitable splitting \(H_2(F_C,\mathbb{Z}) = \mathbb{Z} \oplus \Lambda\), the action of \((v,g)\) is given by
\[
 (n,a) \mapsto (n-(v,ga),ga)
\]
(Corollary~\ref{co:pi} and Proposition~\ref{pr:h2}).

\subsection{Outline of the proof}

The key step is to recover the parameter \(b \in C^s\) near \(0\) and the marking \(m\) from the extended period, even when the component \(C \in \mathcal{C}_\sigma\) is not specified in advance (Proposition~\ref{pr:separation}).

Fix \(H\) sufficiently large and take \(C_1,C_2 \in \mathcal{C}_\sigma\). Suppose that \((b_i,m_i) \in \widetilde{U}_H(C_i)\), \(i = 1,2\), have the same extended period. Their common period on \(\Lambda\) lies in \(T_H^o\), so the markings identify the ample cones, as in the proof of Proposition~\ref{pr:rigid}. The global Torelli theorem of Gross, Hacking and Keel~\cite[Theorem~1.8]{GHK} then gives an isomorphism of the corresponding Looijenga pairs. To recover the points of \(B\) and their markings, we continue the pairs and their markings along lifts of a common path of periods and compare two one-parameter families with central fiber \(P\).

We first show that \(q_C\) is a finite surjective covering for every \(C \in \mathcal{C}_\sigma\) and all sufficiently large \(H\) (Proposition~\ref{pr:cover}). For properness we use a criterion for convergence to \(0\) in terms of periods. If \(b_j \in C^s\) converge in a sufficiently small representative of \(C\) and \(q_j\) are their periods in arbitrary markings, then
\[
 b_j \to 0 \quad\Longleftrightarrow\quad y_{q_j} \in \mathcal{K}\text{ for all large }j \text{ and }h(y_{q_j}) \to +\infty
\]
(Proposition~\ref{pr:height}).

Engel and Friedman~\cite[Theorem~0.6]{EF} constructed a Type~III degeneration with prescribed deformation type and monodromy invariant modulo \(\Gamma\). We use the coverings \(q_{C_i}\) to prescribe the periods along two degenerations. Join the common period on \(\Lambda\) to a point on a curve \(q_s(a) = \chi(a)s^{(a,\mu)}\) as in Lemma~\ref{le:ray} by a path in \(T_H^o\). Lift the path from each \((b_i,m_i)\). After a common finite base change, the curve lifts through each endpoint. The two lifts project to smoothing arcs through \(0\). Along the paths and over the punctured disc, the extended periods agree on \(R\) and on \(\Lambda\). Their ratio takes values in the finite group \(\Hom(L/(R+\Lambda),\mathbb{C}^*)\). It is one at the starting points and hence everywhere.

By Friedman's Torelli theorem for families~\cite[Corollary~8.16]{Fr}, the prescribed identification of Picard groups is induced by a unique isomorphism of the two families over the punctured disc fixing \(D\) pointwise (Proposition~\ref{pr:rigid}). After contracting \(D\), we must show that the isomorphism extends across \(0\) and restricts to the identity on \(P\) (Theorem~\ref{th:ext}).

Let \(R_s\) measure the part of the graph near \((p,e)\) and \((e,p)\), using the logarithmic two-form on the first surface. By Proposition~\ref{pr:graphmix} the volume of the graph is \(O(1+R_s)\). Suppose that \(R_s \to \infty\) along a sequence \(s \to 0\). Put \(\rho^2 = \varepsilon R_s\) for a small fixed \(\varepsilon > 0\). Changing the representative of a cohomology class on the first surface gives a mixed integral satisfying \(|I_\rho-R_s/4| \le C_0\rho^2+O(1)\), with \(C_0\) independent of \(\varepsilon\).

To prove that \(I_\rho = o(\rho^2)\), we integrate by parts and estimate averages over the real tori. The main difficulty is to control the inverse image of a neighborhood of \(D\) on the second surface. Suppose the estimate in Proposition~\ref{pr:tight} fails. After passing to a subsequence, we find on almost every torus in a fixed region two circles in independent lattice directions along which the complex Jacobian matrices converge in \(L^1\) to the same matrix. Its determinant is one since the isomorphism preserves the logarithmic two-form. The integrals of the pullback of the one-form in~\eqref{eq:primitive} along the two circles force this matrix to have rank at most one. This contradiction proves Proposition~\ref{pr:tight}. Lemma~\ref{le:vanish} then gives the required convergence of the averages. The two bounds for \(I_\rho\) now give \(1/(4\varepsilon) \le C_0\), a contradiction for sufficiently small \(\varepsilon\).

Bishop's compactness theorem now gives a convergent subsequence of graphs. We show that every limit is the graph of an automorphism of \(P\) and that this automorphism is the identity (Lemmas~\ref{le:graph-limit} and~\ref{le:central-identity}). Convergence to the diagonal gives local bounds on the coordinate functions of the maps and their inverses. Normality of the total spaces then gives the desired extension.

Near the identity of \(P\) the relative isomorphism space consists of the identity section (Lemma~\ref{le:torelli}). Thus the two arcs coincide and their markings agree. Uniqueness of the lifts of the reverse path gives \((b_1,m_1) = (b_2,m_2)\).

Now let \(C_1,C_2 \in \mathcal{C}_\sigma\). By surjectivity of \(q_{C_i}\), we may choose \((b_i,m_i) \in \widetilde{U}_H(C_i)\) with the same period on \(\Lambda\). By Lemmas~\ref{le:translation} and~\ref{le:align}, a translation on the universal cover of \(P\setminus\{p,e\}\) induces an automorphism of \(P\) taking \((b_1,m_1)\) to a pair with extended period \(\Phi_{b_2,m_2}\). This pair equals \((b_2,m_2)\) by Proposition~\ref{pr:separation}. Since \(b_2\) belongs to a unique component by Lemma~\ref{le:torelli}, the induced automorphism of \(B\) carries \(C_1\) onto \(C_2\). Allowing cyclic permutations of the boundary components gives Theorem~\ref{main:iso}, as shown in Theorem~\ref{th:main}.

Finally, fix an extension \(\xi\) of \(\eta\) to \(R^{\mathrm{sat}}\). The characters of \(L\) restricting to \(\xi\) on \(R^{\mathrm{sat}}\) and to a point of \(T_H^o\) on \(\Lambda\) form a connected space isomorphic to \(\mathcal{D}_H^o/\Lambda\) (Lemma~\ref{le:deck}). We realize each such character as an extended period by lifting its restriction to \(\Lambda\) and applying Lemma~\ref{le:align}. Injectivity and connectedness then give a unique component for each \(\xi\) (Theorem~\ref{th:full}). The action on the link of the automorphisms in Lemma~\ref{le:translation} distinguishes the kernels in Theorem~\ref{main:count}. Taking the quotient by changes of marking gives Theorem~\ref{main:period}.

\subsection{Organization of the paper}

Sections~\ref{sec:compact} and~\ref{sec:periods} describe the compactification, the extended period and the action of boundary automorphisms. In Section~\ref{sec:application} we prove Theorem~\ref{main:iso} and classify the components of a fixed labeled type by characters of \(R^{\mathrm{sat}}\), using the covering theorem of Section~\ref{sec:period} and the extension theorem of Sections~\ref{sec:volume}--\ref{sec:bounded}. Section~\ref{sec:boundary} completes the proof of Theorem~\ref{main:count} by distinguishing the kernels \(K_C\). In Section~\ref{sec:quotient} we take the quotient by changes of marking, prove Theorem~\ref{main:period} and compute the monodromy. Section~\ref{sec:octagon} gives examples.

\subsection*{Acknowledgements}

Heesang Park was supported by the Basic Science Research Program through the National Research Foundation of Korea (RS-2026-25590534). Dongsoo Shin was supported by the Basic Science Research Program through the National Research Foundation of Korea (NRF-2023R1A2C1007293). The authors thank the Korea Institute for Advanced Study for its hospitality during their appointments as associate members. The authors used ChatGPT-6.2 Astra to assess the feasibility of several extensions they proposed and to help edit the manuscript and identify errors. The authors take full responsibility for the correctness of the manuscript.

\section{Cusps and compactified smoothings}\label{sec:compact}

Looijenga's compactification gives a single family in which to study all smoothings of \((V,0)\). We use the product structure between the links of the two cusps to identify the boundary of a Milnor fiber with the link of \((V,0)\), and the product structure near \(D\) to normalize the logarithmic two-form on each compactified fiber.

\subsection{The two cycles}

Let \(D_V\) be the exceptional divisor of the minimal resolution of \((V,0)\). It is a negative definite cycle of rational curves. We include the cases of a rational curve with one node and of two smooth rational curves meeting transversally at two points. Write \(\#D_V\) for the number of irreducible components of \(D_V\). The exceptional cycle \(D\) of the dual cusp has \(d = -D_V^2\) components and satisfies \(D^2 = -\#D_V\)~\cite[Section~III]{Loo}.

On the Inoue--Hirzebruch surface \(S\) associated to \((V,0)\), the two cycles satisfy~\cite[Section~III.2]{Loo}
\[
 -K_S \sim D_V+D,\quad D_V\cap D = \varnothing.
\]
Contracting first \(D_V\) and then \(D\), we obtain
\[
 S \to Z_0 \to P.
\]
Let \(p,e \in P\) be the images of \(D_V,D\), respectively. Then \((P,p) \simeq (V,0)\) and \((P,e)\) is the dual cusp.

We recall Pinkham's description of \(P\setminus\{p,e\}\)~\cite[Sections~1 and~2]{Pinkham}. Its universal cover is \(\mathbb{H}\times\mathbb{C}\), with coordinates \(z = x+iy\) and \(w = u+iv\). The covering group is generated by the real translations in a lattice \(M \subset \mathbb{R}^2\) and the transformation
\[
 A(z,w) = (az,a^{-1}w),\quad a > 1,\quad A(M) = M.
\]
The function \(t = yv\) descends to the quotient. We choose the sign of \(w\) so that \(t\) tends to \(+\infty\) at \(p\) and to \(-\infty\) at \(e\).

For fixed \(t\), the coordinates \((x,u)\bmod M\) and \(\log y\bmod\log a\) describe a torus bundle over a circle, with the tori identified by \(A\). Varying \(t\) gives a product of this bundle with \(\mathbb{R}\). Thus any level of \(t\) identifies the two links with opposite boundary orientations. The form \(dz\wedge dw\) descends to a generator of \(\omega_S(D_V+D)\).

\subsection{Compactification of the semi-universal deformation}

By Looijenga~\cite[Section~\mbox{III.2}]{Loo}, the compact surface \(P\) admits a universal deformation. Let \(B\) be the subspace of its base parametrizing deformations locally trivial at \(e\), and denote the induced family by \(\mathcal{P} \to B\). Choosing a product structure near the section through \(e\) and taking the minimal resolution there, we obtain
\[
\begin{CD}
 (\mathcal{Z},\mathcal{D}) @>>> \mathcal{P}\\
 @VVV @VVV\\
 B @= B.
\end{CD}
\]
Write \((Z_b,D) \to P_b\) for the map on the fiber over \(b\), using the product structure near the section through \(e\) to identify the exceptional cycle in each fiber with \(D\). By Looijenga's theorem in the form given by Dloussky and Teleman~\cite[Theorem~5.3]{DT}, the induced deformation at \(p\) is semi-universal for \((V,0)\), the divisor \(\mathcal{D}\) is a relative anticanonical cycle and every smooth \(Z_b\) is rational. In particular, a smoothing of \((V,0)\) induces a deformation of \(P\) smoothing \(p\) and locally trivial at \(e\). We take sufficiently small representatives of the semi-universal base \(B\) and give its irreducible components their reduced structures.

Any automorphism \(g\) of \(P\) fixing \(p\) and \(e\) induces an automorphism \(g_B\) of \(B\) and an isomorphism of \(\mathcal{P}\) with its pullback by \(g_B\). Indeed, changing the identification of the central fiber by \(g\) preserves local triviality at \(e\), and by universality \(g^{-1}\) induces the inverse map.

\subsection{The deformation type of a smoothing component}\label{subsec:labeled}

Fix an orientation of the dual graph of \(D\) and label its components \(D_1,\ldots,D_d\) in this order, as in Friedman~\cite[Sections~1 and~3]{Fr}. We use the orientation compatible with~\eqref{eq:normalize} and~\eqref{int} below. For \(d \le 2\) the labels alone do not determine the orientation. The product structure near \(D\) identifies the oriented, labeled cycles on the fibers with that on \(Z_0\). For labeled deformation types we require the labels to agree, whereas for oriented deformation types we allow cyclic permutations.

Let \(C\) be a smoothing component. Put \(C^s = \{b \in C: Z_b\text{ is smooth}\}\) and write \(Y_b = Z_b\) for \(b \in C^s\). Choose a Whitney stratification of \(C\) adapted to the discriminant and to \(\{0\}\), as in Shiota~\cite[(2.11)]{Shiota}. The distance to \(0\) has no critical point on the strata of \(C\) in a sufficiently small punctured ball. Otherwise a limiting secant line through \(0\) would be perpendicular to the limiting tangent space, contrary to Whitney's condition~\textup{(b)}. The distance function is proper over the corresponding open interval. Thom's first isotopy lemma~\cite[Proposition~11.1]{Mather} therefore gives a radial product structure preserving the discriminant.

Since \(C\) is irreducible at \(0\), it has arbitrarily small representatives with connected regular locus. Removing the discriminant from this locus leaves a connected dense subset of \(C^s\). By the radial product structure, \(C^s\) is therefore connected in every sufficiently small ball.

The labeled deformation type of \((Y_b,D)\) is therefore independent of \(b \in C^s\). We call it the labeled deformation type of \(C\).

\begin{lemma}\label{le:rotate}
Every cyclic permutation of the components of \(D\) preserving their self-intersection numbers is induced by an automorphism of \(P\) fixing \(p\) and \(e\).
\end{lemma}

\begin{proof}
We may assume \(d \ge 2\). Let \(v_i\), \(i \in \mathbb{Z}\), be the primitive generators of the rays of the periodic fan of the cusp \((P,e)\), in cyclic order~\cite[Section~1]{Pinkham}. Extending the self-intersections periodically, we have
\[
 v_{i-1}+v_{i+1} = -D_i^2 v_i,\quad v_{i+d} = A^{\pm1}v_i.
\]
Suppose that the permutation shifts the indices by \(k\). Since consecutive primitive generators form an integral basis, there is a lattice automorphism taking \(v_0,v_1\) to \(v_k,v_{k+1}\), respectively. The recurrence and \(D_{i+k}^2 = D_i^2\) give \(v_i \mapsto v_{i+k}\) for all \(i\). Hence the automorphism commutes with \(A\) and preserves the sector spanned by the fan. It acts by a positive scalar on each eigenline of \(A\), so it preserves both ends and induces the required automorphism of \(P\) by Pinkham~\cite[Section~2]{Pinkham}.
\end{proof}

By Laufer's formula for minimally elliptic singularities~\cite{Laufer}, the embedding dimension of a cusp is \(\max\{3,-D_V^2\} = \max\{3,d\}\), since its fundamental cycle is \(D_V\). For \(d \le 3\) the cusp is a hypersurface singularity. Its semi-universal base is smooth, so Theorem~\ref{main:iso} follows from the uniqueness of the smoothing component. Henceforth we assume \(d \ge 4\) unless otherwise stated.

Fix a labeled deformation type \(\sigma\) arising from a smoothing. Let \(\mathcal{C}_\sigma\) be the set of components of type \(\sigma\), and fix a reference pair \((Y,D)\) of this type. Put
\[
\begin{aligned}
 L &= \operatorname{Pic}Y,\quad R = \sum_{i = 1}^d\mathbb{Z}[D_i],\quad \Lambda = R^\perp \subset L,\\
 R^{\mathrm{sat}} &= L\cap R_{\mathbb{Q}},\quad I_\sigma = R^{\mathrm{sat}}/R.
\end{aligned}
\]
Since \(Y\) is rational, the first Chern class identifies \(L\) with the unimodular lattice \(H^2(Y,\mathbb{Z})\). We also identify divisor classes with elements of \(H_2(Y,\mathbb{Z})\) by Poincaré duality. Since \(R\) is negative definite, the Hodge index theorem shows that \(\Lambda\) has signature \((1,r-1)\), where \(r = \rank\Lambda\). For each component \(C\) of type \(\sigma\), we have
\begin{equation}\label{dim}
 r = \rank\Lambda = 10-D^2-d = 10+D_V^2+\#D_V = \dim C.
\end{equation}
Indeed, Noether's formula gives \(\rank L = 10-K_Y^2 = 10-D^2\). The last equality follows from Dloussky and Teleman~\cite[Proposition~4.1]{DT} (see also Wahl~\cite[Note added in proof~(2)]{Wahl}).

\subsection{The link and the Milnor fiber}

Let \(M_V\) be the link of \((V,0)\). For \(b \in C^s\), choose a closed plumbing neighborhood \(N(D)\) of \(D\) in \(Y_b\). Up to a collar of its boundary, the Milnor fiber \(F_C\) is diffeomorphic to
\begin{equation}\label{eq:complement}
 Y_b\setminus\operatorname{int}N(D).
\end{equation}
We specify the boundary identification \(\partial F_C \simeq M_V\) used in Section~\ref{sec:boundary}.

For \(T > 0\) sufficiently large, the region \(\{-T \le t \le T\}\) in \(P \setminus \{p,e\}\) is diffeomorphic to \(M_V \times [-T,T]\). Its boundary levels \(t = T\) and \(t = -T\) are links of \(p\) and \(e\), respectively. We identify the level \(t = T\) with the Milnor boundary by the isotopy in the proof of Park and Shin~\cite[Lemma~3.4]{PS}, omitting the equivariance conditions.

The intervening collar lies in the relative smooth locus. Fix a slightly larger open collar in the central fiber. We use a single smooth retraction \(\varrho\) onto this larger collar from a neighborhood of it in \(\mathcal{P}\). To construct \(\varrho\), embed the larger collar in Euclidean space, extend the coordinate functions in relative charts, and combine the extensions by a partition of unity. After shrinking the neighborhood, compose with a tubular retraction. Near the boundary level \(t = -T\) we may arrange that \(\varrho\) agrees with the product projection near \(e\).

Let \(\pi\colon\mathcal{P} \to B\) denote the projection. The relative differential of \(\varrho\) is the identity along the central collar. The inverse function theorem with parameters therefore gives local inverses to \((\varrho,\pi)\). Cover the original compact collar by finitely many smaller charts whose closures lie in the domains of these local inverses at \(0\). After shrinking \(B\), the inverses agree on overlaps. Indeed, if two inverses disagreed arbitrarily close to the central fiber, compactness would give a sequence of such points converging to some \((x,0)\) in the common domain of the two inverses. Both lifts would tend to \(x\), contradicting local uniqueness there. This gives a differentiable trivialization up to both boundary levels.

On \(Y_b\) these levels bound \(F_C\) and the fixed neighborhood of \(D\), respectively. Attaching the collar to \(F_C\) gives~\eqref{eq:complement} with the asserted boundary identification.

\subsection{Normalization of the logarithmic two-form}

After shrinking \(B\), the family \(\mathcal{Z} \to B\) is Gorenstein with normal fibers, and all singularities of \(Z_b\) lie in a fixed representative of the local deformation at \(p\). The form \(dz\wedge dw\) generates \(\omega_{Z_0}(D) \simeq \mathcal{O}_{Z_0}\). The Leray sequence for the contraction \(S \to Z_0\) gives \(H^1(Z_0,\mathcal{O}_{Z_0}) = 0\), as in the proof of Dloussky and Teleman~\cite[Theorem~5.2]{DT}. Thus cohomology and base change lift \(dz\wedge dw\) to a section \(\Omega\) of \(\omega_{\mathcal{Z}/B}(\mathcal{D})\). By properness this section is nowhere vanishing after shrinking \(B\).

Take a real torus \(\gamma\) about a node of \(D\). On \(Z_0\) the integral of \(dz\wedge dw\) over \(\gamma\) is, up to sign, the covolume of \(M\). Orient \(\gamma\) so that \(b_0 = \int_\gamma dz\wedge dw < 0\). Using the product structure near \(D\), normalize \(\Omega_b\) by
\begin{equation}\label{eq:normalize}
 \int_\gamma \Omega_b = b_0.
\end{equation}
In local coordinates at the node the integral is, up to sign, \((2\pi i)^2\) times the double residue. Before normalization it is therefore a holomorphic unit on \(B\). An isomorphism of smooth pairs fixing \(D\) pointwise preserves the double residue and hence the normalized form, since \(H^0(Z_b,\omega_{Z_b}(D))\) is one-dimensional.

\section{Periods and automorphisms of the boundary}\label{sec:periods}

For a fixed labeled deformation type \(\sigma\), we compare the restrictions of the extended period to \(R^{\mathrm{sat}}\) and \(\Lambda\). The first depends only on the smoothing component. If two extended periods agree on \(\Lambda\), we show that an automorphism of \(P\) induced by a translation on the universal cover of \(P\setminus\{p,e\}\) takes one to the other.

\subsection{Markings and periods}

Let \(\mathcal{A}_{\mathrm{gen}}\) be the ample cone of a very general deformation of \((Y,D)\), viewed by parallel transport as a cone in \(L_{\mathbb{R}}\). We take its closure in the component of the positive cone containing the ample classes. Following Engel and Friedman~\cite[Definitions~0.3 and~0.4]{EF}, we put
\[
 \mathcal{K} = \operatorname{int}_{\Lambda_{\mathbb{R}}}
 (\overline{\mathcal{A}}_{\mathrm{gen}}\cap\Lambda_{\mathbb{R}}).
\]
Since \(D\) is negative definite, this open convex cone is nonempty by Friedman~\cite[Lemma~5.8(iii)]{Fr}. Let \(\Gamma\) be the group of isometries of \(L\) fixing each \([D_i]\) and preserving both the chosen component of the positive cone and \(\mathcal{A}_{\mathrm{gen}}\).

For \(b \in C^s\), choose an isometry \(m_0\colon L \to \operatorname{Pic}Y_b\) obtained by parallel transport in a family of labeled pairs. A marking at \(b\) is an isometry \(m = m_0\circ g^{-1}\) for some \(g \in \Gamma\). Since parallel transport preserves the generic ample cone~\cite[Lemma~5.5, Corollary~5.6 and Definition~5.7]{Fr}, the set of markings is independent of the choice of \(m_0\), and any two differ by a unique element of \(\Gamma\). The pairs \((b,m)\) form a covering \(\widetilde{C}^s \to C^s\) under the projection \((b,m) \mapsto b\). We do not assume that \(\widetilde{C}^s\) is connected.

Let \(A\) be a line bundle of multidegree zero on \(D\). Choose a frame on each component of the normalization. At the node \(D_i \cap D_{i+1}\), let \(g_i\) be the gluing scalar from \(D_i\) to \(D_{i+1}\) in these frames. Then \(\operatorname{hol}_D(A) = \prod_i g_i\) is independent of the frames and identifies \(\operatorname{Pic}^0D\) with \(\mathbb{C}^*\). Reversing the orientation replaces \(\operatorname{hol}_D(A)\) by \(\operatorname{hol}_D(A)^{-1}\).

Fix a point \(p_i\) in the smooth locus of \(D\) on each \(D_i\). For \(\ell \in L\), let \(A_b(\ell)\) be the line bundle of class \(m(\ell)\). Its degree on \(D_i\) is \((\ell,D_i)\). Using the line bundle of Gross, Hacking and Keel~\cite[Definition~1.11(3), (1.2)]{GHK}, we put
\begin{equation}\label{eq:Phi}
 \Phi_{b,m}(\ell) = \operatorname{hol}_D\left(
 A_b(\ell)^{-1}|_D\otimes\mathcal{O}_D\left(\sum_i(\ell,D_i)p_i\right)\right),
 \quad q_{b,m} = \Phi_{b,m}|_\Lambda.
\end{equation}
We call \(\Phi\) the \emph{extended period} and \(q\) the \emph{period}. For \(a \in \Lambda\) we have \((a,D_i) = 0\) for every \(i\), so \(q(a)\) is independent of the \(p_i\).

For the same cyclic order, our isomorphism \(\operatorname{hol}_D\colon \operatorname{Pic}^0D \to \mathbb{C}^*\) is the composition of the isomorphism in Friedman~\cite[Lemma~1.6]{Fr} with inversion in \(\mathbb{C}^*\). The line bundle in~\eqref{eq:Phi} is also the inverse of the one in~\cite[Lemma~8.1]{Fr}. Thus the two extended periods agree. In particular, both \(\Phi\) and \(q\) vary holomorphically on \(\widetilde{C}^s\) by~\cite[Lemma~8.10]{Fr}.

\subsection{The integral formula and periods of one-parameter smoothings}

Put \(U = Y_b\setminus D\). By Alexander duality, \(H_k(Y_b,U,\mathbb{Z}) \simeq H^{4-k}(D,\mathbb{Z})\). Since \(Y_b\) is rational, \(H_3(Y_b,\mathbb{Z}) = H_1(Y_b,\mathbb{Z}) = 0\). The homology sequence of \((Y_b,U)\) gives
\begin{equation}\label{eq:relative}
 0 \to \mathbb{Z}\gamma \to H_2(U,\mathbb{Z}) \to L \to R^\vee \to H_1(U,\mathbb{Z}) \to 0.
\end{equation}
Here we use the marking to identify \(H_2(Y_b,\mathbb{Z})\) with \(L\). A generator of \(H^1(D,\mathbb{Z})\) maps to the class of the torus \(\gamma\) about a node~\cite[Section~1.1]{EF}. The map \(L \to H^2(D,\mathbb{Z}) = R^\vee\) is intersection with the \(D_i\). Thus for each \(a \in \Lambda\) the class \(m(a)\) lifts to a class \(\widetilde{a} \in H_2(U,\mathbb{Z})\), unique up to a multiple of \(\gamma\).

For any \(q \in \Hom(\Lambda,\mathbb{C}^*)\), nondegeneracy of the intersection form on \(\Lambda\) determines a unique \(y_q \in \Lambda_{\mathbb{R}}\) by \((a,y_q) = -\log|q(a)|\). With our orientation of \(D\) and the normalization~\eqref{eq:normalize}, the integral formula in~\cite[Proposition~3.12]{Fr} for \(q = q_{b,m}\) reads
\begin{equation}\label{int}
 q(a) = \exp\left(\frac{2\pi i}{b_0}\int_{\widetilde{a}}\Omega_b\right),
 \quad (a,y_q) = -\log|q(a)| = \frac{2\pi}{b_0}\operatorname{Im}\int_{\widetilde{a}}\Omega_b.
\end{equation}
Changing the lift adds an integral multiple of \(b_0\) to the integral, leaving both expressions unchanged.

Let \(b\colon(\Delta,0) \to (B,0)\) be a holomorphic map such that \(b(s) \in C^s\) for \(s \ne 0\). After a finite base change \(s \mapsto s^n\), the compactified family admits a Type~III model by the argument of Friedman and Miranda~\cite[proof of Theorem~(2.5)]{FM}, as explained by Engel and Friedman~\cite[after Definition~3.13]{EF}. By~\cite[Theorem~0.5]{EF}, the monodromy on the Picard group is trivial and the monodromy invariant belongs to \(\mathcal{K}\cap\Lambda\) up to sign. In a marking over the punctured disc the period has the form
\begin{equation}\label{arc}
 q_s(a) = s^{(a,\lambda)}u_a(s),\quad
 u_a(0) \ne 0,\quad \lambda \in \mathcal{K}\cap\Lambda,
\end{equation}
where \(u_a\) is holomorphic at \(0\). Indeed, exponentiating the period formula of Engel and Friedman~\cite[Proposition~6.2 and Remark~8.8]{EF} gives~\eqref{arc} with \(\lambda\) equal, up to sign, to the monodromy invariant.

To determine the sign, we use the closed form \(\alpha_b\) of Lemma~\ref{le:form}, constructed in Section~\ref{subsec:form} independently of~\eqref{arc}. Since \(b_0 < 0\), the class \([\alpha_b] = -b_0 y_q/(2\pi)\) is a positive multiple of \(y_q\) and pairs positively with every ample class. Thus \(\lambda = \lim_{s \to 0} y_{q_s}/(-\log|s|)\), having positive square, lies in the chosen component of the positive cone. Hence \(\lambda \in \mathcal{K}\).

\subsection{Restriction to the boundary lattice}

For each \(i\), the product structure of the family near \(D\) determines \(\mathcal{O}_{Y_b}(D_i)|_D\). Since all markings preserve the boundary classes, the character \(\eta = \Phi|_R\) is independent of both \(b\) and \(m\). Consider its extensions to the saturation of \(R\). Put
\[
 \Xi_\sigma = \{\xi \in \Hom(R^{\mathrm{sat}},\mathbb{C}^*):\xi|_R = \eta\}.
\]
The quotient of two elements of \(\Xi_\sigma\) is a character of \(I_\sigma\), and conversely every such character acts on \(\Xi_\sigma\) by multiplication.

\begin{lemma}\label{le:character}
The restriction of \(\Phi\) to \(R^{\mathrm{sat}}\) depends only on the smoothing component \(C\).
\end{lemma}

\begin{proof}
Every change of marking fixes \(R\) pointwise and hence fixes \(R^{\mathrm{sat}}\) pointwise. For \(\ell \in R^{\mathrm{sat}}\) choose \(n > 0\) with \(n\ell \in R\). Then \(\Phi(\ell)\) is a holomorphic function on \(C^s\) satisfying \(\Phi(\ell)^n = \eta(n\ell)\). It is constant since \(C^s\) is connected.
\end{proof}

Write \(\xi_C \in \Xi_\sigma\) for this restriction. Suppose that \((b_i,m_i) \in \widetilde{C}_i^s\), \(C_i \in \mathcal{C}_\sigma\), for \(i = 1,2\), and that \(q_{b_1,m_1} = q_{b_2,m_2}\). Then the extended periods agree on \(R+\Lambda\), so their quotient is a character of the finite group \(L/(R+\Lambda)\). We next realize this character by an automorphism of \(P\).

\subsection{Translations and the action on periods}

On \(D_i\) choose a coordinate \(z_i\) in which the nodes with \(D_{i-1}\) and \(D_{i+1}\) are \(0\) and \(\infty\), respectively. Let \(t = (t_1,\ldots,t_d) \in (\mathbb{C}^*)^d\) act by \(z_i \mapsto t_i z_i\). With our convention, replacing the points \(p_i\) by \(t_i p_i\) in~\eqref{eq:Phi} multiplies \(\Phi\) by the character
\begin{equation}\label{eq:multiplier}
 \ell \longmapsto \prod_i t_i^{(\ell,D_i)}.
\end{equation}
Indeed, the frame \((z_i-p_i)/(z_i-t_i p_i)\) of \(\mathcal{O}_{D_i}(t_i p_i-p_i)\) takes the values \(t_i^{-1}\) and \(1\) at the two nodes. Thus \(\operatorname{hol}_D(\mathcal{O}_D(t_i p_i-p_i)) = t_i\). Replacing each \(p_i\) by \(t_i^{-1}p_i\) multiplies \(\Phi\) by the inverse of~\eqref{eq:multiplier}. Pullback by \(t\) acts trivially on \(\operatorname{Pic}^0D\), since \(t\) fixes each node and preserves both branches. For the change of the extended period as the points \(p_i\) vary, see Friedman~\cite[Claim~8.2]{Fr}. For the corresponding homomorphism of tori, see Gross, Hacking and Keel~\cite[Lemmas~2.1 and~2.5]{GHK}.

The subgroup of \((\mathbb{C}^*)^d\) preserving the isomorphism classes of all \(\mathcal{O}_D(D_j)\) is the kernel of the homomorphism of tori defined by the intersection matrix \(Q_D = ((D_i,D_j))\). Explicitly, it is
\[
 K_D = \{t \in (\mathbb{C}^*)^d:\prod_i t_i^{(D_j,D_i)} = 1
             \text{ for }1 \le j \le d\}.
\]

\begin{lemma}\label{le:translation}
For \(v \in (A-1)^{-1}M\), translation by \(v\) on \(\mathbb{H}\times\mathbb{C}\) induces an automorphism of \(P\) fixing \(p\) and \(e\). The restrictions of the lifted automorphisms of \(S\) to \(D\) induce an isomorphism
\[
 (A-1)^{-1}M/M \simeq K_D.
\]
\end{lemma}

\begin{proof}
On the universal cover, translation by \(v\) conjugates \(A\) to \(z' \mapsto Az'+(1-A)v\), where \(z' = (z,w)\). Thus it descends for \((A-1)v \in M\). By Pinkham~\cite[Section~2, Step~II]{Pinkham}, it extends across both cycles and preserves each component. Hence its restriction to \(D\) belongs to \(K_D\).

If the restriction is trivial, the differential at a node fixes both tangent lines pointwise. Since \(A-1\) is nonsingular, the translation has finite order on the quotient. Linearization at the node gives the identity, so \(v \in M\).

To compare the orders of the two groups, compute \(H_1(M_V,\mathbb{Z})\) in two ways. The homology sequence of the torus bundle gives
\begin{equation}\label{eq:link}
 0 \to T \to H_1(M_V,\mathbb{Z}) \to \mathbb{Z} \to 0,\quad T = M/(A-1)M.
\end{equation}
We also have \(M_V \simeq \partial N(D)\) by Section~\ref{sec:compact}. The homology sequence of \((N(D),\partial N(D))\) gives
\begin{equation}\label{eq:plumb}
 0 \to R \xrightarrow{Q_D} R^\vee \to H_1(\partial N(D),\mathbb{Z})
 \to H_1(D,\mathbb{Z}) \to 0.
\end{equation}
Indeed, \(N(D)\) retracts onto \(D\). Under the identification of \(H_2(N(D),\partial N(D),\mathbb{Z})\) with \(H^2(D,\mathbb{Z})\), the map \(R \to R^\vee\) is intersection with the \(D_i\). Since \(H_1(D,\mathbb{Z}) \simeq \mathbb{Z}\), comparison of the torsion subgroups gives
\[
 |\det(A-1)| = |T| = |\det Q_D| = |K_D|,
\]
where the last equality follows from the Smith normal form of \(Q_D\). The group \((A-1)^{-1}M/M\) has order \(|\det(A-1)|\), proving surjectivity.
\end{proof}

\subsection{The action on the boundary in families}\label{subsec:actions}

Let \(g\) be an automorphism of \(P\) as in Lemma~\ref{le:translation} or Lemma~\ref{le:rotate}. We show that its induced action on \(D\) is independent of the parameter \(b\). Since \(\Aut(P)\) is finite by Pinkham~\cite[Section~2]{Pinkham}, we may choose a representative of \(B\) invariant under the subgroup fixing \(p\) and \(e\).

Pull back the isomorphism between \(\mathcal{P}\) and \(g_B^*\mathcal{P}\) to a connected resolution of a smoothing component. Near the sections through \(e\), both families are now products with smooth base, so their projections to \((P,e)\) are smooth. Functorial resolution for smooth morphisms of complex analytic spaces~\cite[Theorems~1.1.6 and~1.1.13, with empty boundary]{Temkin} gives an isomorphism of the product resolutions. On each fiber it descends to the minimal resolutions by uniqueness. Thus the map to the target minimal resolution is constant on the fibers of the contraction to the source minimal resolution. It descends holomorphically by properness and normality, as does its inverse.

The induced automorphisms of \(D\) give a constant permutation of its components. Composing each with the inverse of the automorphism on the central fiber, we obtain a family of elements of \((\mathbb{C}^*)^d\) preserving all \(\mathcal{O}_D(D_j)\). Since \(K_D\) is finite and the base is connected, this family is constant, with value the identity over \(0\).

Suppose now that \(g\) is induced by a translation. The isomorphism \(f\colon (Y_b,D) \to (Y_{g_B(b)},D)\) preserves the labels and carries \(m\) to \(m' = (f^*)^{-1}\circ m\). Write \(t = f|_D\). Pulling back the line bundle defining \(\Phi_{g_B(b),m'}(\ell)\) gives the line bundle in~\eqref{eq:Phi} with \(p_i\) replaced by \(t_i^{-1}p_i\). Since \(t^*\) acts trivially on \(\operatorname{Pic}^0D\), the quotient \(\Phi_{g_B(b),m'}/\Phi_{b,m}\) is the inverse of~\eqref{eq:multiplier}. In particular, \(q_{g_B(b),m'} = q_{b,m}\).

\begin{lemma}\label{le:align}
Let \((b,m) \in \widetilde{C}^s\) and let \(\Psi\) be a character of \(L\) restricting to \(q_{b,m}\) on \(\Lambda\) and to \(\eta\) on \(R\). Then an automorphism of \(P\) induced by a translation carries \((b,m)\) to a pair \((b',m')\) with \(\Phi_{b',m'} = \Psi\).
\end{lemma}

\begin{proof}
The character \(\Phi_{b,m}/\Psi\) is trivial on \(\Lambda\). By Gross, Hacking and Keel~\cite[Proposition~2.6]{GHK}, it is given by~\eqref{eq:multiplier} for some \(t \in (\mathbb{C}^*)^d\). Since it is also trivial on \(R\), we have \(t \in K_D\). By Lemma~\ref{le:translation} a translation induces \(t\) on \(D\). The pullback formula now gives the assertion.
\end{proof}

\subsection{The period domain}\label{subsec:domain}

In Proposition~\ref{pr:height} we characterize convergence to \(0\) in terms of the function \(h(y_q)\) defined below. To apply the Torelli theorem we exclude periods satisfying \(q(\alpha) = 1\) for some root \(\alpha\).

Let \(\mathcal{K}^*\) be the dual cone consisting of the \(v \in \Lambda_{\mathbb{R}}\) with \((v,y) \ge 0\) for every \(y \in \mathcal{K}\). For \(y \in \mathcal{K}\) put
\[
 h(y) = \min_{0 \ne v \in \mathcal{K}^*\cap\Lambda}(v,y).
\]
The chosen positive cone in \(\Lambda_{\mathbb{R}}\) contains integral vectors, all of which pair positively with \(\mathcal{K}\). If \(y\) varies in a compact subset of \(\mathcal{K}\), a ball of fixed positive radius about \(y\) is contained in \(\mathcal{K}\). Thus \((v,y) \ge c\|v\|\) for \(v \in \mathcal{K}^*\), with \(c > 0\) independent of \(y\). Comparison with any fixed nonzero integral vector in \(\mathcal{K}^*\) shows that the minimum is taken over a finite set locally. It follows that \(h\) is positive and continuous. It is homogeneous of degree one, invariant under \(\Gamma\) and concave as a minimum of linear functions.

Let \(\mathcal{R}\) be the set of Looijenga roots of the pair, as in Engel and Friedman~\cite[Definition~0.7]{EF}. These are the classes \(\alpha \in \Lambda\) of square \(-2\) represented, after parallel transport to some deformation of the pair, by smooth rational curves disjoint from the boundary. Equivalently, a class \(\alpha \in \Lambda\) of square \(-2\) is a root if and only if \(\alpha^\perp\) meets \(\mathcal{K}\)~\cite[Lemmas~9.2 and~9.3]{EF}. For \(H > 0\) put
\begin{align*}
 T_H &= \{q \in \Hom(\Lambda,\mathbb{C}^*): y_q \in \mathcal{K}, h(y_q) > H\},\\
 T_H^o &= T_H\setminus\bigcup_{\alpha \in \mathcal{R}}\{q:q(\alpha) = 1\}.
\end{align*}
Let \(\mathcal{D}_H\) and \(\mathcal{D}_H^o\) be their respective inverse images under the exponential map
\begin{equation}\label{eq:exp}
 \Lambda_{\mathbb{C}} \to \Hom(\Lambda,\mathbb{C}^*),\quad
 z \longmapsto [a \mapsto e^{2\pi i(z,a)}].
\end{equation}
Its kernel is the dual lattice \(\Lambda^\vee \subset \Lambda_{\mathbb{R}}\). For \(q\) the image of \(z\) we have \(y_q = 2\pi\operatorname{Im}z\).

The hyperplanes \(\alpha^\perp\) for \(\alpha \in \mathcal{R}\) are locally finite in the positive cone. Indeed, as \(y\) varies in a compact subset of this cone, the intersection form on \(y^\perp\) is uniformly negative definite. Thus \(\alpha^2 = -2\) bounds \(\|\alpha\|\) whenever \((\alpha,y) = 0\). It follows that the hyperplanes \((z,\alpha) = k\), \(k \in \mathbb{Z}\), are locally finite in \(\mathcal{D}_H\), since \((\operatorname{Im}z,\alpha) = 0\) on each such hyperplane. By the characterization of roots, removing the hyperplanes for all integral classes of square \(-2\) gives the same complement. Since \(h\) is continuous and concave, \(\mathcal{D}_H\) is open and convex. Join two points of \(\mathcal{D}_H^o\) by a segment in \(\mathcal{D}_H\). Only finitely many of the complex hyperplanes meet a compact neighborhood of this segment. Since they have real codimension two, a small perturbation of the path with fixed endpoints avoids them. Thus \(\mathcal{D}_H^o\) and its image \(T_H^o\) are connected.

\subsection{Isomorphisms of families of Looijenga pairs}

Consider two families of Looijenga pairs of type \(\sigma\) over a punctured disc \(\Delta^*\). Identify both families of boundary cycles with \(D \times \Delta^*\) and take the same sections \(\{p_i\}\times\Delta^*\). For each family choose a marking of its Picard local system, that is, an isometry from the constant lattice \(L\) that on each fiber sends the labeled boundary classes to the corresponding classes and \(\mathcal{A}_{\mathrm{gen}}\) onto the generic ample cone of the fiber. These markings identify the two local systems via the constant lattice \(L\).

\begin{proposition}\label{pr:rigid}
If the extended periods agree on \(\Delta^*\) and their common restriction to \(\Lambda\) takes values in \(T_H^o\), there is a unique isomorphism of the families inducing this identification of Picard groups and fixing \(D\) pointwise.
\end{proposition}

\begin{proof}
If a fiber contained a smooth rational curve of square \(-2\) disjoint from \(D\), its class would give a root \(\alpha\) with \(q(\alpha) = 1\). Hence the ample cone of each fiber coincides with its generic ample cone by Friedman~\cite[Corollary~5.3 and Definition~5.4]{Fr}. The induced isomorphism of integral local systems therefore preserves the intersection forms, the labeled boundary classes and the ample cones. Since the extended periods agree and \(\Delta^*\) is reduced and connected, Friedman's Torelli theorem for rigidified families~\cite[Corollary~8.16]{Fr} gives a unique isomorphism inducing this identification and preserving the sections through the \(p_i\). On each \(D_i\) this isomorphism fixes the two nodes and \(p_i\), hence fixes \(D_i\) pointwise.
\end{proof}

\section{Comparison of smoothing components}\label{sec:application}

Fix a labeled deformation type \(\sigma\) arising from a smoothing. We first prove that the extended period determines \((b,m)\) for \(b\) sufficiently near \(0\), even if we allow \(b\) to vary over all \(C^s\) with \(C \in \mathcal{C}_\sigma\). We then construct isomorphisms between the components and count them.

\subsection{The covering and extension theorems}

For \(C \in \mathcal{C}_\sigma\), let \(U_H(C)\) be the set of \(b \in C^s\) for which the period belongs to \(T_H^o\) in some marking, or equivalently in every marking. Write \(\widetilde{U}_H(C)\) for its inverse image in \(\widetilde{C}^s\).

We use two results whose proofs occupy Sections~\ref{sec:period}--\ref{sec:bounded}. The first, Proposition~\ref{pr:cover}, asserts that for all sufficiently large \(H\) the map
\[
 q_C\colon \widetilde{U}_H(C) \to T_H^o,\quad (b,m) \mapsto q_{b,m}
\]
is a finite surjective covering. For each such \(H\) there is a neighborhood \(\mathcal{U}\) of \(0\) such that \(C^s\cap \mathcal{U} \subset U_H(C)\). Every neighborhood of \(0\) contains \(U_H(C)\) for all sufficiently large \(H\). By Lemma~\ref{le:torelli}, \(B_{\mathrm{red}}\) is smooth at every point of \(C^s\) sufficiently near \(0\). In particular, such a point belongs to a unique irreducible component.

The second result concerns two holomorphic maps \(b_i\colon(\Delta,0) \to (B,0)\), \(i = 1,2\), inducing smoothings of \((V,0)\). Let \(\mathcal{P}_i\) be the pullback of \(\mathcal{P}\) by \(b_i\), with fibers \(P_{i,s}\). For \(s \ne 0\), let \(Y_{i,s} = Z_{b_i(s)}\) be the minimal resolution of \(P_{i,s}\) at the cusp corresponding to \(e\). Suppose we have an isomorphism
\[
 F_s\colon (Y_{1,s},D) \to (Y_{2,s},D)
\]
of families over \(\Delta^* = \Delta\setminus\{0\}\). Near the sections through \(e\), each contraction is the product of the minimal resolution of \((P,e)\) with the identity on \(\Delta^*\). By normality of the contracted spaces, \(F_s\) descends to an isomorphism \(\overline{F}_s\colon P_{1,s} \to P_{2,s}\) over \(\Delta^*\).

\begin{theorem}\label{th:ext}\label{intro:extension}
If \(F_s\) fixes \(D\) pointwise, then \(\overline{F}_s\) extends to an isomorphism over \(\Delta\) inducing the identity on \(P\). In particular, \(b_1 = b_2\) and \(F_s\) is the identity under this identification.
\end{theorem}

We prove Theorem~\ref{th:ext} in Sections~\ref{sec:volume}--\ref{sec:bounded} using the period formula~\eqref{arc} for the given arcs. The proof is independent of the construction of arcs with prescribed periods below.

\subsection{Lifting a one-parameter family of periods}

Choose \(H\) sufficiently large for Proposition~\ref{pr:cover} to hold for every \(C \in \mathcal{C}_\sigma\). Since there are finitely many components, we may assume that all \(U_H(C)\) lie in a common neighborhood of \(0\) where Lemma~\ref{le:torelli} applies and which is invariant under the action of \((A-1)^{-1}M/M\) on \(B\) induced by Lemma~\ref{le:translation}.

Fix \(\mu \in \mathcal{K}\cap\Lambda\). For a character \(\chi\) of \(\Lambda\) put
\begin{equation}\label{eq:ray}
 q_s(a) = \chi(a)s^{(a,\mu)}\quad(a \in \Lambda).
\end{equation}

\begin{lemma}\label{le:ray}
Suppose that \(\chi(\alpha) \ne 1\) for every root \(\alpha \in \mu^\perp\). After a common base change \(s = t^N\), the map~\eqref{eq:ray} lifts on \(\Delta^*\) under each \(q_C\), \(C \in \mathcal{C}_\sigma\), to a pair \((b(t),m(t))\) with \(b\colon(\Delta,0) \to (C,0)\) holomorphic and \(m\) a marking over \(\Delta^*\). For any sufficiently small \(t_0 \ne 0\) the lift may be chosen to take any prescribed value in \(q_C^{-1}(q_{t_0^N})\) at \(t_0\).
\end{lemma}

\begin{proof}
First let \(\chi\) be arbitrary. Since \(y_{q_s} = y_\chi-(\log|s|)\mu\), we have \(y_{q_s}/(-\log|s|) \to \mu \in \mathcal{K}\) and \(h(y_{q_s}) \to +\infty\). As in the proof of Engel and Friedman~\cite[Theorem~9.7]{EF}, choose a neighborhood of \(\mu\) meeting only those root hyperplanes which contain \(\mu\). This is possible by local finiteness (Section~\ref{subsec:domain}). For all sufficiently small \(s \ne 0\), if \(q_s(\alpha) = 1\) for a root \(\alpha\), then \((\alpha,y_{q_s}) = 0\) and hence \((\alpha,\mu) = 0\).

On \(\mu^\perp\cap\Lambda\) we have \(q_s = \chi\). Under the hypothesis on \(\chi\) it follows that \(q_s \in T_H^o\).

Pull back the coverings of Proposition~\ref{pr:cover} by \(s \mapsto q_s\). Fix \(s_0\) in this punctured disc and let \(N\) be a common multiple of the orders of the monodromy permutations of the fibers over \(s_0\). After the substitution \(s = t^N\) the coverings are trivial. Thus for any sufficiently small \(t_0 \ne 0\), each element of \(q_C^{-1}(q_{t_0^N})\) determines a lift on the punctured disc. For every \(H' > H\) the projection of each lift eventually lies in \(U_{H'}(C)\), so it tends to \(0\) by Proposition~\ref{pr:cover}. The removable singularity theorem in local embedding coordinates gives the desired arcs.
\end{proof}

\subsection{Injectivity of the extended period map}

\begin{proposition}\label{pr:separation}
The extended period map is injective on \(\coprod_{C \in \mathcal{C}_\sigma}\widetilde{U}_H(C)\).
\end{proposition}

\begin{proof}
Let \((b_1,m_1)\) and \((b_2,m_2)\) have the same extended period. For two lifts of a continuous map from a connected space to \(T_H^o\) under the coverings of Proposition~\ref{pr:cover}, the extended periods agree on \(R\) and on \(\Lambda\). Their quotient therefore takes values in the finite group \(\Hom(L/(R+\Lambda),\mathbb{C}^*)\) and is constant. Thus equality at one point implies equality everywhere.

Choose \(\mu \in \mathcal{K}\cap\Lambda\). Since \(\mu^2 > 0\), only finitely many roots are orthogonal to \(\mu\), so we may choose \(\chi\) as in Lemma~\ref{le:ray}. Let \(N\) and \(t_0\) be as in that lemma. Join the common period \(q_{b_1,m_1} = q_{b_2,m_2}\) to \(q_{t_0^N}\) by a path in \(T_H^o\). Lift this path from each \((b_i,m_i)\). By Lemma~\ref{le:ray}, the two endpoints are the values at \(t_0\) of two lifts of \(t \mapsto q_{t^N}\) whose projections to \(B\) extend across \(0\) as smoothing arcs. Applying the preceding observation first to the path and then to \(\Delta^*\), we see that the two extended periods agree on \(\Delta^*\).

Proposition~\ref{pr:rigid} gives an isomorphism of the families fixing \(D\) pointwise and inducing the identification of Picard groups given by the markings. By Theorem~\ref{th:ext}, the arcs coincide near \(0\) and this isomorphism is the identity there. By analytic continuation the same holds over \(\Delta^*\). Thus the two endpoints have the same parameter and the same marking. The parameter belongs to a unique component by Lemma~\ref{le:torelli}. Uniqueness of the lift of the reverse path from this common endpoint gives \((b_1,m_1) = (b_2,m_2)\).
\end{proof}

\subsection{Isomorphisms of smoothing components}

\begin{theorem}\label{th:main}
The group \((A-1)^{-1}M/M\) acts transitively on \(\mathcal{C}_\sigma\). The group generated by these automorphisms and those of Lemma~\ref{le:rotate} acts transitively on the smoothing components of the same oriented deformation type.
\end{theorem}

\begin{proof}
By Lemma~\ref{le:rotate}, it suffices to treat the labeled case. Let \(C_1,C_2 \in \mathcal{C}_\sigma\) and \(q \in T_H^o\). By Proposition~\ref{pr:cover}, choose \((b_i,m_i) \in \widetilde{U}_H(C_i)\) with \(q_{b_i,m_i} = q\) for \(i = 1,2\). By Lemma~\ref{le:align}, an automorphism \(g\) of \(P\) induced by a translation carries \((b_1,m_1)\) to a pair with extended period \(\Phi_{b_2,m_2}\). This pair lies over \(g_B(C_1)\) and equals \((b_2,m_2)\) by Proposition~\ref{pr:separation}. Since \(b_2\) belongs to a unique component by Lemma~\ref{le:torelli}, we have \(g_B(C_1) = C_2\). This proves Theorem~\ref{main:iso}.
\end{proof}

Since these automorphisms preserve the analytic types of the singularities specializing to \(p\), any configuration of rational double points on one component occurs on every component of the same oriented deformation type.

\subsection{Classification by characters of the saturated boundary lattice}

By Lemma~\ref{le:character}, each \(C \in \mathcal{C}_\sigma\) determines a character \(\xi_C = \Phi|_{R^{\mathrm{sat}}}\) extending \(\eta\). We show that each extension occurs on exactly one component and describe \(\widetilde{U}_H(C)\) in terms of \(\xi_C\).

For \(\xi \in \Xi_\sigma\) put
\[
 W_{H,\xi}^o = \{\Phi \in \Hom(L,\mathbb{C}^*):
 \Phi|_{R^{\mathrm{sat}}} = \xi, \Phi|_\Lambda \in T_H^o\}.
\]
Choose a character \(\Phi_0\) of \(L\) extending \(\xi\) and trivial on \(\Lambda\). This is possible since \(R^{\mathrm{sat}}\cap\Lambda = 0\) and \(\mathbb{C}^*\) is divisible.

\begin{lemma}\label{le:deck}
The intersection pairing induces an isomorphism
\begin{equation}\label{eq:deck}
 \Lambda^\vee/\Lambda
 \to \Hom(L/(R^{\mathrm{sat}}+\Lambda),\mathbb{C}^*),\quad
 v \longmapsto [\ell \mapsto e^{2\pi i(v,\ell)}].
\end{equation}
For \(z \in \mathcal{D}_H^o\), the formula
\begin{equation}\label{eq:log}
 \Phi_z(\ell) = \Phi_0(\ell)\exp(2\pi i(z,\ell))\quad(\ell \in L)
\end{equation}
induces an analytic isomorphism \(\mathcal{D}_H^o/\Lambda \simeq W_{H,\xi}^o\). In particular, \(W_{H,\xi}^o\) is connected.
\end{lemma}

\begin{proof}
Restriction induces an isomorphism \(L/R^{\mathrm{sat}} \simeq \Lambda^\vee\). Indeed, every integral linear form on the primitive sublattice \(\Lambda\) extends to \(L\), which is unimodular, and the kernel of restriction is \(L\cap R_{\mathbb{Q}}\). Dividing by \(\Phi_0\) thus identifies the extensions of \(\xi\) to \(L\) with
\[
 \Hom(\Lambda^\vee,\mathbb{C}^*) \simeq \Lambda_{\mathbb{C}}/\Lambda.
\]
Under this identification, restriction to \(\Lambda\) is the natural projection onto \(\Lambda_{\mathbb{C}}/\Lambda^\vee\). Its kernel is \(\Lambda^\vee/\Lambda\), acting by multiplication by the characters in~\eqref{eq:deck}. This proves the first assertion. By~\eqref{eq:exp}, the inverse image of \(T_H^o\) is \(\mathcal{D}_H^o/\Lambda\), with the isomorphism given by~\eqref{eq:log}. This space is connected by Section~\ref{subsec:domain}.
\end{proof}

\begin{theorem}\label{th:full}
The map \(C \mapsto \xi_C\) is a bijection from \(\mathcal{C}_\sigma\) to \(\Xi_\sigma\). The extended period induces an isomorphism
\[
 \widetilde{U}_H(C) \simeq W_{H,\xi_C}^o.
\]
\end{theorem}

\begin{proof}
Consider the extended period map
\[
 \Phi\colon \coprod_{C \in \mathcal{C}_\sigma}\widetilde{U}_H(C) \to \coprod_{\xi \in \Xi_\sigma}W_{H,\xi}^o.
\]
It is injective by Proposition~\ref{pr:separation}. Since both sides cover \(T_H^o\) and \(\Phi\) commutes with the projections, it is locally biholomorphic.

To prove surjectivity, fix \(\xi \in \Xi_\sigma\) and \(\Psi \in W_{H,\xi}^o\). Choose any \(C \in \mathcal{C}_\sigma\). By Proposition~\ref{pr:cover} there is a pair \((b,m) \in \widetilde{U}_H(C)\) with \(q_{b,m} = \Psi|_\Lambda\). Since \(\Psi|_R = \eta\), Lemma~\ref{le:align} gives a marked pair with extended period \(\Psi\), possibly on a different component. Thus \(\Phi\) is an isomorphism of the two disjoint unions.

Fix \(C \in \mathcal{C}_\sigma\). By Lemma~\ref{le:character}, the image of \(\widetilde{U}_H(C)\) lies in \(W_{H,\xi_C}^o\). This image is nonempty and both open and closed in \(W_{H,\xi_C}^o\), which is connected by Lemma~\ref{le:deck}. Hence \(\Phi\) maps \(\widetilde{U}_H(C)\) isomorphically onto \(W_{H,\xi_C}^o\). Since \(\Phi\) is bijective, each \(\xi \in \Xi_\sigma\) occurs for exactly one \(C\).
\end{proof}

\begin{corollary}\label{co:count}
The set \(\mathcal{C}_\sigma\) is a torsor under \(\Hom(I_\sigma,\mathbb{C}^*)\). In particular, \(\#\mathcal{C}_\sigma = [R^{\mathrm{sat}}:R]\).
\end{corollary}

\begin{proof}
This follows from Theorem~\ref{th:full} since multiplication by characters of \(I_\sigma\) acts simply transitively on \(\Xi_\sigma\).
\end{proof}

Let \(G_D\) be the group of cyclic permutations preserving the self-intersection numbers \(D_i^2\). The labeled deformation types in \(G_D\cdot\sigma\) give the same oriented deformation type. The number of smoothing components of this oriented deformation type is
\[
 [G_D:\operatorname{Stab}_{G_D}(\sigma)]\cdot |I_\sigma|.
\]
Indeed, each such permutation is realized by Lemma~\ref{le:rotate}, and a permutation does not change the boundary sublattice.

\section{The period map near the cusp}\label{sec:period}

Fix a smoothing component \(C\) of labeled deformation type \(\sigma\). The period map is a local isomorphism at every marked point over \(b \in C^s\) sufficiently near \(0\) (Lemma~\ref{le:torelli}). To prove that \(q_C\) is a finite surjective covering for all sufficiently large \(H\), we first characterize convergence to \(0\) in terms of the height \(h(y_q)\) (Proposition~\ref{pr:height}). We then consider sequences of marked points in \(\widetilde{U}_H(C)\) whose periods converge in \(T_H\). After passing to a subsequence, we realize the limiting period on the minimal resolution of the limiting fiber (Proposition~\ref{pr:cover}). For a limit in \(T_H^o\) the fiber is smooth, which proves properness of \(q_C\). Limits on the root hyperplanes allow us to realize configurations of rational double points on \(C\) (Corollary~\ref{co:adj}).

\subsection{Local Torelli}

The two pullbacks of \(\mathcal{P}\) to \(B_{\mathrm{red}}\times B_{\mathrm{red}}\) are proper, flat and surjective. By Schuster's theorem (see Fujiki~\cite[Section~1.1(b)]{Fujiki}), they admit a relative isomorphism space \(\mathcal{I}\). Let \(p_1,p_2\colon\mathcal{I} \to B_{\mathrm{red}}\) be the two projections and \(j\) the identity section.

\begin{lemma}\label{le:torelli}
Near \(j(0)\) the projection \(p_1\) is an isomorphism with inverse \(j\). At every \(b \in C^s\) sufficiently near \(0\), the reduced base \(B_{\mathrm{red}}\) is smooth of dimension \(\rank\Lambda\). For any local choice of marking, the period map is a local isomorphism at \(b\).
\end{lemma}

\begin{proof}
Let \(\delta_{P,b}\) be the Kodaira--Spencer map of \(\mathcal{P}|_{B_{\mathrm{red}}} \to B_{\mathrm{red}}\) at \(b\). At \(j(b)\) we have the exact sequence
\[
 0 \to H^0(P_b,\Theta_{P_b}) \to \ker dp_1
 \xrightarrow{dp_2} \ker(\delta_{P,b}) \to 0.
\]
Indeed, a vector in \(\ker d_{j(b)}p_1\) amounts to a first-order deformation of the target fiber together with a trivialization inducing the identity on \(P_b\). Two such trivializations differ by a global derivation.

Put \(x = j(0)\). Holomorphic vector fields on the compact space \(P\) generate local one-parameter groups. Since \(\Aut(P)\) is finite by Section~\ref{subsec:actions}, \(H^0(P,\Theta_P) = 0\). Also, \(\ker(\delta_{P,0}) = 0\) by semi-universality at \(p\) and the injectivity of \(T_0 B_{\mathrm{red}} \to T_0 B\). Thus \(\ker d_xp_1 = 0\).

Let \(J\) be the ideal of the identity section at \(x\). Since \(p_1\circ j = \id\), we have \(\mathcal{O}_{\mathcal{I},x} = p_1^*\mathcal{O}_{B_{\mathrm{red}},0}\oplus J\) and hence \(J/\mathfrak{m}_x J \simeq (\ker d_xp_1)^\vee = 0\). By Nakayama's lemma, \(J = 0\). Thus \(p_1\) is an isomorphism near \(x\) with inverse \(j\). Applying the exact sequence at \(j(b)\) proves the injectivity of \(\delta_{P,b}\) for all \(b\) near \(0\).

Now let \(b \in C^s\) be sufficiently near \(0\). By local Torelli for smooth anticanonical pairs~\cite[II.2.5]{Loo} (see also Engel and Friedman~\cite[Theorem~7.2 and Corollary~7.3]{EF}), a tangent vector in the kernel of the differential of the period map induces a trivial first-order deformation of \((Y_b,D)\). The trivialization descends to the contraction of \(D\). Indeed, it identifies the topological quotients, and the direct image of the structure sheaf is the structure sheaf of the contraction since the contraction is a product near \(D\) even over the dual numbers. Thus the induced deformation of \(P_b\) is trivial, so the tangent vector vanishes. By~\eqref{dim} we have
\[
 \rank\Lambda = \dim_b C \le \dim_{\mathbb{C}} T_b B_{\mathrm{red}} \le \rank\Lambda.
\]
Hence \(B_{\mathrm{red}}\) is smooth at \(b\) and the differential of the period map is an isomorphism.
\end{proof}

\subsection{A closed form on the resolution}\label{subsec:form}

Let \(b \in C\) and suppose that \(Z_b\) is smooth or has only rational double points. Let \(Y_b \to Z_b\) be the minimal resolution. In the singular case, pull back the finite Weyl group covers of the semi-universal bases of the rational double points and take a common finite base change. At a lift of \(b\) in the closure of the inverse image of \(C^s\), Brieskorn's simultaneous resolution~\cite{Brieskorn} gives a deformation of \((Y_b,D)\) to the nearby smooth pairs. Thus \(b_1(Y_b) = 0\). Since \(K_{Y_b} \sim -D\) by crepancy, \(Y_b\) is rational. The pair \((Y_b,D)\) has labeled deformation type \(\sigma\). Write \(q\) for its period in a marking and \(\Omega_b\) for the pullback of the logarithmic form.

Write \(z = x+iy\) and \(w = u+iv\) on the universal cover as in Section~\ref{sec:compact}. The forms \(dx/y\) and \(\theta_0\) are invariant under the covering transformations, where
\[
 \theta_0 = v dx-y du,\quad d\theta_0 = -\operatorname{Im}\Omega_0,\quad \Omega_0 = dz\wedge dw.
\]
Fix disjoint local embedding charts of the family \(\mathcal{P} \to B\) near \(p\) and \(e\). Choose nonnegative cutoff functions \(\chi_p,\chi_e\) supported in the respective charts and equal to one on open neighborhoods \(U_p,U_e\) of the corresponding points in the total space. Write \(\chi\) for the cutoff in either chart. Put \(t = yv\) and choose \(0 < T' < T\) so large that \(\{t \ge T'\}\cup\{p\} \subset U_p\) and \(\{t \le -T'\}\cup\{e\} \subset U_e\) on the central fiber.

Fix \(t_1 < -T\) and \(t_2 > T\). Transport the region \(t_1 \le t \le t_2\) to nearby fibers as in Section~\ref{sec:compact}, with all fiber derivatives continuous in the parameter. Denote by \(I_b\) the component of its complement in \(Z_b\) adjacent to the level \(t = t_2\). We use the same notation for its inverse image in \(Y_b\).

Fix \(T''\) with \(T' < T'' < T\). After shrinking \(B\), the complement in \(P_b\) of the transported open band \(-T'' < t < T''\) lies in \(U_p\cup U_e\). Otherwise, by properness, a sequence of points in the complement outside \(U_p\cup U_e\) with parameters tending to \(0\) would have a subsequence converging to a point of the central fiber with \(-T' < t < T'\). The collar trivialization then places these points in the transported open band for all sufficiently large indices, a contradiction. The levels \(t = T''\) and \(t = -T''\) lie in \(U_p\) and \(U_e\), respectively, by compactness and continuity. Since \(P_b\) is connected, every component of the complement meets one of these two levels. The levels are connected and \(U_p,U_e\) are disjoint. Hence \((\chi_p,\chi_e)\) equals \((1,0)\) on the side adjacent to \(t = T''\) and \((0,1)\) on the side adjacent to \(t = -T''\). Thus the fiberwise differentials of both cutoffs are supported in the fixed band \(-T'' \le t \le T''\). We use the same notation for the pullbacks of these functions to \(Z_b\) and \(Y_b\).

\begin{lemma}\label{le:form}
There is a closed real two-form \(\alpha_b\) on \(Y_b\) with
\[
 [\alpha_b] = -\frac{b_0}{2\pi}y_q \in \Lambda_{\mathbb{R}},
 \quad [\alpha_b]^2 \ge \frac12\int_{I_b}\Omega_b\wedge\overline{\Omega_b}.
\]
Its \((1,1)\)-part is semipositive and is positive definite outside the union of \(D\) and the curves contracted by \(Y_b \to Z_b\).
\end{lemma}

\begin{proof}
\emph{A primitive.} By the Wang sequence, the torus fiber of the link generates \(H_2(M_V\times[t_1,t_2],\mathbb{R})\), since the monodromy on the first homology of the torus has no eigenvalue one. With a suitable orientation it is homologous to the torus \(\gamma\) about a node of \(D\). By~\eqref{eq:normalize}, both \(\Omega_b\) and \(\Omega_0\) have period \(b_0\) on this torus. Hence \(-\operatorname{Im}(\Omega_b-\Omega_0)\) is exact. Integrating in \(t\) and applying \(d^*G\) at a fixed level, where \(G\) is the Green operator for a fixed metric on the link, gives a primitive tending to zero in \(C^1\). Adding it to \(\theta_0\), we obtain \(\theta_b\) with \(d\theta_b = -\operatorname{Im}\Omega_b\).

\emph{Positivity.} Choose a smooth function \(f\) increasing from zero to one, with \(f'\) even and positive on \((-T,T)\) and zero elsewhere. We choose \(c\) so that the terms involving \(f'\) in the differential of \(f\theta_0+c dx/y\) give a semipositive \((1,1)\)-form. Put
\[
 c(t) = -2\int_{-\infty}^t r f'(r) dr.
\]
Then \(c > 0\) on \((-T,T)\) and \(c = 0\) elsewhere. Since \(dt = v dy+y dv\) and \(c' = -2tf'\), we have
\begin{equation}\label{eq:positive}
 \begin{aligned}
 d(f\theta_0+c dx/y)
 &= -f\operatorname{Im}\Omega_0+f'dt\wedge(v dx-y du)
       -2tf'dt\wedge dx/y+c dx\wedge dy/y^2\\
 &= -f\operatorname{Im}\Omega_0+\frac{c}{y^2}dx\wedge dy
       +f'(v dx+y du)\wedge(v dy+y dv).
 \end{aligned}
\end{equation}
The last two summands are semipositive forms of type \((1,1)\). Their sum is positive definite on \((-T,T)\) since \(dz\) and \(v dz+y dw\) are linearly independent.

On the transported region take \(d(f\theta_b+c dx/y)\). Extend it by zero on the component containing \(D\) and by \(-\operatorname{Im}\Omega_b\) on \(I_b\). In each chart add a small positive multiple of
\[
 dd^c(\chi |P'|^2),\quad dd^c = i\partial\bar{\partial},
\]
where \(P'\) denotes the local embedding coordinates on \(P_b\) and \(\chi\) the corresponding cutoff function. Write \(c_p,c_e\) for the respective coefficients at \(p,e\) and pull the forms back to \(Y_b\).

The supports of the two differentials \(d\chi\) on \(P\) are compact subsets of \(\{-T < t < T\}\). Thus for sufficiently small \(c_p,c_e > 0\) the \((1,1)\)-part remains positive definite there by~\eqref{eq:positive}. Where the corresponding cutoff is one, the added form is a positive multiple of the pullback of the Euclidean K\"ahler form. Hence the \((1,1)\)-part is positive definite for \(t_1 \le t \le t_2\) on the central surface and, by compactness, on the transported region of each nearby fiber. Outside this region the pullback is positive definite off the curves contracted by \(Y_b \to P_b\). This proves the positivity assertion for the resulting form \(\alpha_b\).

\emph{The class and its square.} Denote by \(\kappa\) the sum of the corresponding multiples of \(d^c(\chi |P'|^2)\). On \(Y_b\setminus D\) we have
\begin{equation}\label{eq:primitive}
 d\eta_* = \alpha_b+\operatorname{Im}\Omega_b,\quad
 \eta_* = (f-1)\theta_b+c dx/y+\kappa.
\end{equation}
On \(I_b\) the first two terms extend by zero. On the other component of the complement, with \(D\) removed, their sum extends as \(-\theta_b\), where we extend \(\theta_b\) by integration in \(t\). Since \(\alpha_b\) restricts to zero on each \(D_i\), its class belongs to \(\Lambda_{\mathbb{R}}\). Integrating~\eqref{eq:primitive} over a lift of \(a \in \Lambda\) gives
\[
 (a,[\alpha_b]) = -\operatorname{Im}\int_{\widetilde{a}}\Omega_b
 = -\frac{b_0}{2\pi}(a,y_q)
\]
by~\eqref{int}. The pairing on \(\Lambda\) is nondegenerate, which proves the formula for the class.

Write \(\alpha_b = \omega_*+\psi_*+\overline{\psi_*}\) with \(\omega_*\) of type \((1,1)\) and \(\psi_*\) of type \((2,0)\). Since \(\omega_*\) is semipositive and \(\psi_* = -\Omega_b/(2i)\) on \(I_b\), we obtain
\[
 [\alpha_b]^2 = \int_{Y_b}\omega_*^2+2\int_{Y_b}\psi_*\wedge\overline{\psi_*}
 \ge 2\int_{I_b}\psi_*\wedge\overline{\psi_*}
 = \frac12\int_{I_b}\Omega_b\wedge\overline{\Omega_b}.
 \qedhere
\]
\end{proof}

The class \([\alpha_b]\) has positive square and pairs positively with every ample class. Since \(b_0 < 0\), the sign convention in~\eqref{int} places \(y_q\) in the component of the positive cone of \(L_{\mathbb{R}}\) containing the ample classes.

\subsection{Limiting fibers and roots}

\begin{corollary}\label{co:bounded}
Let \(b_j \in C^s\) tend to \(b\) and let \(q_j\) be their periods. If \(y_{q_j}^2\) is bounded, every singularity of \(Z_b\) is a rational double point.
\end{corollary}

\begin{proof}
By Lemma~\ref{le:form}, the integrals of \(\Omega_{b_j}\wedge\overline{\Omega_{b_j}}\) over \(I_{b_j}\) are uniformly bounded. Passing to the limit on compact subdomains and exhausting the regular part of \(I_b\), we obtain a finite integral there. All singularities of \(Z_b\) lie in \(I_b\) after shrinking the base.

At a noncanonical point the pullback of \(\Omega_b\) to a resolution has a pole of integral order \(m \ge 1\) along some divisor, since \(\Omega_b\) generates the dualizing sheaf there. Near a general point of the divisor the integral diverges as \(\int_0^\epsilon r^{1-2m} dr\). Hence the singularities are canonical, that is, rational double points.
\end{proof}

Engel and Friedman~\cite[Lemma~9.1 and Proposition~9.8]{EF} relate roots of trivial period to exceptional curves on nearby fibers of a Type~III degeneration. For the resolution \(Y_b\) of a fiber as in Lemma~\ref{le:form}, we use the positivity of the \((1,1)\)-part of \(\alpha_b\) off \(D\) and the exceptional curves to identify the roots of the exceptional lattice.

\begin{lemma}\label{le:roots}
The roots of the lattice generated by the exceptional curves of \(Y_b \to Z_b\) are precisely the classes \(a \in \Lambda\) with \(a^2 = -2\) and \(q(a) = 1\).
\end{lemma}

\begin{proof}
Let \(a\) satisfy these conditions. Choose an ample divisor \(H'\) and change the sign of \(a\) if necessary so that \(a\cdot H' \ge 0\). Since \(H'\cdot D > 0\) and \(\mathcal{O}_{Y_b}(a)|_D\) is trivial, one of \(a\) and \(-a\) is effective by Friedman~\cite[Lemma~2.4(ii)]{FrAmple}.

By~\eqref{int}, \((a,y_q) = 0\). Thus the integral of \(\alpha_b\) over an effective representative vanishes by Lemma~\ref{le:form}. Only the \((1,1)\)-part contributes, so the divisor is supported on \(D\) and the exceptional curves of the minimal resolution \(Y_b \to Z_b\). Its part on \(D\) is orthogonal to every \(D_i\) and hence vanishes by negative definiteness. Conversely, the curves contracted by \(Y_b \to Z_b\) are disjoint from \(D\). Thus every root of the lattice they generate has trivial period.
\end{proof}

\subsection{The resolution of a fiber with a noncanonical singularity}\label{subsec:curve}

Let \(b_j \in C^s\) tend to a nonzero parameter \(b\). Let \(q_j\) be their periods and suppose that \(y_{q_j} \in \mathcal{K}\). To bound \(h(y_{q_j})\) along a subsequence, it suffices to find nonzero classes \(a_j \in \mathcal{K}^*\cap\Lambda\) whose periods converge to a nonzero limit. Indeed,
\[
 h(y_{q_j}) \le (a_j,y_{q_j}) = -\log|q_j(a_j)| = O(1).
\]
When \(Z_b\) has a noncanonical singularity, we obtain these classes from a \((-1)\)-curve \(E\) on its minimal resolution (Lemma~\ref{le:curve}). In the proof of Proposition~\ref{pr:height} we extend \(E\) to nearby smooth fibers. Since \(E\cdot D = 1\), we project its class to \(\Lambda_{\mathbb{Q}}\) along \(R_{\mathbb{Q}}\) and clear denominators.

Engel and Friedman~\cite[the paragraph following Remark~0.10]{EF} observe that a deformation of a cusp has at most one nonrational singularity, which is then a cusp or a simple elliptic singularity. We give an argument on the minimal resolution that also allows us to locate the \((-1)\)-curve needed in Proposition~\ref{pr:height}.

Suppose that \(b \ne 0\) is sufficiently near \(0\) and that \(Z_b\) has a noncanonical singularity. Let \(g\colon S_b \to Z_b\) be the minimal resolution. Since \(\omega_{Z_b}(D) \simeq \mathcal{O}_{Z_b}\), we have
\begin{equation}\label{anti}
 -K_{S_b} \sim D+A
\end{equation}
for an integral exceptional divisor \(A\).

\begin{lemma}\label{le:noncanonical-cycle}
The surface \(S_b\) is of class VII. The divisor \(A\) is a smooth elliptic curve or a cycle of rational curves. Its support is the union of the exceptional sets over the noncanonical points.
\end{lemma}

\begin{proof}
Adjunction and minimality give \(A\cdot F = -K_{S_b}\cdot F \le 0\) for every exceptional component \(F\). Write \(A = A_+-A_-\) with \(A_+\) and \(A_-\) effective and without common components. If \(A_- \ne 0\), negative definiteness gives \(0 \ge A\cdot A_- \ge -A_-^2 > 0\). Thus \(A\) is effective, and any exceptional component meeting its support belongs to it. Hence the support of \(A\) consists of the exceptional sets over the noncanonical points. In particular, \(A \ne 0\) and \(D\cap A = \varnothing\).

By adjunction, \(\omega_A \simeq \mathcal{O}_A\). The exact sequence
\[
 H^1(S_b,\mathcal{O}_{S_b}) \to H^1(A,\mathcal{O}_A) \to
 H^2(S_b,\mathcal{O}_{S_b}(-A)) \simeq H^0(S_b,\mathcal{O}_{S_b}(-D))^\vee = 0
\]
gives \(h^1(S_b,\mathcal{O}_{S_b}) \ge h^1(A,\mathcal{O}_A) = h^0(A,\mathcal{O}_A) \ge 1\). By~\eqref{anti}, the Kodaira dimension of \(S_b\) is \(-\infty\). If \(S_b\) were ruled over a curve of positive genus, \(D\) would lie in a single fiber. This is impossible since every reduced fiber is a tree of smooth rational curves. By the Enriques--Kodaira classification, \(S_b\) is of class VII. Hence \(b_1(S_b) = h^1(S_b,\mathcal{O}_{S_b}) = 1\), and equality holds throughout.

The natural map \(H^1(S_b,\mathbb{R}) \to H^1(S_b,\mathcal{O}_{S_b})\) is injective. Indeed, if a real cocycle is a coboundary of local holomorphic functions, their imaginary parts give a global pluriharmonic function, which is constant. Thus the real parts are locally constant. The complex linear extension is therefore surjective. Its composite with the surjection onto \(H^1(A,\mathcal{O}_A)\) factors through \(H^1(A,\mathbb{C})\). In particular \(b_1(A) > 0\).

Let \(G\) be the incidence graph of the components and singular points of \(A_{\mathrm{red}}\), with one edge for each local branch. Since \(b_1(A) > 0\), the normalization sequence for \(A_{\mathrm{red}}\) shows that some component has positive geometric genus or \(G\) contains a cycle. In either case \(A\) contains a connected reduced subcurve \(J\) of positive arithmetic genus. For any such \(J\), duality for the closed inclusion gives
\[
 0 \ne H^0(J,\omega_J)
 = H^0(A,\mathcal{H}om_A(\mathcal{O}_J,\omega_A))
 \subset H^0(A,\omega_A) \simeq \mathbb{C}.
\]
The ideal of \(J\) in \(A\) annihilates the image. Every nonzero section on the right is nowhere zero, so this ideal vanishes. Thus \(A = J\) is reduced and connected, and no proper connected subcurve has positive arithmetic genus.

Let \(\widetilde{A}_i\) be the normalization of the \(i\)-th component of \(A\) and let \(r_p\) be the number of branches at \(p\). The normalization formula gives
\[
 1 = \sum_i g(\widetilde{A}_i)+b_1(G)+\sum_{p \in \operatorname{Sing} A}(\delta_p-r_p+1).
\]
Since \(b_1(A) > 0\), the first two terms have positive sum. At each singular point the formula for \(\delta_p\) in terms of the branches and their pairwise intersections gives \(\delta_p \ge r_p(r_p-1)/2 \ge r_p-1\). Hence \(\delta_p = r_p-1\) at each singular point, which forces \(r_p = 2\) and \(\delta_p = 1\). Thus all singular points are nodes. A smooth rational component meeting the remaining components only once could be removed without changing the arithmetic genus, contradicting the preceding paragraph. Hence \(A\) is a smooth elliptic curve or a cycle of rational curves, possibly a single nodal curve.
\end{proof}

\begin{lemma}\label{le:curve}
On \(S_b\) there is a \((-1)\)-curve meeting \(D\) once and disjoint from the exceptional set of every noncanonical point.
\end{lemma}

\begin{proof}
Let \(D_0,A_0\) be the images of \(D,A\) on a minimal model of \(S_b\). We claim that at least one blowup from this model to \(S_b\) has its center on the image of \(D\) at that stage.

At each contraction, a \((-1)\)-curve which is not a component of the anticanonical divisor meets it transversely at a single smooth point by adjunction and~\eqref{anti}. Contracting a \((-1)\)-component of a cycle joins the two adjacent branches at a node, even for a cycle of length two. Thus the two divisors remain disjoint and their sum remains anticanonical. Neither disappears, since neither a nodal curve nor a smooth elliptic curve is an exceptional curve of the first kind.

Suppose that no blowup is centered on the successive images of \(D\). Then \(D_0^2 = D^2 < 0\). The minimal surface of class VII has positive second Betti number, so it has algebraic dimension zero by Kodaira's classification. If \(A_0\) were elliptic, then \(h^1(\mathcal{O}_{A_0+D_0}) = 2\), whereas \(h^1(\mathcal{O}_{Z'}) \le 1\) for every proper effective subdivisor \(Z'\) of \(A_0+D_0\). Hence \(D_0^2 = 0\) by Nakamura~\cite[Lemma~(2.12), case~(2.12.2)]{Nakamura}, a contradiction. Thus \(A_0\) is a cycle. By Nakamura's duality theorems~\cite[Theorems~(6.1) and~(6.8)]{Nakamura}, it is dual to \(D_0\) and \(A_0^2 = -d\).

Let \(k\) be the number of blowups. All their centers lie on the successive images of \(A\). For the \(i\)-th blowup \(\pi_i\), let \(F_i\) be the exceptional curve and \(A_{i-1},A_i\) the images of \(A\) before and after the blowup. Then \(A_i = \pi_i^*A_{i-1}-F_i\), whether the center is a node or a smooth point. Hence \(-A^2 = d+k\). Since \(g\) is minimal and \(d \ge 4\), the cusp obtained by contracting \(A\) has embedding dimension \(d+k\) by Laufer's formula in Section~\ref{subsec:labeled}. Lifting the coordinates of an embedding of \((V,0)\) in \(\mathbb{C}^d\) gives a relative local embedding. Hence \(d+k \le d\) and \(k = 0\).

Thus \(A\) is dual to \(D\), so the cusp obtained by contracting \(A\) is isomorphic to \((V,0)\) by tautness~\cite[p.~139, type~V]{LauferTaut}. By the form of Teissier's theorem proved by Hauser and M\"uller~\cite[Corollary~2]{HM}, the original singularity occurs only over the origin in its semi-universal deformation. Hence \(b = 0\), a contradiction.

Take the last blowup centered on the image of \(D\). Its center cannot be a node, since the exceptional curve would then be a \((-1)\)-component of \(D\), contrary to the minimality of the resolution of the dual cusp. Thus its center is a smooth point. All subsequent centers lie on the images of \(A\), away from this exceptional curve. The assertion follows from Lemma~\ref{le:noncanonical-cycle}.
\end{proof}

\subsection{The period in several variables}

To apply~\eqref{arc} to arbitrary sequences tending to \(0\), take a log resolution of \((C,C\setminus C^s)\) which is an isomorphism over \(C^s\). This is possible by Lemma~\ref{le:torelli} and Temkin~\cite[Theorems~1.1.11 and~1.1.13]{Temkin}. In a polydisc centered at a point over \(0\), choose coordinates \(z_1,\ldots,z_k,w_1,\ldots,w_l\) such that the reduced inverse image of \(C\setminus C^s\) has equation \(z_1\cdots z_k = 0\).

Engel and Friedman~\cite[Remark~6.4]{EF} describe the logarithmic expansion of the period in several variables and its restriction to arcs with prescribed orders of contact when the general fiber over each boundary component is \(d\)-semistable. On the log resolution above we derive the expansion from the one-parameter formula~\eqref{arc}.

\begin{lemma}\label{le:period-expansion}
After a finite base change \(z_i = \zeta_i^{N_i}\) with suitable positive integers \(N_i\), we can choose a marking on \(\zeta_1\cdots\zeta_k \ne 0\). Denote the new coordinates again by \(z_i\). For \(a \in \Lambda\) the periods have the form
\begin{equation}\label{mono}
 q(a) = \prod_{i = 1}^k z_i^{(a,\lambda_i)}\exp(g_a(z,w)),\quad
 \lambda_i \in \Lambda^\vee\cap\overline{\mathcal{K}},\quad
 \sum_i\lambda_i \in \mathcal{K},
\end{equation}
where \(g_a\) is holomorphic on the entire polydisc and additive in \(a\). The closure is taken in \(\Lambda_{\mathbb{R}}\).
\end{lemma}

\begin{proof}
Let \(G_i\) be the monodromy on the Picard lattice around \(z_i = 0\). The \(G_i\) commute. For any positive integers \(n_i\), the arc \(z_i = s^{n_i}\), \(w = 0\) induces a one-parameter smoothing of \((V,0)\). By~\eqref{arc}, the product \(\prod_i G_i^{n_i}\) has finite order. Taking all \(n_i = 1\) and then increasing a single \(n_i\) by one gives two commuting elements of finite order whose quotient is \(G_i\). Thus we may take \(N_i\) to be the order of \(G_i\).

On this cover the winding number of \(q(a)\) around \(z_i = 0\) is additive in \(a\). Write it as \((a,\lambda_i)\) with \(\lambda_i \in \Lambda^\vee\). Dividing \(q(a)\) by the monomial in~\eqref{mono} gives a function with a single-valued logarithm \(g_a\) off the coordinate divisors. We choose logarithms on a basis of \(\Lambda\) and extend additively.

To prove that \(g_a\) extends across the divisors, consider the arcs
\[
 z_i = A_i s^{n_i},\quad w_j = B_j s^{p_j},
\]
where the exponents are positive integers and the coefficients vary independently in small annuli. Along each arc the quotient by the monomial has winding number zero. By~\eqref{arc} it extends as a unit after a finite base change \(s = t^N\). Hence its Laurent expansion in \(s\) has no negative powers and has nonzero constant term. A logarithm of this unit differs from \(g_a\) on the punctured disc by a constant in \(2\pi i\mathbb{Z}\). Thus \(g_a\) extends along each arc.

Write \(g_a = \sum_{u,v} c_{u,v}z^u w^v\) off the coordinate divisors, with \(u \in \mathbb{Z}^k\) and \(v \in \mathbb{Z}_{ \ge 0}^l\). For each \(m < 0\), the coefficient of \(s^m\) along the arc vanishes, giving
\[
 \sum_{u\cdot n+v\cdot p = m} c_{u,v}A^u B^v = 0.
\]
Indeed, on a fixed small circle in \(s\) the series converges normally for \(A,B\) in compact subannuli. Since the identity holds on a product of annuli in \(A,B\), uniqueness of the Laurent expansion implies that \(c_{u,v} = 0\) whenever \(u\cdot n+v\cdot p < 0\). If \(u_i < 0\), this inequality holds for \(n_i\) sufficiently large with the other weights fixed. Thus \(g_a\) extends holomorphically.

By~\eqref{arc}, \(\sum_i n_i\lambda_i \in \mathcal{K}\) for all positive integral weights, since a further power substitution multiplies this vector by a positive integer. Take all weights equal to one to obtain the assertion on the sum. Dividing by \(n_i\) and letting \(n_i \to \infty\) with the other weights fixed gives \(\lambda_i \in \overline{\mathcal{K}}\).
\end{proof}

\subsection{A criterion for convergence to the origin}

\begin{proposition}\label{pr:height}
Let \(b_j \in C^s\) tend to \(b\) in a sufficiently small representative of \(C\), and let \(q_j\) be their periods in arbitrary markings. Then \(b = 0\) if and only if \(y_{q_j} \in \mathcal{K}\) for all large \(j\) and \(h(y_{q_j}) \to +\infty\).
\end{proposition}

\begin{proof}
Suppose first that \(b = 0\). By properness of the resolution and finiteness of the local covers, every subsequence has a further subsequence whose lifts converge to the center of a polydisc as in Lemma~\ref{le:period-expansion}. Since \(\mathcal{K}\) and \(h\) are \(\Gamma\)-invariant, we may work in the marking of that lemma.

Fix a Euclidean norm on \(\Lambda_{\mathbb{R}}\). The real parts of \(g_a\) for \(a\) in a basis of \(\Lambda\) are bounded on a smaller polydisc. Extending linearly in \(a\), we obtain from~\eqref{mono}, for \(v \in \mathcal{K}^*\),
\[
 \begin{aligned}
 (v,y_q)
 &\ge \min_i(-\log|z_i|)\left(v,\sum_i\lambda_i\right)-C_0\|v\|\\
 &\ge \left(c_0\min_i(-\log|z_i|)-C_0\right)\|v\|.
 \end{aligned}
\]
Here the first inequality uses \((v,\lambda_i) \ge 0\) for each \(i\), and the second holds for some \(c_0 > 0\) since \(\sum_i\lambda_i\) lies in the open cone \(\mathcal{K}\). As the lifts converge to the center, the coefficient of \(\|v\|\) tends to infinity. Thus \(y_q \in \mathcal{K}\) eventually by convex duality, and \(h(y_q) \to +\infty\) by discreteness of \(\Lambda\). This proves both assertions for the original sequence.

Conversely, suppose that \(b \ne 0\) and that \(y_{q_j} \in \mathcal{K}\) for all large \(j\). If \(Z_b\) is smooth or has only rational double points, take a simultaneous resolution as in Section~\ref{subsec:form} and a convergent subsequence of lifts of the \(b_j\). In a local marking choose a class in \(\Lambda\) lying in the chosen positive cone of \(\Lambda_{\mathbb{R}}\). It belongs to \(\mathcal{K}^*\) and its period extends as a holomorphic unit. Thus \(h(y_{q_j})\) is bounded along this subsequence by Section~\ref{subsec:curve}.

Suppose that \(Z_b\) has a noncanonical point. As in Section~\ref{subsec:form}, resolve the rational double points of \(Z_b\) simultaneously after a finite base change, leaving the noncanonical points unchanged. The local resolutions are isomorphisms away from the relative exceptional sets and thus glue to the unchanged family outside their neighborhoods. Choose a convergent subsequence of lifts of the \(b_j\). Take the \((-1)\)-curve \(E\) of Lemma~\ref{le:curve}. Since it is disjoint from the exceptional sets over the noncanonical points, it lies in the relative smooth locus of the partially resolved family.

Consider the relative Douady space of this family~\cite[Theorem~2]{Pourcin}. Since \(N_{E/S_b} \simeq \mathcal{O}_{\mathbb{P}^1}(-1)\), we have \(H^i(E,N_{E/S_b}) = 0\) for \(i = 0,1\). Across a small extension, the vanishing of \(H^1\) allows us to adjust local lifts of the defining equations of \(E\) so that the divisors glue, and the vanishing of \(H^0\) gives uniqueness. Thus the projection is \'etale at \([E]\), and \(E\) extends uniquely as a relative divisor near the chosen lift of \(b\).

Let \(Q_D\) be the intersection matrix of \(D\) and put \(d_E = (E\cdot D_i)_i\). Choose a positive integer \(m\) such that
\[
 e_E = m\left(E-\sum_i(Q_D^{-1}d_E)_iD_i\right)
\]
is integral. On each nearby smooth fiber this divisor is orthogonal to every \(D_i\). The argument at the beginning of the proof of Lemma~\ref{le:noncanonical-cycle}, applied to the rational divisor supported on \(D\) with coefficients \(-Q_D^{-1}d_E\), shows that these coefficients are nonnegative. Hence \(e_E\) is effective and nonzero. The curve \(E\) remains a \((-1)\)-curve, so by Friedman's description of the generic ample cone~\cite[Definition~5.4 and Lemma~5.5]{Fr} we have
\[
 (e_E,y) = m(E,y) \ge 0\quad(y \in \mathcal{K}).
\]
Thus \(e_E \in \mathcal{K}^*\cap\Lambda\). The line bundle of this relative divisor restricts to a line bundle of multidegree zero on \(D\), even at the limiting parameter. Its period is therefore a holomorphic unit. Applying the estimate of Section~\ref{subsec:curve} to the classes of \(e_E\) in the given markings shows that \(h(y_{q_j})\) is bounded along the chosen subsequence.
\end{proof}

\subsection{Properness of the period map}

Choose a representative of \(C\) in an open ball whose closure lies in the region where the preceding results hold. Recall from Section~\ref{sec:application} that \(U_H(C)\) consists of the points of \(C^s\) whose period lies in \(T_H^o\) for one, hence for every, marking. Let \(\widetilde{U}_H(C)\) be its inverse image under the covering \(\widetilde{C}^s \to C^s\).

\begin{proposition}\label{pr:cover}
For all sufficiently large \(H\), the period map
\[
 q_C\colon\widetilde{U}_H(C) \to T_H^o
\]
is a finite surjective covering. For each such \(H\) there is a neighborhood \(\mathcal{U}\) of \(0\) with \(C^s\cap \mathcal{U} \subset U_H(C)\). For every neighborhood \(N\) of \(0\) in \(C\), we have \(U_H(C) \subset N\) for all sufficiently large \(H\).

Let \(H\) be sufficiently large. If the periods of \((b_j,m_j) \in \widetilde{U}_H(C)\) converge to \(q \in T_H\), some subsequence of the \(b_j\) converges to a point \(b \in C\) such that \(Z_b\) has at most rational double points and its minimal resolution has period \(q\) in a suitable marking.
\end{proposition}

\begin{proof}
Proposition~\ref{pr:height} and Lemma~\ref{le:roots} give the inclusion \(C^s\cap \mathcal{U} \subset U_H(C)\) for \(\mathcal{U}\) sufficiently small. If \(U_H(C)\) met the complement of a fixed smaller ball for arbitrarily large \(H\), we could choose a sequence \(H_j \to \infty\) and points \(b_j \in U_{H_j}(C)\) converging to a nonzero parameter in the closed ball. This contradicts Proposition~\ref{pr:height}. In particular, \(\overline{U_H(C)}\) is compact in the chosen representative for large \(H\).

Fix such an \(H\) and let \((b_j,m_j) \in \widetilde{U}_H(C)\) have periods \(q_j \to q \in T_H\). After passing to a subsequence, we may assume that \(b_j \to b\) in the open ball. Since \(y_{q_j}^2 \to y_q^2\), Corollary~\ref{co:bounded} shows that \(Z_b\) has at most rational double points. Take a simultaneous resolution as in Section~\ref{subsec:form} and pass to a convergent subsequence of lifts of the \(b_j\). A local marking induces markings \(m'_j\) in which the periods \(q'_j\) converge to the period \(q'\) of the minimal resolution of \(Z_b\).

Write \(m_j = m'_j\circ g_j^{-1}\) with \(g_j \in \Gamma\). Then \(q_j = q'_j\circ g_j^{-1}\) and \(y_{q_j} = g_j y_{q'_j}\). Both sequences of vectors converge, and their limits satisfy \(y_{q'}^2 = y_q^2 > 0\). Thus the two sequences lie in compact subsets of the chosen positive cone. The integral isometries preserving this cone act properly on it since the stabilizer of a point of the unit hyperboloid in the real orthogonal group is compact. Moreover, \(\Gamma\) acts faithfully on \(\Lambda\), since it fixes \(R\) pointwise and \(R+\Lambda\) has full rank in \(L\). Hence \(g_j = g\) on a further subsequence. Precomposing the local marking with \(g^{-1}\) gives a marking in which the minimal resolution of \(Z_b\) has period \(q\).

Suppose now that \(q \in T_H^o\). By Lemma~\ref{le:roots}, an exceptional curve of the minimal resolution would give a class \(\alpha \in \Lambda\) with \(\alpha^2 = -2\) and \(q(\alpha) = 1\). Since \(y_q \in \alpha^\perp\cap\mathcal{K}\), we would have \(\alpha \in \mathcal{R}\), contrary to \(q \in T_H^o\). Thus \(b \in C^s\), and the marking just obtained at \(b\) is the limit of the \(m_j\) along the chosen subsequence. This proves that \(q_C\) is proper. It is a local isomorphism by Lemma~\ref{le:torelli}. Since its source is nonempty and \(T_H^o\) is connected, \(q_C\) is a finite surjective covering.
\end{proof}

\subsection{Configurations of rational double points on a smoothing component}\label{sec:adj}

Following Engel and Friedman~\cite[Definition~0.8]{EF}, we say that a negative definite sublattice \(\Upsilon\) of \(\Lambda\) is \emph{good} if it is generated by \(\Upsilon\cap\mathcal{R}\) and there exists a character \(\varphi\) of \(\Lambda\) such that
\[
 \ker\varphi\cap\mathcal{R} = \Upsilon\cap\mathcal{R}.
\]
The corresponding configuration of rational double points has the Dynkin type of the root system \(\Upsilon\cap\mathcal{R}\).

\begin{corollary}\label{co:adj}
The Dynkin type associated to a good negative definite sublattice occurs on every smoothing component of the given oriented deformation type.
\end{corollary}

\begin{proof}
Fix a component \(C\) of the prescribed oriented deformation type. After a cyclic relabeling, parallel transport to a fiber over \(C^s\) identifies the reference lattice with the Picard lattice of that fiber and preserves the roots and \(\mathcal{K}\). We use this labeling for \(C\) and the corresponding character \(\xi_C\) throughout the proof.

For \(H\) sufficiently large, Theorem~\ref{th:full} gives a holomorphic map \(W_{H,\xi_C}^o \to C\) by sending an extended period to its parameter. We first extend this map across the root hyperplanes. Define \(W_{H,\xi_C}\) by allowing the restriction to \(\Lambda\) to lie in \(T_H\). Restriction gives a finite covering \(W_{H,\xi_C} \to T_H\), so the source is smooth. The image of the original map is \(U_H(C)\), whose closure is compact in \(C\) by Proposition~\ref{pr:cover}. In a local embedding of \(C\), the coordinate functions are therefore bounded. They extend across the locally finite union of hypersurfaces \(\Phi(\alpha) = 1\), \(\alpha \in \mathcal{R}\), by the Riemann extension theorem. By continuity the resulting map \(b_H\) takes values in \(\overline{U_H(C)}\), and by uniqueness \(b_{H'} = b_H|_{W_{H',\xi_C}}\) for \(H' > H\).

For \(\Phi \in W_{H,\xi_C}\) put \(q = \Phi|_\Lambda\) and \(b = b_H(\Phi)\). Approximate \(\Phi\) by points of \(W_{H,\xi_C}^o\). By Proposition~\ref{pr:cover}, \(Z_b\) has at most rational double points and its minimal resolution has period \(q\) in a suitable marking. By Lemma~\ref{le:roots}, the roots of its exceptional lattice are precisely \(\ker q\cap\mathcal{R}\). Indeed, every class of square \(-2\) in \(\ker q\) is orthogonal to \(y_q \in \mathcal{K}\), hence is a root.

As in the proof of Engel and Friedman~\cite[Theorem~9.9(i)]{EF}, choose a character \(\varphi\) of \(\Lambda\) with \(\ker\varphi\cap\mathcal{R} = \Upsilon\cap\mathcal{R}\). By~\cite[Lemma~9.2]{EF}, \(\mathcal{K}\) meets \(\Upsilon^\perp\). Since \(\Upsilon^\perp\) is rational and \(\mathcal{K}\) is an open cone, choose \(\mu \in \mathcal{K}\cap\Lambda\cap\Upsilon^\perp\). By divisibility of \(\mathbb{C}^*\), the character on \(R^{\mathrm{sat}}\oplus\Lambda\) given by \(\xi_C\) and \(\varphi\) extends to a character \(\Psi\) of \(L\). Put
\[
 \Phi_s(\ell) = \Psi(\ell)s^{(\ell,\mu)}\quad(\ell \in L),\quad q_s = \Phi_s|_\Lambda.
\]
Then \(\Phi_s|_{R^{\mathrm{sat}}} = \xi_C\) and \(y_{q_s} = y_\varphi-(\log|s|)\mu\). Hence \(\Phi_s \in W_{H,\xi_C}\) for all sufficiently small \(s \ne 0\), and \(h(y_{q_s}) \to \infty\) as \(s \to 0\).

By the local finiteness argument in Lemma~\ref{le:ray}, every root in \(\ker q_s\) is orthogonal to \(\mu\) for all sufficiently small \(s \ne 0\). Since \(q_s = \varphi\) on \(\Lambda\cap\mu^\perp\) and \(\Upsilon \subset \mu^\perp\), we have
\[
 \ker q_s\cap\mathcal{R} = \ker\varphi\cap\mathcal{R} = \Upsilon\cap\mathcal{R}.
\]
Thus \(Z_{b_H(\Phi_s)}\) has the prescribed configuration.

For each \(H' > H\), we have \(b_H(\Phi_s) = b_{H'}(\Phi_s) \in \overline{U_{H'}(C)}\) for all sufficiently small \(s \ne 0\). Given a neighborhood of \(0\), apply Proposition~\ref{pr:cover} to a smaller neighborhood whose closure lies in the given one. It follows that \(b_H(\Phi_s) \to 0\). The map \(s \mapsto b_H(\Phi_s)\) therefore extends holomorphically across \(0\) and gives the desired arc on \(C\).
\end{proof}

\section{Logarithmic forms and volumes of graphs}\label{sec:volume}\label{sec:bands}

Under the hypotheses of Theorem~\ref{th:ext}, let \(G_s\) be the graph of \(\overline{F}_s\colon P_{1,s} \to P_{2,s}\). We shall show that the graphs \(G_s\) converge to the diagonal in \(P\times P\).

To apply Bishop's compactness theorem we need a uniform bound for \(\operatorname{vol}(G_s)\). Equip the contracted families \(\mathcal{P}_i\) with Hermitian metrics obtained from local embeddings and a partition of unity. Their pullbacks to the resolutions may degenerate along \(D\).

By Proposition~\ref{pr:graphmix}, it suffices to bound the measure \(R_s\) of the part of \(G_s\) near \((p,e)\) and \((e,p)\), computed using the logarithmic two-form on the first surface. We express \(R_s\) in terms of a mixed integral on \(G_s\). The preliminary bound \(R_s = O(1+(-\log|s|)^2)\) in~\eqref{eq:Rlimit} ensures that, for fixed sufficiently small \(\varepsilon > 0\), the coordinates of Lemma~\ref{le:bands} cover the region \(t \le 4\varepsilon R_s\) used in Section~\ref{sec:scale}.

\subsection{Coordinates near the two cusps}

In the coordinates of Section~\ref{sec:compact}, write
\[
 z = x+iy,\quad w = u+iv,\quad X_0 = (x,u) \bmod M,\quad t = yv.
\]
The limits \(t \to +\infty\) and \(t \to -\infty\) correspond to \(p\) and \(e\), respectively. Recall that \(A = \operatorname{diag}(a,a^{-1})\) with \(a > 1\) and \(\Omega_0 = dz\wedge dw\). Since \(F_s\) fixes \(D\) pointwise, the normalization~\eqref{eq:normalize} gives, off \(D\),
\begin{equation}\label{eq:volpreserve}
 F_s^*\Omega_{2,s} = \Omega_{1,s},\quad F_s^*d\mu_2 = d\mu_1,\quad
 d\mu_i = \Omega_{i,s}\wedge\overline{\Omega_{i,s}}.
\end{equation}
In Sections~\ref{sec:volume}--\ref{sec:bounded} we use \(L\) for \(-\log|s|\) in place of the earlier lattice notation. We omit the index \(i\) in estimates that apply to either family.

Near \(e\) the family is a product. Near \(p\) embed the family in \(\mathbb{C}^N\times\Delta\) over \(\Delta\), with \(p = (0,0)\). Write \(\zeta = (\zeta_1,\ldots,\zeta_N)\) and put \(\delta = |\zeta|\). At a smooth point \(\zeta\) of \(P\) we compute \(D_\zeta^k\) in the local coordinates given by orthogonal projection onto \(T_\zeta P\).

\begin{lemma}\label{le:normalshift}
There are constants \(r_0,c_0,m > 0\) such that for \(0 < r < r_0\) and \(|s| \le c_0r^m\) the region \(r \le |\zeta| \le r_0\) in \(P\) embeds differentiably in \(P_s\) by a map \(\zeta \mapsto \zeta+\xi(\zeta,s)\) with
\begin{equation}\label{eq:normalshift}
 \xi(\zeta,s) \perp T_\zeta P,\quad
 |D_\zeta^k\xi(\zeta,s)| \le C_k |s|\delta^{-m_k}\quad (0 \le k \le 3).
\end{equation}
The constants \(C_k,m_k\) are independent of \(r,s\) and \(\zeta\).
\end{lemma}

\begin{proof}
Choose equations \(Q(\zeta,s) = 0\) generating the ideal of the family in a polydisc. On the central surface the minors of order \(N-2\) of \(Q_\zeta(\zeta,0)\) have no common zero away from the origin. By the analytic Nullstellensatz, at each point some minor has absolute value at least \(c_1\delta^n\), with \(c_1,n\) independent of the point. Let \(Q'\) consist of the corresponding \(N-2\) equations. Their differential in \(\zeta\) vanishes on \(T_\zeta P\), and its restriction \(J\) to the Hermitian normal space satisfies \(\|J^{-1}\| \le C\delta^{-n}\). Indeed, the differential on the selected coordinate plane is the composition of the orthogonal projection with \(J\).

\emph{Existence and estimates.} On the normal space consider the map
\[
 \xi \mapsto \xi-J^{-1}Q'(\zeta+\xi,s).
\]
On the ball of radius \(h\) the Lipschitz constant is at most \(C\delta^{-n}(h+|s|)\), and the value at zero has norm at most \(C\delta^{-n}|s|\). For \(h = c_2\delta^n\), \(|s| \le c_3\delta^{2n}\) and \(c_2,c_3\) sufficiently small, the map takes the closed ball into itself with Lipschitz constant less than \(1/2\). Its fixed point is holomorphic in \(s\) and has norm at most \(2C\delta^{-n}|s|\).

Near \((\zeta,0)\) the family and the zero set of \(Q'\) are smooth of the same dimension, so they coincide there. By analytic continuation the remaining equations hold throughout the disc in \(s\). Uniqueness in \(\{\xi \in (T_\zeta P)^\perp:|\xi| \le h\}\) shows that the solution is independent of the chosen minor.

Let \(B\) be the matrix of the selected differentials at a variable point of the central surface. The orthogonal projection onto the normal space is \(\Pi = B^*(BB^*)^{-1}B\). By the lower bound for the minor, each derivative of \(\Pi\) of fixed order is bounded by a power of \(\delta^{-1}\) on a sufficiently small neighborhood. Implicit differentiation gives the same bounds for the derivatives of the local parametrization of \(P\) over \(T_\zeta P\). Differentiate
\[
 Q'(\zeta+\xi,s) = 0,\quad (1-\Pi)\xi = 0.
\]
The second equation determines the tangential part of each derivative of \(\xi\) in terms of lower derivatives. The first determines the normal part by a matrix whose inverse has norm at most \(2C\delta^{-n}\). Induction gives bounds by powers of \(\delta^{-1}\) through order three in the surface variables, also after one differentiation in \(s\). Since \(\xi(\cdot,0) = 0\), integration in \(s\) gives~\eqref{eq:normalshift}.

\emph{Injectivity.} At \(s = 0\) replace \(Q'(\zeta+\xi,0)\) in the contraction by \(Q'(\zeta+v+\xi,0)\) for \(v \in T_\zeta P\). If \(|v| \le c_4\delta^{2n}\) and \(c_4\) is sufficiently small, the Lipschitz constant is still less than \(1/2\) and the value at zero has norm less than \(h/2\). Thus there is a unique \(\nu(v) \in (T_\zeta P)^\perp\) with \(|\nu(v)| \le h\) and \(Q'(\zeta+v+\nu(v),0) = 0\). Put \(\Psi(v) = \zeta+v+\nu(v)\). The remaining equations vanish on this graph near \(v = 0\), hence everywhere on it by the identity theorem. Thus \(\Psi\) parametrizes the intersection of \(P\) with the product of these two balls centered at \(\zeta\).

For \(q \in P_s\) and a real tangent vector \(v'\),
\[
 \frac12 D^2|\Psi-q|^2(v',v')
 = |D\Psi(v')|^2+\langle\Psi-q,D^2\Psi(v',v')\rangle_{\mathbb{R}}.
\]
Since \(\nu(v)\) is normal to \(T_\zeta P\), we have \(|D\Psi(v')| \ge |v'|\). The restriction of the differential of \(Q'(\cdot,0)\) at \(\Psi(v)\) to \((T_\zeta P)^\perp\) has inverse of norm at most \(2C\delta^{-n}\) by the contraction estimate. Thus implicit differentiation bounds \(D\Psi,D^2\Psi\) by powers of \(\delta^{-1}\). Taking \(m' \ge 2n\) sufficiently large and \(c_5 > 0\) sufficiently small, we obtain \(|\Psi-q|\cdot\|D^2\Psi\| < 1/2\) whenever \(|v|,|q-\zeta| < c_5\delta^{m'}\). Hence \(|\Psi-q|^2\) is strictly convex on this ball in \(T_\zeta P\).

Increase \(m\) and decrease \(c_0\) so that~\eqref{eq:normalshift} gives \(|\xi| < c_5r^{m'}/3\) and \(|D_\zeta\xi| < 1/2\) throughout the region. The derivative bound gives an immersion. If \(\zeta\) and \(\zeta'\) both map to \(q\), then \(|\zeta'-\zeta| < 2c_5r^{m'}/3\). Thus both lie on the graph just constructed at \(\zeta\). By orthogonality they correspond to critical points of \(|\Psi-q|^2\) in the ball of strict convexity, so \(\zeta' = \zeta\).
\end{proof}

Put \(t_+ = \max(t,0)\). On a fixed neighborhood of the fundamental strip \(1 \le y \le a\), we use the Euclidean metric \(g_0\) in the coordinates \(x,u,y,v\). For the embedding in the next lemma, \(g_s,J_s\) denote the pullbacks of the ambient metric and the complex structure of the fiber, respectively. We use the same notation for a form on the fiber and its pullback.

\begin{lemma}\label{le:bands}
For some \(c,T > 0\) and all sufficiently small \(s \ne 0\) the following hold.
\begin{enumerate}[label=\textup{(\roman*)}]
\item The region \(t \le cL^2\) embeds differentiably in \(Y_s\setminus D\) by a map agreeing with the product identification for \(t < -T\).
\item On this region there is a real one-form \(\theta_s\) with \(d\theta_s = -\operatorname{Im}\Omega_s\). For \(\theta_0 = v dx-y du\), the differences \(J_s-J_0\), \(\Omega_s-\Omega_0\) and \(\theta_s-\theta_0\) are \(O(|s|\exp(C\sqrt{1+t_+}))\) in \(C^1\).
\item For \(t < -T\) the bound in \textup{(ii)} improves to \(O(|s|\exp(-c_1\sqrt{-t}))\). For \(t \ge -T\) we have \(g_s \ge c_2\exp(-C\sqrt{1+t_+})g_0\).
\end{enumerate}
\end{lemma}

\begin{proof}
\emph{The size of the coordinate region.} For large positive \(t\), apply a power of \(A\) so that \(1 \le y/\sqrt{t} \le a\). Now both \(y\) and \(v\) are comparable to \(\sqrt{t}\). The vectors \((y,v)/\sqrt{t}\) lie in a compact subset of \((0,\infty)^2\), so finitely many of the toric charts of Pinkham~\cite[Section~1, pp.~302--303]{Pinkham} suffice. Choose a cone containing \((y,v)\) and let \(m_1,m_2\) be the basis dual to its consecutive primitive generators. The numbers \(m_j(y,v)\) are nonnegative and their maximum is comparable to \(\sqrt{t}\). Hence the toric coordinates \(r_j = \exp(2\pi i m_j(z,w))\) satisfy
\[
 e^{-C\sqrt{t}} \le |r_j| \le 1,\quad \min_j |r_j| \le e^{-c_3\sqrt{t}}.
\]

Write \(\zeta = \pi(r_1,r_2)\) for the contraction in these charts. In each chart \(\pi\) is defined on a compact neighborhood of \(\{r_1r_2 = 0,\quad |r_1|,|r_2| \le 1\}\). The bound on \(\min_j |r_j|\) places the points under consideration in this neighborhood for large \(t\). Away from the axes, \(\pi\) is locally an embedding and never vanishes. The analytic Nullstellensatz shows that the ideal generated by its coordinates and the ideal generated by the minors of order two of its differential each contain locally a power of \(r_1r_2\). By compactness the maximum of the absolute values of the generators of each ideal is at least \(c_4|r_1r_2|^{m_0}\).

The derivatives of \(\pi\) are bounded, and the norm of the second exterior power of the differential is the product of its singular values. Passing to logarithmic coordinates therefore gives a lower bound \(c_5 e^{-C\sqrt{t}}\) for both \(|\zeta|\) and the smaller singular value of the differential of the embedding. The change back to \(1 \le y \le a\) and its inverse have norm \(O(\sqrt{t})\), which we absorb by increasing \(C\).

Choose \(c\) so that \(mC\sqrt{c} < 1\), where \(m\) is as in Lemma~\ref{le:normalshift}. For \(t \le cL^2\) near \(p\) we have \(\delta \ge r = c_5\exp(-C\sqrt{c}L)\). Since \(|s| = e^{-L} = o(r^m)\), Lemma~\ref{le:normalshift} applies throughout this region.

On a fixed compact interval of \(t\), choose a smooth trivialization as in Section~\ref{sec:compact} agreeing with the given product near \(e\). On the overlap near \(p\),~\eqref{eq:normalshift} gives \(\|\xi(\cdot,s)\|_{C^3} = O(|s|)\). Since the trivialization is smooth and restricts to the identity at \(s = 0\), the two embeddings differ by \(O(|s|)\) in \(C^3\) there. Interpolate along short geodesics in the fibers using a smooth cutoff function of \(t\). On every fixed compact band the resulting maps converge in \(C^1\) to the inclusion and hence are embeddings for sufficiently small \(|s|\).

Outside a fixed compact band containing the interpolation region, the maps on the two ends are embeddings with disjoint images in neighborhoods of \(p\) and \(e\). Suppose that for a sequence \(s_j \to 0\) two distinct points have the same image. One of them must lie in the fixed band. If the other stays in a bounded band along a subsequence, we obtain a contradiction to injectivity on a larger fixed band. Otherwise, after passing to a subsequence, the other point escapes along one end. The uniform \(o(1)\) displacement near \(p\) and the product identification near \(e\) imply that its image in the contracted family tends to \(p\) or \(e\). This is impossible since the image of the fixed band stays away from both points. For fixed \(s\), the resulting injective immersion is proper in \(Y_s\setminus D\), since \(t \le cL^2\) and the image approaches \(D\) as \(t \to -\infty\). Hence it is an embedding.

\emph{The metric and the forms.} The lower bound for the smaller singular value and~\eqref{eq:normalshift} give the metric estimate near \(p\). On compact subsets of the smooth locus it follows from \(C^1\) convergence. Write \(B_s\) for the real differential of the embedding near \(p\) in the coordinates of \(\mathbb{C}^N\). Since its image is a complex subspace, we have
\[
 J_s = (B_s^tB_s)^{-1}B_s^t J_{\mathbb{C}^N}B_s.
\]
The inverse matrix and its first derivatives are bounded by \(C\exp(C\sqrt{1+t_+})\). Comparing the expressions at \(s\) and \(0\) using~\eqref{eq:normalshift} gives the estimate for \(J_s-J_0\).

On the relative smooth locus near \(p\), write
\[
 d\zeta_j\wedge d\zeta_k = g_{jk}\Omega_s
\]
on each fiber. The total space of the contracted family is Cohen--Macaulay by flatness over the disc and normality of the surface fibers. It is smooth wherever the fiber is smooth, hence outside the section through \(e\) and the point \(p\). It is normal by Serre's criterion. Thus the \(g_{jk}\) extend across \(p\) and admit holomorphic ambient representatives.

On the central surface the \(g_{jk}\) have no common zero off \(p\). Thus, by the analytic Nullstellensatz, at each point some \(|g_{jk}(\zeta,0)|\) is bounded below by a positive constant times a fixed power of \(\delta\). By~\eqref{eq:normalshift}, \(g_{jk}(\zeta+\xi(\zeta,s),s)-g_{jk}(\zeta,0) = O(|s|\delta^{-m''})\) for some \(m''\). Decreasing \(c\), we may assume that the absolute value of this difference is at most \(|g_{jk}(\zeta,0)|/2\). Division by \(g_{jk}(\zeta+\xi(\zeta,s),s)\) and~\eqref{eq:normalshift} now give the \(C^1\) estimate for \(\Omega_s-\Omega_0\).

In the product trivialization of the family near \(D\), \(\Omega_s/\Omega_0\) is a holomorphic unit. It descends under contraction, equals one along the section by the residue normalization, and is identically one at \(s = 0\). Hence \((\Omega_s/\Omega_0-1)/s\) vanishes at the contracted point for each \(s\). Its pullback to a toric chart on the resolution of \((P,e)\) is divisible by \(r_1r_2\). The toric estimates above with \(-t\) in place of \(t\) give the exponential decay, also for logarithmic derivatives.

\emph{A primitive.} We have \(d\theta_0 = -\operatorname{Im}\Omega_0\). Put \(\beta = -\operatorname{Im}(\Omega_s-\Omega_0)\). In the product coordinates \(X_0,\log y,t\), set
\[
 \theta_s = \theta_0+\int_{-\infty}^t \iota_{\partial_r}\beta(r) dr.
\]
This form is invariant under the covering transformations. Since \(\beta\) is closed and tends to zero as \(t \to -\infty\), differentiation gives \(d\theta_s = -\operatorname{Im}\Omega_s\). Integration and the changes of coordinates introduce at most polynomial factors in \(1+|t|\), which we absorb by increasing \(C\) and decreasing \(c_1\).
\end{proof}

For \(t_0 < cL^2\), the image of \(t \le t_0\) together with \(D\) is compact with boundary the level \(t_0\), since the embedding agrees with the product near \(D\). We may therefore extend a function constant near this level by the same constant to the rest of the fiber.

\subsection{A mixed integral on the graph}

Write \(F = F_s\) and omit \(s\) from the notation for the forms when no confusion can arise. On each \(Y_{i,s}\) take the closed form of Lemma~\ref{le:form}, using the embedding and primitive \(\theta_s\) of Lemma~\ref{le:bands} on the fixed interval \([t_1,t_2]\) of Section~\ref{subsec:form}. Write
\[
 \alpha_* = \omega_*+\psi_*+\overline{\psi_*},\quad
 \omega_* = \alpha_*^{1,1},\quad \psi_* = \alpha_*^{2,0}.
\]
A subscript \(i\) before the asterisk refers to \(Y_{i,s}\). The form \(\omega_*\) is uniformly comparable to the pullback of the ambient Hermitian form. Indeed, the differentials of the cutoff functions in \(dd^c(\chi |P'|^2)\) are supported on compact subintervals where the sum of the last two terms in~\eqref{eq:positive} is positive definite. Thus we can choose \(c_p,c_e\) independently of \(s\). Near each endpoint the corresponding cutoff is identically one.

We first bound the two terms in the graph volume that involve only one surface. We have
\begin{equation}\label{eq:squarefixed}
 \int_{Y_s}\omega_*^2 = O(1).
\end{equation}
Near either contracted point choose generic linear coordinates in a local embedding so that the kernel of each projection onto two coordinates meets the central tangent cone only at the origin. Each such projection, together with \(s\), is finite near the point. On smaller neighborhoods the numbers of generators of the corresponding finite modules bound the degrees on the fibers. Let \(\omega_{\mathrm{E}}\) be the standard Euclidean form in the chosen coordinates. On the surface, \(\omega_{\mathrm{E}}^2\) is twice the sum of the pullbacks of the Euclidean volume forms by these projections. Since the change of coordinates is fixed, equivalence of norms gives \(\omega_* \le C\omega_{\mathrm{E}}\) uniformly in \(s\). The degree bounds therefore give~\eqref{eq:squarefixed} near the two points. Elsewhere it follows by compactness and smoothness.

In \(Y_{i,s}\setminus D\), let \(E_i\) be the image of \(\{t < t_1\}\) under the embedding of Lemma~\ref{le:bands} and \(I_i\) the complement of the image of \(\{t \le t_2\}\). The image of \(\{t_1 \le t \le t_2\}\) has uniformly bounded \(\mu_i\)-measure. The function \(\lambda_{i,*} = \psi_{i,*}/\Omega_{i,s}\) is uniformly bounded on \(Y_{i,s}\setminus D\). It equals \(0\) on \(E_i\) and \(\sqrt{-1}/2\) on \(I_i\).

We omit the index \(i\) for the next estimate. For a real one-form \(\eta\) we write \(|\eta|^2 \le C\omega\) if \(|\eta(v)|^2 \le C\omega(v,J_sv)\) for every real tangent vector \(v\). The primitive \(\eta_*\) in~\eqref{eq:primitive} satisfies
\begin{equation}\label{eq:etaends}
 |\eta_*|^2 \le C\omega_* \quad\text{on } I,\quad
 \eta_* = -\theta_0+O(\exp(-c_1\sqrt{-t})) \quad\text{on } E.
\end{equation}
Indeed, in the corresponding local embedding coordinates \(P'\), we have \(\eta_* = c_p d^c|P'|^2\) on \(I\) and \(\eta_* = -\theta_s+c_e d^c|P'|^2\) on \(E\). The first estimate follows from \(\omega_* = c_p dd^c|P'|^2\) on \(I\). On \(E\) the toric estimates in the proof of Lemma~\ref{le:bands} give exponential decay in \(\sqrt{-t}\) for \(d^c|P'|^2\) in sectors where \(y\) and \(-v\) are comparable to \(\sqrt{-t}\). Together with the estimate for \(\theta_s-\theta_0\), this proves the second assertion.

Put
\begin{equation}\label{eq:opposite}
 R_s = \mu_1(I_1\cap F^{-1}E_2)+\mu_1(E_1\cap F^{-1}I_2).
\end{equation}
By~\eqref{eq:volpreserve} the two summands are bounded by \(\mu_1(I_1)\) and \(\mu_2(I_2)\), respectively, and hence are finite. Moving the endpoints of the fixed intervals by bounded amounts changes \(R_s\) by \(O(1)\).

\begin{proposition}\label{pr:graphmix}
We have
\begin{equation}\label{eq:fixed}
 \int_{Y_{1,s}}\omega_{1,*}\wedge F^*\omega_{2,*} = R_s/4+O(1).
\end{equation}
In particular \(\operatorname{vol}(G_s) = O(1+R_s)\).
\end{proposition}

\begin{proof}
A class orthogonal to the components of \(D\) is determined by its restriction to \(Y_{i,s}\setminus D\), since the boundary classes span the kernel of restriction and have negative definite intersection matrix. By~\eqref{eq:primitive}, \([\alpha_{i,*}]\) is such a class and restricts to \(-[\operatorname{Im}\Omega_{i,s}]\). Thus \([\alpha_{1,*}] = F^*[\alpha_{2,*}]\) by~\eqref{eq:volpreserve}.

For use in Sections~\ref{sec:scale} and~\ref{sec:bounded}, take arbitrary real closed representatives \(\alpha_i = \omega_i+\psi_i+\overline{\psi_i}\) of these classes, decomposed by type as above. Expanding \(\int(\alpha_1-F^*\alpha_2)^2 = 0\) and taking the terms of type \((2,2)\) gives
\begin{equation}\label{eq:mix}
 2\int\omega_1\wedge F^*\omega_2
 = \int\omega_1^2+\int\omega_2^2+
 2\int(\psi_1-F^*\psi_2)\wedge\overline{(\psi_1-F^*\psi_2)}.
\end{equation}

For the fixed representatives the last integral, without its coefficient \(2\), is
\[
 \int_{Y_{1,s}\setminus D} |\lambda_{1,*}-\lambda_{2,*}\circ F|^2 d\mu_1.
\]
The integrand is \(1/4\) on the two sets in~\eqref{eq:opposite} and zero on \(I_1\cap F^{-1}I_2\) and \(E_1\cap F^{-1}E_2\). On the complement of these four sets, either the point or its image under \(F\) lies in the region \(t_1 \le t \le t_2\) of the corresponding surface. By~\eqref{eq:volpreserve} this complement has bounded \(\mu_1\)-measure, so its contribution is \(O(1)\). Now~\eqref{eq:squarefixed} gives~\eqref{eq:fixed}.

Off the contracted point, the volume of the graph is half the integral of the square of the sum of the first Hermitian form and the pullback of the second. By comparability with \(\omega_{i,*}\), the assertion follows from~\eqref{eq:squarefixed} and~\eqref{eq:fixed}.
\end{proof}

To apply Lemma~\ref{le:bands} on intervals of length proportional to \(R_s\), we first bound \(R_s\) in terms of \(L\). After a finite base change, choose a marking over the punctured disc for each family. By~\eqref{arc}, \(y_q = O(1+L)\), since the base change only multiplies \(L\) by a constant. Hence Lemma~\ref{le:form} and~\eqref{eq:opposite} give
\begin{equation}\label{eq:Rlimit}
 R_s \le \mu_1(I_1)+\mu_2(I_2) \le 2\sum_{i = 1}^2[\alpha_{i,*}]^2 = O(1+L^2).
\end{equation}

\section{Integral estimates near the two cusps}\label{sec:scale}

Suppose that \(R_s \to \infty\) along a sequence \(s \to 0\). Fix a sufficiently small \(\varepsilon > 0\) and put \(\rho^2 = \varepsilon R_s\). In Section~\ref{sec:bounded} we replace \(\alpha_{1,*}\) by a cohomologous form \(\beta\) whose \((1,1)\)-part is supported in \(\rho^2 < t < 2\rho^2\). For \(I_\rho = \int\beta^{1,1}\wedge F^*\omega_{2,*}\) we shall prove
\[
 \left|I_\rho-\frac{R_s}{4}\right| \le C_0\rho^2+O(1),\quad
 \frac{I_\rho}{\rho^2} \to 0.
\]
Since \(C_0\) is independent of \(\varepsilon\), these estimates are incompatible for sufficiently small \(\varepsilon\). The leading term of \(\beta^{1,1}\) in~\eqref{eq:beta-model} is independent of the torus coordinates. Moreover, \(F^*\omega_{2,*}\) is the \((1,1)\)-part of \(d(F^*\eta_{2,*})\). Integration by parts thus reduces the second estimate to showing that the normalized averages of \(F^*\eta_{2,*}\) over the torus fibers tend to zero in \(L^1\) (Lemma~\ref{le:vanish}).

On the target of \(F\) put \(t' = y'v'\) and \(\tau' = t'/\rho^2\).

\subsection{Rescaling the forms}

Put
\[
 U = (Y,V) = (y/\rho,v/\rho),\quad
 \tau = YV = t/\rho^2,\quad D_\rho = (\rho\partial_{X_0},\partial_U).
\]
In Sections~\ref{sec:scale} and~\ref{sec:bounded}, \(Y\) and \(V\) denote real coordinates, primes indicate coordinates on the target and \(d\) denotes a positive cutoff parameter. The generator \(A\) acts on \(U\) and \(X_0\) by the same matrix. Before taking the quotient by \(\langle A\rangle\), we use the flat metric \(g_{\mathrm{flat}}\) with orthonormal coframe
\begin{equation}\label{eq:flatframe}
 dx,\quad du,\quad dy = \rho dY,\quad dv = \rho dV.
\end{equation}
By~\eqref{eq:Rlimit}, \(\rho \le C\sqrt{\varepsilon}L\) for large \(L\). Thus we may apply Lemma~\ref{le:bands} on \(t \le 4\rho^2\). On this region
\[
 (1+\rho)^m |s|\exp(C'\sqrt{1+t_+}) = O(e^{-L/2})
\]
for every fixed \(m\) and the finitely many constants \(C'\) used below, provided \(\varepsilon\) is sufficiently small. We choose \(\varepsilon\) so that this estimate also holds after division by the lower bound for the metric on \(t \ge -T\) in Lemma~\ref{le:bands}.

Write \(\mathbb{T} = \mathbb{R}^2/M\) and denote its normalized Haar measure by \(dX_0\). In what follows \(Q\) denotes a product \(\mathbb{T}\times K\), where \(K\) is a compact rectangle in \(\{Y > 0,YV < 4\}\). Its projection to the quotient by \(\langle A\rangle\) has multiplicity bounded in terms of \(K\), since \(A\) multiplies \(Y\) by \(a > 1\). For a measurable subset \(S\) of \(Q\), \(|S|\) denotes its measure with respect to \(dX_0 dU\).

On each such \(Q\), \(d\mu/\rho^2\) is uniformly comparable to \(dX_0 dU\). Indeed, \(\Omega_0\wedge\overline{\Omega_0}\) is a constant multiple of \(\rho^2 dX_0 dU\). The change of coordinates to the strip \(1 \le y \le a\) in Lemma~\ref{le:bands} introduces at most a power of \(\rho\), which the preceding estimate absorbs. On \(\{|\tau| \le b\}\) the strip \(1 \le Y < a\) is a fundamental domain for \(\langle A\rangle\). Since \(dY dV = d\log Y d\tau\) as measures, we obtain
\begin{equation}\label{eq:thinband}
 \mu\{|\tau| \le b\} \le C b\rho^2\quad (0 < b \le 3),
\end{equation}
where \(C\) is independent of \(b\) and of sufficiently small \(\varepsilon\). These estimates also hold on finite unions of such products.

The fixed form \(\omega_*\) need not dominate the flat metric uniformly on \(Q\). In the construction of~\eqref{eq:positive} we now use the interval \(-B < \tau < b\), where \(B > 0\) and \(0 < b < 4\) are fixed. We write \(\{\tau > b\}\) for the complement in \(Y_s\setminus D\) of the image of \(\{t \le b\rho^2\}\) under the embedding of Lemma~\ref{le:bands}, and similarly for \(\{\tau \ge b\}\) and for the corresponding sets on the target.

Write \(\omega_\rho\) and \(\psi_\rho\) for the \((1,1)\)- and \((2,0)\)-parts of a real two-form \(\alpha_\rho\), respectively. The constants in the next lemma may depend on \(B\) and \(b\).

\begin{lemma}\label{le:profiles}
For large \(\rho\), the class \([\alpha_*]\) has a closed real representative \(\alpha_\rho\) with the following properties.
\begin{enumerate}[label=\textup{(\roman*)}]
\item We have \(\omega_\rho \ge \omega_*/4\). On each \(Q\) in \(-B < \tau < b\), \(\omega_\rho\) dominates a positive multiple of the flat metric independent of \(\rho\).
\item The ratio \(\psi_\rho/\Omega_s\) is uniformly bounded. It equals \(0\) for \(\tau < -B\) and \(-1/(2i)\) for \(\tau > b\).
\item Off \(D\), \(\alpha_\rho+\operatorname{Im}\Omega_s\) has a primitive \(\eta_\rho\) with \(|\eta_\rho|^2 \le C\omega_\rho\) for \(\tau > b\). In each fixed sector where \(y\) and \(-v\) are comparable, we have
\[
 \eta_\rho = -\theta_0+O(\exp(-c_1\sqrt{-t}))
 \quad (t < -B\rho^2),
\]
where \(c_1 > 0\) and the implied constant are independent of \(\rho\).
\end{enumerate}
\end{lemma}

\begin{proof}
Choose a smooth function \(f\) with \(f(-B) = 0\), \(f' > 0\) on \((-B,b)\) and \(f' = 0\) elsewhere, such that \(\int f'(r)dr = 1\) and \(\int r f'(r)dr = 0\). Indeed, multiplying a smooth function positive on \((-B,b)\) and zero elsewhere by \(e^{\lambda r}\) and normalizing its integral to one gives a first moment varying continuously from \(-B\) to \(b\). Put
\[
 c(\tau) = -2\int_{-\infty}^\tau r f'(r) dr.
\]
Then \(c > 0\) on \((-B,b)\), and the vanishing of the first moment ensures that \(c(\tau) = 0\) for \(\tau \notin (-B,b)\). By~\eqref{eq:positive},
\begin{align*}
 d\left(f(\tau)\theta_0+\rho^2 c(\tau)\frac{dx}{y}\right)
 &= -f(\tau)\operatorname{Im}\Omega_0+\frac{c(\tau)}{Y^2}dx\wedge dy\\
 &\quad + f'(\tau)(V dx+Y du)\wedge(V dy+Y dv).
\end{align*}
The last two terms are semipositive for \(J_0\). The coefficient matrix of their sum, with rows indexed by \(dx,du\) and columns by \(dy,dv\), has determinant \(c(\tau)f'(\tau)\). Thus the sum is uniformly positive on each \(Q\) in \(-B < \tau < b\).

Take \(\widehat{\theta}_s = \theta_0\) for \(t \le -2T\) and \(\widehat{\theta}_s = \theta_s\) for \(t \ge -T\), with a fixed smooth interpolation. The choice of \(\theta_0\) preserves semipositivity where the pullback of the ambient metric degenerates. For \(t \le 4\rho^2\) put
\[
 \widehat{\alpha}_\rho = d\left(f(\tau)\widehat{\theta}_s+\rho^2 c(\tau)\frac{dx}{y}\right),
 \quad \alpha_\rho = \frac12(\widehat{\alpha}_\rho+\alpha_*).
\]
Since \(\widehat{\alpha}_\rho = 0\) for \(\tau < -B\) and \(\widehat{\alpha}_\rho = -\operatorname{Im}\Omega_s\) for \(b < \tau \le 4\), we extend it by zero across \(D\) and by \(-\operatorname{Im}\Omega_s\) on the rest of \(Y_s\). On \(Y_s\setminus D\) the form \(\widehat{\alpha}_\rho+\operatorname{Im}\Omega_s\) has the primitive
\[
 \widehat{\eta}_\rho = f(\tau)\widehat{\theta}_s+\rho^2 c(\tau)\frac{dx}{y}-\theta_s,
\]
extended by zero outside the image of \(\{t \le 4\rho^2\}\). As in Proposition~\ref{pr:graphmix}, \([\widehat{\alpha}_\rho] = [\alpha_*]\).

For \(t \le -2T\), we have \(J_s = J_0\) and \(\widehat{\theta}_s = \theta_0\), so \(\widehat{\alpha}_\rho^{1,1}\) is semipositive there. It vanishes for \(t \ge b\rho^2\). On \(-2T \le t \le b\rho^2\), the difference between the \((1,1)\)-part of \(\widehat{\alpha}_\rho\) for \(J_s\) and that of \(d(f(\tau)\theta_0+\rho^2 c(\tau)dx/y)\) for \(J_0\), measured in the strip \(1 \le y \le a\), is at most
\[
 C(1+\rho)^m |s|\exp(C'\sqrt{1+t_+}).
\]
Indeed, the coefficients in the formula for \(d(f(\tau)\theta_0+\rho^2 c(\tau)dx/y)\) and the factors multiplying \(\widehat{\theta}_s-\theta_0\) and its derivatives grow at most polynomially in \(\rho\). The estimates for these differences and \(J_s-J_0\) in Lemma~\ref{le:bands} give the stated bound, including the error from replacing \(J_0\) by \(J_s\) in the associated quadratic form. The exponent \(C'\) is independent of \(B\), though the multiplicative constant may depend on \(B,b\) and \(f\).

By the metric bound in Lemma~\ref{le:bands}, compactness on \(-2T \le t \le -T\) and the choice of \(\varepsilon\), the error tends to zero on vectors of \(\omega_*\)-length one. Thus \(\widehat{\alpha}_\rho^{1,1} \ge -\omega_*/2\) for large \(\rho\). Averaging gives \(\omega_\rho \ge \omega_*/4\). On each \(Q\) in \(-B < \tau < b\) the error also tends to zero in the flat coframe, proving (i).

On \(1 \le Y \le a\) and \(-B \le \tau \le b\), the coefficients of \(\widehat{\alpha}_\rho\) in~\eqref{eq:flatframe} are uniformly bounded and \(\Omega_s \to \Omega_0\) uniformly. Thus \(\widehat{\alpha}_\rho^{2,0}/\Omega_s\) is bounded there. Outside this interval it agrees with \(\psi_*/\Omega_s\) for large \(\rho\), proving (ii).

Finally take \(\eta_\rho = (\widehat{\eta}_\rho+\eta_*)/2\). For \(\tau > b\) we have \(\eta_\rho = \eta_*/2\), and for \(\tau < -B\) we have \(\widehat{\eta}_\rho = -\theta_s\). Now (iii) follows from (i), \eqref{eq:etaends} and Lemma~\ref{le:bands}.
\end{proof}

\subsection{Integral estimates}

We apply Lemma~\ref{le:profiles} to the two surfaces independently. For either choice \(\omega_i = \omega_{i,*}\) or \(\omega_{i,\rho}\) on each surface, we have
\begin{equation}\label{eq:bounds}
 \int\omega_i^2 = O(1+\rho^2),\quad
 \int\omega_1\wedge F^*\omega_2 = O_\varepsilon(\rho^2).
\end{equation}
To prove the first bound, use \([\alpha_\rho] = [\alpha_*]\) to write
\[
 \int\omega_\rho^2 = \int\omega_*^2+
 2\int\left(\psi_*\wedge\overline{\psi_*}-\psi_\rho\wedge\overline{\psi_\rho}\right).
\]
The integrand in the last integral is bounded in absolute value by a constant times \(d\mu\) and vanishes outside \(\{t_1 \le t \le t_2\}\cup\{-B \le \tau \le b\}\). Integration in \(\log Y,\tau\) gives a bound \(O(1+\rho^2)\) for the measure of this union. Together with~\eqref{eq:squarefixed}, this gives the first estimate in~\eqref{eq:bounds}.

In~\eqref{eq:mix}, the difference \(\psi_1/\Omega_{1,s}-(\psi_2/\Omega_{2,s})\circ F\) can be nonzero only on this union in \(Y_{1,s}\), on the inverse image of the corresponding union in \(Y_{2,s}\), or on the two sets in~\eqref{eq:opposite}. By~\eqref{eq:volpreserve} their total measure is \(O(1+\rho^2+R_s)\). Since \(R_s = \rho^2/\varepsilon\), the second estimate follows.

Write \(\|\cdot\|_{g_{\mathrm{flat}}}\) for the norm induced by the metric in~\eqref{eq:flatframe}. Suppose that \(Q\) lies in \(\tau < 3\). For \((\omega_2,\eta_2)\) equal to either \((\omega_{2,*},\eta_{2,*})\) or \((\omega_{2,\rho},\eta_{2,\rho})\), we have
\begin{equation}\label{eq:trace}
 \int_Q\|F^*\omega_2\|_{g_{\mathrm{flat}}} dX_0 dU \le C_\varepsilon,\quad
 \int_Q\|d(F^*\eta_2)\|_{g_{\mathrm{flat}}} dX_0 dU \le C_\varepsilon.
\end{equation}
By Lemma~\ref{le:profiles}(i), we may choose \(\omega_1\) dominating a positive multiple of the flat metric on \(Q\). The Hermitian metric \((g_{\mathrm{flat}}+g_{\mathrm{flat}}(J_s\cdot,J_s\cdot))/2\) is uniformly comparable to \(g_{\mathrm{flat}}\). In a unitary frame the norm of \(F^*\omega_2\) is at most its trace. Thus \(\rho^2\|F^*\omega_2\|_{g_{\mathrm{flat}}}dX_0 dU\) is bounded by a constant times \(\omega_1\wedge F^*\omega_2\). The first bound follows from~\eqref{eq:bounds} and the bounded multiplicity of the projection of \(Q\) to the quotient by \(\langle A\rangle\). By~\eqref{eq:volpreserve} and the bound for \(\psi_2/\Omega_{2,s}\), the difference \(d(F^*\eta_2)-F^*\omega_2\) is a linear combination of \(\Omega_{1,s}\) and \(\overline{\Omega_{1,s}}\) with bounded coefficients. This gives the second bound.

If \(g\) is a smooth function on the target satisfying \(|dg|^2 \le C\omega_2/\rho^2\), then
\begin{equation}\label{eq:cut}
 \int_Q|D_\rho(g\circ F)|^2 dX_0 dU \le C_\varepsilon.
\end{equation}
Indeed, \(|D_\rho(g\circ F)|^2 = \rho^2\|d(g\circ F)\|_{g_{\mathrm{flat}}}^2\), so~\eqref{eq:trace} applies. In particular, take \(g = h(\tau')\), where \(h\) is smooth and \(h'\) has compact support in \((-\infty,3)\). Choose \(-B\) and \(b\) so that this support lies in \((-B,b)\) and extend \(g\) by \(h(-B)\) for \(\tau' \le -B\) and by \(h(b)\) for \(\tau' \ge b\). In the strip \(1 \le Y' \le a\), the flat norm of \(d\tau' = (V' dy'+Y' dv')/\rho\) on the support of \(h'(\tau')\) is \(O(\rho^{-1})\). Lemma~\ref{le:profiles}(i) gives the required bound.

\subsection{Integrals on the real tori}\label{sec:loop}

Take \(\eta_2 = \eta_{2,*}\) or \(\eta_{2,\rho}\) and put \(\gamma = F^*\eta_2\). We compare integrals of \(\gamma\) on parallel circles with its average on the torus.

Identify each \(m \in \mathbb{R}^2\) with the corresponding translation-invariant vector field on \(\mathbb{T}\). Define the covector \(P_\rho(U)\) by
\[
 P_\rho(U)m = \frac{1}{\rho}\int_{\mathbb{T}}\gamma(m)dX_0.
\]
For a primitive vector \(m \in M\), put
\[
 J_{\rho,m}(X_0,U) = \frac{1}{\rho}\int_0^1 \gamma_{(X_0+\lambda m,U)}(m)d\lambda.
\]
Then \(J_{\rho,m}\) is constant along each circle in the direction \(m\), and its mean on the torus over \(U\) is \(P_\rho(U)m\). For the rest of this section we work in \(\{Y > 0, YV < 3\}\) and allow the constants to depend on \(\varepsilon\).

\begin{lemma}\label{le:average}
The covectors \(P_\rho\) are bounded in \(W^{1,1}_{\mathrm{loc}}\) and \(L^2_{\mathrm{loc}}\) in the variables \(U\). For each primitive vector \(m \in M\) and each \(Q\) we have
\begin{equation}\label{eq:loops}
 \|J_{\rho,m}-P_\rho m\|_{L^1(Q)} \le C_m/\rho.
\end{equation}
\end{lemma}

\begin{proof}
Since the integral of a derivative in any direction \(m \in \mathbb{R}^2\) over the torus vanishes, we have
\begin{equation}\label{eq:mean-derivative}
 \partial_{U_j}(P_\rho m) = \frac{1}{\rho}\int_{\mathbb{T}}d\gamma(\partial_{U_j},m)dX_0.
\end{equation}
Since \(\partial_{U_j}\) has flat length \(\rho\), it follows from~\eqref{eq:trace} that the derivatives of \(P_\rho\) are locally bounded in \(L^1\).

To bound the mean of \(P_\rho\), observe that the deck transformation preserves \(\gamma\) and the Haar measure. Hence
\[
 P_\rho(AU)A = P_\rho(U).
\]
Choose a relatively compact connected Lipschitz domain \(K\) in \(\{Y > 0,YV < 3\}\) containing the projection of \(Q\) and two rectangles \(E,AE\) of positive area. This is possible by connectedness and \(A\)-invariance. If \(p_\rho\) is the mean of \(P_\rho\) on \(K\), Poincaré's inequality gives \(\|P_\rho-p_\rho\|_{L^1(K)} \le C_K\). Integrating over \(E\) and using \(\det A = 1\), we obtain
\[
 |E|\cdot|p_\rho(A-I)| \le \|A\|\int_{AE}|p_\rho-P_\rho|dU+\int_E|P_\rho-p_\rho|dU \le C_K.
\]
Since \(A-I\) is invertible, this bounds \(p_\rho\) and hence the \(W^{1,1}\) norm on \(K\). The \(L^2\) bound follows from the Sobolev inequality in real dimension two.

Complete \(m\) to a basis \(m,n\) of \(M\). Differentiating in the direction \(n\) gives
\[
 \partial_n J_{\rho,m}(X_0,U) = \frac{1}{\rho}\int_0^1 d\gamma_{(X_0+\lambda m,U)}(n,m)d\lambda,
\]
since the integral of \(\partial_m(\gamma(n))\) vanishes. Poincaré's inequality on the quotient circle \(\mathbb{T}/(\mathbb{R}m/\mathbb{Z}m)\), followed by integration in \(U\) and~\eqref{eq:trace}, proves~\eqref{eq:loops}.
\end{proof}

Fix \(0 < d < 2\) and a primitive lattice vector \(m \in M\). Put \(E_d = Q\cap\{\tau'\circ F \ge d\}\). For the fixed primitive \(\eta_{2,*}\), or for \(\eta_{2,\rho}\) with fixed \(B > 0\) and \(0 < b < d/2\), we have
\begin{equation}\label{eq:circle}
 \int_{E_d}\min\{1,|J_{\rho,m}|^2\}dX_0 dU = O(\rho^{-2}).
\end{equation}

Choose a smooth cutoff function \(\chi_d\) equal to zero on \((-\infty,d/2]\) and to one on \([d,\infty)\). Put \(\chi_F = \chi_d\circ\tau'\circ F\). On each circle in the direction \(m\) we have
\[
 (\operatorname{osc}\chi_F)^2 \le \int_0^1|\partial_m\chi_F(X_0+\lambda m,U)|^2d\lambda.
\]
Apply~\eqref{eq:cut} to \(\chi_d(\tau')\), choosing a form on the target as in Lemma~\ref{le:profiles} with upper endpoint \(b'\) satisfying \(d < b' < 4\). We keep the original primitive in \(J_{\rho,m}\). Since \(D_\rho\) contains \(\rho\partial_{X_0}\), integration over \(Q\) shows that the union of circles with \(\operatorname{osc}\chi_F \ge 1/2\) has measure \(O(\rho^{-2})\).

Every remaining circle meeting \(E_d\) maps into \(\tau' > d/2\). For large \(\rho\) this lies in \(I_2\). By~\eqref{eq:etaends} or Lemma~\ref{le:profiles}(iii), the Cauchy--Schwarz inequality gives
\[
 |J_{\rho,m}|^2 \le \frac{C_m}{\rho^2}\int_0^1
 \|F^*\omega_2\|_{g_{\mathrm{flat}}}(X_0+\lambda m,U)d\lambda,
\]
where \(\omega_2\) corresponds to the chosen primitive. Integrating and applying~\eqref{eq:trace} proves~\eqref{eq:circle}, since the integrand there is at most one on the circles on which \(\operatorname{osc}\chi_F \ge 1/2\).

For the fixed primitive \(\eta_{2,*}\) we shall show that \(P_\rho \to 0\) in \(L^1(Q)\) whenever \(Q\) lies in \(0 < YV < 3\). By Lemma~\ref{le:average} and~\eqref{eq:circle}, it remains to control the measure of \(Q\cap\{\tau'\circ F \le d\}\) as \(\rho \to \infty\) and then \(d \downarrow 0\). The part with \(|\tau'| \le d\) has measure \(O(d)\) by~\eqref{eq:thinband} and~\eqref{eq:volpreserve}. On each fixed interval \(-A_0 \le \tau' \le -d\) we shall apply Lemma~\ref{le:exclusion} to \(F^{-1}\). Proposition~\ref{pr:tight} treats the remaining region \(\tau' < -A_0\).

\subsection{A measure estimate using the boundary cycle}

Fix \(Q = \mathbb{T}\times K\), where \(K\) is a compact rectangle in \(\{Y > 0,V < 0\}\). We use the fact that \(F\) fixes \(D\) pointwise to bound \(J_{\rho,m}\) from below for a suitable \(m\).

\begin{lemma}\label{le:exclusion}
For each \(0 < d < 2\) we have \(|Q\cap\{\tau'\circ F \ge d\}| = O(\rho^{-2})\).
\end{lemma}

\begin{proof}
Choose a primitive vector \(m = (m_1,m_2)\) of \(M\) with \(m_1 > 0\) and \(m_2 < 0\) such that
\begin{equation}\label{eq:strict}
 -Vm_1+Ym_2 \ge c_m > 0
\end{equation}
on \(Q\). Indeed, it suffices to take \(0 < -m_2/m_1 < \min_K(-V/Y)\). Since lattice directions are dense and the fan at the cusp \(e\) is locally finite in this quadrant, we may also require \(m\) to lie in the interior of a two-dimensional cone of the fan.

On \(Y_{2,s}\setminus D\), take the primitive \(\eta_{2,\rho}\) in Lemma~\ref{le:profiles}(iii) with \(0 < b < d/2\), and put \(\gamma = F^*\eta_{2,\rho}\). We claim that
\begin{equation}\label{eq:lower}
 J_{\rho,m}(X_0,U) \ge -Vm_1+Ym_2.
\end{equation}
For large \(\rho\) the half-cylinder
\[
 \zeta \mapsto X_0+i\rho U+\zeta m,\quad
 \zeta = \lambda+i h \in \mathbb{C}/\mathbb{Z},\quad h \ge 0,
\]
lies in the neighborhood of \(D\) where the family is a product, since \(y\) increases and \(v\) decreases with \(h\). Let \(L_h\) be the circle \(\operatorname{Im}\zeta = h\) in \(\mathbb{C}/\mathbb{Z}\), oriented by increasing \(\lambda\). The parametrization is holomorphic, so the \((2,0)\)- and \((0,2)\)-parts of \(d\gamma\) pull back to zero. Thus \(d\gamma\) and \(F^*\omega_{2,\rho}\) have the same pullback to the half-cylinder. By Stokes' theorem,
\[
 \rho J_{\rho,m}(X_0,U)-\int_{L_h}\gamma
 = \int_{0 \le \operatorname{Im}\zeta \le h} F^*\omega_{2,\rho} \ge 0,
\]
where both integrals are taken under this parametrization.

Keep the fiber fixed as \(h \to \infty\). In the toric chart of Lemma~\ref{le:bands} for the cone containing \(m\), the circles \(L_h\) approach the node. Both elements of the dual basis take positive values on \(m\). Thus the toric coordinates \(\xi_i\) and their \(\lambda\)-derivatives are \(O(e^{-ch})\). Since \(F\) fixes both branches pointwise,
\[
 F^*\xi_i' = \xi_i h_i(\xi_1,\xi_2),\quad h_i(0,0) = 1,\quad i = 1,2.
\]
Choose \(\log h_i\) to vanish at the node. These functions and their \(\lambda\)-derivatives are \(O(e^{-ch})\) along \(L_h\). Thus, up to real translations, the logarithmic coordinates and their derivatives with respect to \(\lambda\) change by \(O(e^{-ch})\). The coefficients of \(\theta_0\) grow at most linearly in \(h\), and \(\eta_{2,\rho}+\theta_0'\) decays exponentially in this sector by Lemma~\ref{le:profiles}(iii). It follows that
\[
 \lim_{h \to \infty}\int_{L_h}\gamma
 = \lim_{h \to \infty}\left(-(\rho V+h m_2)m_1+(\rho Y+h m_1)m_2\right)
 = \rho(-Vm_1+Ym_2).
\]
This proves~\eqref{eq:lower}. By~\eqref{eq:strict} the integrand in~\eqref{eq:circle} is at least \(\min\{1,c_m^2\}\) on \(E_d\), giving the assertion.
\end{proof}

\subsection{Concave functions in logarithmic coordinates}\label{sec:drift}

For a compact rectangle \(K\) in \(\{Y > 0,YV < 3\}\) let \(Q = \mathbb{T}\times K\). To estimate \(|Q\cap\{\tau'\circ F < -A_0\}|\) as \(A_0 \to \infty\), we use three concave functions on the quadrant \(Y' > 0,V' < 0\). Put
\[
 r = \sqrt{-Y'V'},\quad
 \varphi = \log(Y'/r) \pmod{\log a},\quad k = 2\pi/\log a.
\]
Both \(r\) and \(\varphi\) are invariant under \(A\). For \(0 < \delta < 1/(2+2k^2)\) put
\[
 \ell_0 = r,\quad \ell_1 = r(1+\delta\sin(k\varphi)),\quad
 \ell_2 = r(1+\delta\cos(k\varphi)).
\]
All three functions are concave in \(Y',V'\). Indeed, \(dr/r = (dY'/Y'+dV'/V')/2\) and \(d\varphi = (dY'/Y'-dV'/V')/2\), whence
\begin{equation}\label{eq:hess}
 D^2(r f(\varphi)) = \frac{r}{4}(f''-f)
 \left(\frac{dY'}{Y'}-\frac{dV'}{V'}\right)^{\otimes 2}.
\end{equation}
In all three cases \(f''-f \le -1+\delta(1+k^2) < 0\).

Choose a smooth nonnegative function \(\chi\) on \(\mathbb{R}\) which vanishes on \((-\infty,1]\) and equals the identity on \([2,\infty)\). Extend \(\chi(\ell_j)\) by zero to the rest of \(Y_{2,s}\setminus D\) and put \(u_j = \chi(\ell_j)\circ F\) on \(Y_{1,s}\setminus D\). Since \(r \ge 1/(1+\delta)\) on the support of \(\chi(\ell_j)\), this extension is smooth off \(D\) for large \(\rho\).

Where \(\ell_j\circ F \ge 2\) for \(j = 0,1,2\), we have \(u_0^2 = -\tau'\circ F\), and the ratios \(u_1/u_0\) and \(u_2/u_0\) determine \(\varphi\circ F\). Thus \(u_0,u_1,u_2\) determine the target coordinates \((Y',V')\) up to the action of \(A\).

Let \(K\) be a bounded connected Lipschitz domain with closure in \(\{Y > 0,YV < 3\}\) and put \(B_K = \mathbb{T}\times K\). We use product measure on \(B_K\) and the convention \(\Delta = \sum_i\partial_i^2\). For a function \(u\) on \(B_K\), write \(\overline{u}(U) = \int_{\mathbb{T}}u(X_0,U)dX_0\).

\begin{lemma}\label{le:layers}
For \(u = u_j\), \(j = 0,1,2\), and any median \(m\) of \(u\) on \(B_K\), we have
\begin{align}
 \int_{B_K\cap\{|u-l| \le 1/2\}}|D_\rho u|^2 &\le C_K
 \quad (l \in \mathbb{R}),\label{eq:layer}\\
 \int_{B_K}(|u-m|+|D_\rho u|) &\le C_K.\label{eq:median}
\end{align}
If \(\overline{K} \subset \{V < 0\}\), then
\begin{equation}\label{eq:lap}
 \int_{B_K}|(\rho^2\Delta_{X_0}+\Delta_U)u|
 +\int_K |D_U^2\overline{u}| \le C_K.
\end{equation}
\end{lemma}

\begin{proof}
\emph{Proof of~\eqref{eq:layer}.} We first use~\eqref{eq:hess} to choose forms as in Lemma~\ref{le:profiles} such that
\begin{equation}\label{eq:formcap}
 i\partial\bar{\partial}u \le \frac{C}{\rho^2} F^*\omega_{2,\rho},\quad
 \partial\bar{\partial}\omega_{1,\rho} = 0.
\end{equation}
On \(\ell_j \ge 2\) the complex Hessian of \(\chi(\ell_j)\) is nonpositive by concavity, since the imaginary parts of the logarithmic coordinates are pluriharmonic. On \(1 \le \ell_j \le 2\) we have \(1/(1+\delta) \le r \le 2/(1-\delta)\). Thus \(U'\) ranges over a compact subset of the quadrant modulo \(\langle A\rangle\). Each differentiation with respect to \(y'\) or \(v'\) contributes a factor \(\rho^{-1}\). Choosing \(\omega_{2,\rho}\) by Lemma~\ref{le:profiles}(i) and pulling back by \(F\) gives the first inequality. The second assertion follows from \(\partial\omega_{1,\rho} = -\bar{\partial}\psi_{1,\rho}\) by closedness of \(\alpha_{1,\rho}\).

Choose a smooth concave function \(g_l\) with \(g_l' = 1\) below \(l-2\), \(g_l' = 0\) above \(l+2\) and \(-g_l'' \ge c > 0\) on \([l-1/2,l+1/2]\), using translates of a fixed function. Since \(u \to \infty\) along \(D\) on each fiber, \(g_l(u)\) extends as a constant near \(D\). Integration by parts gives
\begin{align*}
 0 &= \int i\partial\bar{\partial}g_l(u)\wedge\omega_{1,\rho}\\
   &= \int g_l'(u)i\partial\bar{\partial}u\wedge\omega_{1,\rho}
      +\int g_l''(u)i\partial u\wedge\bar{\partial}u\wedge\omega_{1,\rho}.
\end{align*}
By~\eqref{eq:formcap} and~\eqref{eq:bounds}, the first integral on the second line is at most
\[
 \frac{C}{\rho^2}\int F^*\omega_{2,\rho}\wedge\omega_{1,\rho} \le C_K.
\]
Choose \(\omega_{1,\rho}\) as in Lemma~\ref{le:profiles}(i) on \(B_K\). Since \(J_s \to J_0\) uniformly there and \(\|du\|_{g_{\mathrm{flat}}}^2 = \rho^{-2}|D_\rho u|^2\), the form \(i\partial u\wedge\bar{\partial}u\wedge\omega_{1,\rho}\) dominates a positive multiple of \(|D_\rho u|^2dX_0 dU\). Thus~\eqref{eq:layer} follows from the lower bound for \(-g_l''\) and the uniform bound on the multiplicity of the projection of \(B_K\) to the quotient by \(\langle A\rangle\).

\emph{Proof of~\eqref{eq:median}.} For \(N \ge 1\) let \(w_N = \max(-N,\min(u-m,N))\). Summing~\eqref{eq:layer} over at most \(2N+2\) intervals gives
\[
 \|D_\rho w_N\|_2^2 \le C_K N.
\]
Since \(\rho \ge 1\), the Sobolev--Poincaré inequality in dimension four gives \(\|w_N-a_N\|_4 \le C_K\sqrt{N}\), where \(a_N\) is the mean of \(w_N\). Since \(0\) is a median of \(w_N\), the set \(\{|w_N-a_N| \ge |a_N|\} \cap B_K\) has measure at least \(|B_K|/2\). Hence \(\|w_N\|_4 \le C_K\sqrt{N}\) and
\[
 |\{|u-m| \ge N\}\cap B_K| \le N^{-4}\|w_N\|_4^4 \le C_K N^{-2}.
\]
Integrating this bound gives a uniform bound for \(\|u-m\|_1\). On \(N < |u-m| \le 2N\), the Cauchy--Schwarz inequality bounds the integral of \(|D_\rho u|\) by \(C_K N^{-1}\|D_\rho w_{2N}\|_2 \le C_K N^{-1/2}\). Summing over \(N = 2^h\) for \(h \ge 0\) and including \(|u-m| \le 1\) proves~\eqref{eq:median}.

\emph{Proof of~\eqref{eq:lap}.} Assume \(\overline{K} \subset \{V < 0\}\) and take \(l > \max_{\overline{B_K}}u+2\) on each fiber. By~\eqref{eq:formcap}, the concavity of \(g_l\) and integration by parts as above,
\[
 \Theta = \frac{C}{\rho^2} F^*\omega_{2,\rho}-i\partial\bar{\partial}g_l(u) \ge 0,\quad
 \int \Theta\wedge\omega_{1,\rho} \le C_K.
\]
On \(B_K\) we have \(i\partial\bar{\partial}g_l(u) = i\partial\bar{\partial}u\). Thus \(i\partial\bar{\partial}u\) is the difference of two semipositive forms with bounded integrals against \(\omega_{1,\rho}\). Applying the trace estimate used in~\eqref{eq:trace} to each gives
\[
 \int_{B_K}\rho^2\|i\partial\bar{\partial}u\|_{g_{\mathrm{flat}}}dX_0 dU \le C_K.
\]
Since \(\overline{K} \subset \{V < 0\}\), the coordinates \(X_0+i\rho U\) are holomorphic on \(B_K\) for large \(\rho\). Four times the real part of the Hermitian matrix of \(i\partial\bar{\partial}u\) is \(D_{X_0}^2u+\rho^{-2}D_U^2u\). Taking the trace gives the first bound in~\eqref{eq:lap}. Averaging each entry over the torus eliminates \(D_{X_0}^2u\) and gives the second bound.
\end{proof}

\subsection{Convergence of the derivatives}

We use~\eqref{eq:lap} to estimate separately the torus average \(\overline{u}_j\) and the difference \(u_j-\overline{u}_j\).

\begin{lemma}\label{le:compact}
There are functions \(B_j(U)\), \(j = 0,1,2\), such that along a common subsequence
\[
 \rho\partial_{X_0}u_j \to 0,\quad \partial_U u_j \to B_j(U)
 \quad\text{in } L^1_{\mathrm{loc}}(\mathbb{T}\times\{Y > 0, V < 0\}).
\]
\end{lemma}

\begin{proof}
Let \(K\) be a bounded connected Lipschitz domain with \(\overline{K} \subset \{Y > 0,V < 0\}\). Write \(u = u_j\) and \(L_\rho = \rho^2\Delta_{X_0}+\Delta_U\). By~\eqref{eq:median} and~\eqref{eq:lap}, the first derivatives of \(\overline{u}\) are bounded in \(W^{1,1}(K)\), hence relatively compact in \(L^1(K)\) by the Rellich compactness theorem. It remains to show that
\[
 \|D_\rho(u-\overline{u})\|_{L^1(B_K)} \le C_K/\rho.
\]
Choose a smooth function \(\zeta\) supported in a larger relatively compact domain in \(\{Y > 0,V < 0\}\), with \(\zeta = 1\) on \(K\). Set \(w = \zeta(u-\overline{u})\) on \(\mathbb{T}\times\mathbb{R}^2\), extending by zero. Then
\[
 L_\rho w = \zeta(L_\rho u-\Delta_U\overline{u})
       +2\nabla_U\zeta\cdot\nabla_U(u-\overline{u})
       +(\Delta_U\zeta)(u-\overline{u}).
\]
By~\eqref{eq:lap} and~\eqref{eq:median} on the larger domain, \(\|L_\rho w\|_1 \le C_K\). For the last term we use \(\|u-\overline{u}\|_1 \le 2\|u-m\|_1\), where \(m\) is a median of \(u\) on the product of \(\mathbb{T}\) with that domain.

Both \(w\) and \(L_\rho w\) have zero average over \(\mathbb{T}\) for each \(U\). On the subspace of \(L^1(\mathbb{T}\times\mathbb{R}^2)\) consisting of functions with zero torus average for almost every \(U\), the heat semigroup \(S_t = \exp(tL_\rho)\) satisfies
\begin{equation}\label{eq:heat}
 \|S_t\|_{1 \to 1} \le Ce^{-c\rho^2t},\quad
 \|D_\rho S_t\|_{1 \to 1} \le Ct^{-1/2}e^{-c\rho^2t}.
\end{equation}
Let \(H_\sigma\) and \(G_t\) be the heat kernels of \(\mathbb{T}\) and \(\mathbb{R}^2\), respectively. By periodizing the Gaussian for \(0 < \sigma \le 1\) and using the Fourier series without the constant term for \(\sigma \ge 1\), we obtain
\[
 \|H_\sigma-1\|_1+\sqrt{\sigma}\|\nabla H_\sigma\|_1 \le Ce^{-c\sigma}.
\]
On this subspace, \(S_t\) is convolution with \((H_{\rho^2t}-1)G_t\). Taking \(\sigma = \rho^2t\) and using \(\|G_t\|_1 = 1\) and \(\|\nabla G_t\|_1 \le Ct^{-1/2}\) proves~\eqref{eq:heat}.

Integrating \(\partial_t S_t w = S_t L_\rho w\) and using~\eqref{eq:heat} at infinity, we obtain
\[
 w = -\int_0^\infty S_t L_\rho w dt,\quad
 \|D_\rho w\|_1 \le C\|L_\rho w\|_1\int_0^\infty t^{-1/2}e^{-c\rho^2t}dt \le C_K/\rho.
\]
The integrable bound justifies differentiation in the sense of distributions. An exhaustion of \(\{Y > 0,V < 0\}\) by relatively compact Lipschitz domains gives a common diagonal subsequence for the three functions.
\end{proof}

\subsection{The inverse image of a neighborhood of the boundary cycle}

\begin{proposition}\label{pr:tight}
For \(Q = \mathbb{T}\times K\) with \(K\) a compact rectangle in \(\{Y > 0,YV < 3\}\), we have
\begin{equation}\label{eq:tight}
 \lim_{A_0 \to \infty}\limsup_{\rho \to \infty}
 |\{(X_0,U) \in Q : (\tau'\circ F)(X_0,U) < -A_0\}| = 0.
\end{equation}
\end{proposition}

\begin{proof}
Fix an open rectangle \(E\) with compact closure in \(\{Y > 0,V < 0\}\) and let \(Q_\rho\) be a median of \(u_0\) on \(B_E\). It suffices to bound \(Q_\rho\). If \(Q_\rho\) is unbounded, we shall find, for almost every \(U \in E\), circles in two independent lattice directions along which a subsequence of \(D_{\mathbb{C}}F\) converges in \(L^1\) to the same matrix \(B(U)\). Preservation of the logarithmic two-form gives \(\det B(U) = 1\), whereas integration of \(F^*\eta_{2,*}\) along the two circles gives \(\rank B(U) \le 1\).

\emph{Reduction to a single rectangle.} A bound for \(Q_\rho\) gives a bound for \(\int_{B_E}|u_0|\) by~\eqref{eq:median}. Enlarge the rectangle defining \(Q\) to a domain \(K\) as in Lemma~\ref{le:layers} with \(B_E\cup Q \subset B_K\). Any median \(m\) on \(B_K\) satisfies
\[
 |B_E|\cdot|m| \le \int_{B_E}|u_0|+\int_{B_K}|u_0-m|.
\]
Applying~\eqref{eq:median} on \(B_K\), we obtain a bound for \(\int_{B_K}|u_0|\). For \(A_0 > 4\) we have \(u_0 > \sqrt{A_0}\) wherever \(\tau'\circ F < -A_0\), which gives~\eqref{eq:tight}.

\emph{Convergence on circles.} Suppose that \(Q_\rho \to \infty\) along a subsequence. By~\eqref{eq:median}, \(u_0/Q_\rho \to 1\) in \(L^1(B_E)\). For \(i = 1,2\), the inequality \(0 \le u_i \le C(1+u_0)\) bounds the \(L^1\) norms of \(u_i/Q_\rho\), hence also their medians. By~\eqref{eq:median} the \(L^1\) distance of each of these functions from its median tends to zero. Passing to a subsequence gives
\[
 u_i/Q_\rho \to c_i\quad\text{in }L^1(B_E)\quad (i = 0,1,2),\quad c_0 = 1,
\]
where the \(c_i\) are constants. Fix a basis \(m_1,m_2\) of \(M\) and use \(\eta_{2,*}\) on the target. By Lemma~\ref{le:average}, \(J_{\rho,m_h}/Q_\rho \to 0\) in \(L^1(B_E)\) for \(h = 1,2\).

Pass to a common subsequence for which the \(L^1(B_E)\) errors in these limits and in Lemma~\ref{le:compact} are summable. For fixed \(U\), the circles in the direction \(m_h\) are parametrized by \(\mathbb{T}/(\mathbb{R}m_h/\mathbb{Z}m_h)\). By Fubini's theorem, for almost every \(U \in E\) all these convergences hold in \(L^1\) on almost every circle over \(U\) in both directions.

Fix such a \(U\) and one such circle in each direction. On the circle in direction \(m_h\), \(J_{\rho,m_h}\) is constant, so \(J_{\rho,m_h}/Q_\rho \to 0\). Moreover, \(u_i/Q_\rho \to c_i\) uniformly on this circle, since its oscillation is at most
\[
 \frac{|m_h|}{\rho Q_\rho}\int_0^1 |\rho\partial_{X_0}u_i(X_0+\lambda m_h,U)|d\lambda \to 0.
\]

Since \(u_0/Q_\rho \to 1\) uniformly on the circle and \(Q_\rho \to \infty\), its image lies in \(r > 2/(1-\delta)\) for all sufficiently large \(\rho\) in this subsequence. Thus \(u_j = \ell_j\circ F\) on the circle for \(j = 0,1,2\). Evaluating \(\varphi\) on the image, we obtain
\[
 \delta(\sin(k\varphi),\cos(k\varphi))
 = \left(\frac{u_1}{u_0}-1,\frac{u_2}{u_0}-1\right) \to (c_1-1,c_2-1).
\]
Hence \(\varphi\) converges uniformly modulo \(\log a\) to a value \(\varphi_*\) independent of the circle. Choose a representative of \(\varphi_*\) and lift \(\varphi\) to an interval of length less than \(\log a\) about it. In the resulting sector, \(r\circ F = u_0\) and \(U' = r(e^\varphi,-e^{-\varphi})\) give, uniformly on the circle,
\begin{equation}\label{eq:direction}
 U'/Q_\rho \to U_* = (e^{\varphi_*},-e^{-\varphi_*}).
\end{equation}

\emph{The Jacobian matrix.} Choose \(j = 1\) or \(2\) so that \(d\ell_0,d\ell_j\) are independent at \(U_*\). Indeed, in the coordinates \(r,\varphi\) the two Jacobian determinants are \(\delta k r\cos(k\varphi)\) and \(-\delta k r\sin(k\varphi)\). Write \(D\ell\) for the Jacobian matrix of \((\ell_0,\ell_j)\) with respect to \(Y',V'\).

Shrinking the sector if necessary, we may assume that \((D\ell)^{-1}\) is bounded there. In this sector \(U'\) is single-valued and \(X'_0\) is defined up to translations by \(M\). Along the circle the chain rule gives
\[
 \partial_U U' = (D\ell(U'))^{-1}
 \begin{pmatrix}\partial_Uu_0\\
 \partial_Uu_j\end{pmatrix},
 \quad \rho\partial_{X_0} U' = (D\ell(U'))^{-1}
 \begin{pmatrix}\rho\partial_{X_0}u_0\\
 \rho\partial_{X_0}u_j\end{pmatrix}.
\]
By homogeneity, \(D\ell(U') = D\ell(U'/Q_\rho)\). Therefore \((D\ell(U'))^{-1} \to (D\ell(U_*))^{-1}\) uniformly by~\eqref{eq:direction}. Using the convergence of the derivatives on the circle we obtain in \(L^1\)
\begin{equation}\label{eq:mat}
 \partial_U U' \to B(U) = (D\ell(U_*))^{-1}
 \begin{pmatrix}B_0(U)\\
 B_j(U)\end{pmatrix},
 \quad \rho\partial_{X_0}U' \to 0.
\end{equation}
In the holomorphic coordinates \(X_0+i\rho U\) and \(X'_0+i\rho U'\), the Cauchy--Riemann equations give
\[
 D_{\mathbb{C}}F = \partial_{X_0}X'_0+i\rho\partial_{X_0}U'
 = \partial_U U'+i\rho\partial_{X_0}U'.
\]
Thus \(\det D_{\mathbb{C}}F \to \det B(U)\) in measure on the circle. Writing \(\Omega_i = f_i\Omega_0\) in the respective coordinates, we have \(\det D_{\mathbb{C}}F = f_1/(f_2\circ F)\) by~\eqref{eq:volpreserve}. Both coefficients tend to one by Lemma~\ref{le:bands}, since \(-t \to \infty\) on \(B_E\) and \(-t' = \rho^2r^2 \to \infty\) uniformly on the image circle. As \(B(U)\) is independent of the angular coordinate, this proves
\begin{equation}\label{eq:det}
 \det B(U) = 1\quad\text{for almost every }U \in E.
\end{equation}

\emph{The rank of the limit.} By~\eqref{eq:etaends}, \(\eta_{2,*} = -\theta_0'+O(e^{-c\sqrt{-t'}})\) in the chosen sector. By~\eqref{eq:mat} and the Cauchy--Riemann equations, the pullbacks of \(dx',du',dy',dv'\) to the circle have uniformly bounded \(L^1\) norms. Hence replacing \(\eta_{2,*}\) by \(-\theta'_0\) changes \(J_{\rho,m_h}/Q_\rho\) by \(o(1)\). Since \(-\theta'_0 = -v'dx'+y'du'\), the uniform convergence in~\eqref{eq:direction} and the \(L^1\) convergence in~\eqref{eq:mat} give
\begin{align*}
 \frac{J_{\rho,m_h}}{Q_\rho}
 &= \int_0^1 \frac{(-V',Y')}{Q_\rho}
       \cdot(\partial_{X_0}X'_0)m_h d\lambda+o(1)\\
 & \to (-U_{*,2},U_{*,1})\cdot B(U)m_h.
\end{align*}
The same matrix \(B(U)\) occurs on both circles, since \(U_*\) is fixed and the limits in Lemma~\ref{le:compact} depend only on \(U\). The left-hand side tends to zero for \(h = 1,2\). Thus the nonzero covector \((-U_{*,2},U_{*,1})\) annihilates both \(B(U)m_1\) and \(B(U)m_2\), contrary to~\eqref{eq:det}.
\end{proof}

\section{Extension across the central fiber}\label{sec:bounded}

In Lemma~\ref{le:vanish} we use Lemma~\ref{le:exclusion} for \(F^{-1}\) and Proposition~\ref{pr:tight} for \(F\) to prove the \(L^1\) convergence of \(P_\rho\) to zero. Integration by parts then gives a uniform bound for the volumes of \(G_s\). We show that the only possible limit of these graphs is the diagonal of \(P\times P\).

\subsection{Convergence of the averages over the tori}

Keep the sequence and notation of Section~\ref{sec:scale}. Take \(\eta_2 = \eta_{2,*}\) in the definitions of \(P_\rho\) and \(J_{\rho,m}\). Fix \(Q = \mathbb{T}\times K\), where \(K\) is a compact rectangle in \(\{Y > 0,0 < YV < 3\}\).

\begin{lemma}\label{le:vanish}
The covectors \(P_\rho\) converge to zero in \(L^1(Q)\).
\end{lemma}

\begin{proof}
We first show that
\begin{equation}\label{eq:smalltarget}
 \lim_{d \downarrow 0}\limsup_{\rho \to \infty}
 |\{x \in Q:\tau'(F(x)) \le d\}| = 0.
\end{equation}
Fix \(0 < d < 1 < A_0\) and choose \(0 < d_0 < \min\{2,\min_Q YV\}\). Modulo \(\langle A\rangle\), the region \(-A_0 \le \tau' \le -d\) is covered by finitely many products of \(\mathbb{T}\) with compact rectangles in \(\{Y' > 0,V' < 0\}\). On each product, apply Lemma~\ref{le:exclusion} to \(F^{-1}\) with threshold \(d_0\). Every point mapped into the projection of \(Q\) satisfies \(\tau\circ F^{-1} \ge d_0\). Hence the set of such points has measure \(O_{A_0,d}(\rho^{-2})\). We may use the same \(\rho\) since replacing \(F\) by \(F^{-1}\) preserves \(R_s\) by~\eqref{eq:opposite} and~\eqref{eq:volpreserve}.

The projection of \(Q\) has bounded multiplicity, the product measures are uniformly comparable to \(d\mu_i/\rho^2\) on these sets, and \(F^*d\mu_2 = d\mu_1\). Thus the same bound holds for the inverse image in \(Q\) of the region \(-A_0 \le \tau' \le -d\). The inverse image in \(Q\) of \(-d < \tau' \le d\) has measure at most \(Cd\) by~\eqref{eq:thinband}, with \(C\) independent of \(A_0\) and \(d\). Consequently,
\[
 \limsup_{\rho \to \infty}|Q\cap\{\tau'\circ F \le d\}|
 \le \limsup_{\rho \to \infty}|Q\cap\{\tau'\circ F < -A_0\}|+Cd.
\]
Letting \(A_0 \to \infty\) and then \(d \downarrow 0\) proves~\eqref{eq:smalltarget} by Proposition~\ref{pr:tight}.

For each primitive \(m \in M\), \eqref{eq:circle} gives
\[
 \int_Q \min\{1,|J_{\rho,m}|^2\}dX_0 dU
 \le |Q\cap\{\tau'\circ F \le d\}|+C_{\varepsilon,d,m,Q}\rho^{-2}.
\]
By~\eqref{eq:smalltarget}, the integral tends to zero. Thus \(J_{\rho,m} \to 0\) in measure. Applying~\eqref{eq:loops} to a basis of \(M\) gives \(P_\rho \to 0\) in measure, and the uniform \(L^2\) bound in Lemma~\ref{le:average} gives convergence in \(L^1(Q)\).
\end{proof}

\subsection{A uniform bound for the volumes of the graphs}

We choose a representative of \([\alpha_{1,*}]\) on \(Y_{1,s}\) whose \((1,1)\)-part is supported in \(\{1 < \tau < 2\}\), where Lemma~\ref{le:vanish} applies. We do not require this \((1,1)\)-form to be positive.

Choose a smooth nondecreasing function \(h_1\) equal to zero near \((-\infty,1]\) and to one near \([2,\infty)\). Put
\[
 \beta = d(h_1(\tau)\theta_s),\quad
 B_\rho = \beta^{1,1},\quad
 I_\rho = \int_{Y_{1,s}} B_\rho\wedge F^*\omega_{2,*}.
\]
The formula for \(\beta\) is given in the coordinates of Lemma~\ref{le:bands}. Since \(d\theta_s = -\operatorname{Im}\Omega_{1,s}\), it extends smoothly to \(Y_{1,s}\) by zero near \(D\) and by \(-\operatorname{Im}\Omega_{1,s}\) for \(\tau \ge 2\), with the convention of Section~\ref{sec:scale}. On \(Y_{1,s}\setminus D\), the form \((h_1(\tau)-1)\theta_s\), extended by zero outside the coordinate region, is a primitive of \(\beta+\operatorname{Im}\Omega_{1,s}\). Hence \([\beta] = [\alpha_{1,*}]\) by the argument in Proposition~\ref{pr:graphmix}.

\begin{lemma}\label{le:shifted-integral}
For all sufficiently small fixed \(\varepsilon > 0\) we have
\begin{equation}\label{eq:lbound}
 \left|I_\rho-\frac{R_s}{4}\right| \le C_0\rho^2+O(1),
\end{equation}
where \(C_0\) is independent of \(\varepsilon\).
\end{lemma}

\begin{proof}
For \(1 < \tau < 2\) we have
\[
 d\tau = \frac{V dy+Y dv}{\rho},\quad
 \theta_0 = \rho(V dx-Y du).
\]
Since \(h_1(\tau)d\theta_s\) has type \((2,0)+(0,2)\), only \(h_1'(\tau)d\tau\wedge\theta_s\) contributes to \(B_\rho\). By Lemma~\ref{le:bands}, up to \(o(1)\) in the coframe~\eqref{eq:flatframe} on compact subsets, \(B_\rho\) is the \((1,1)\)-part with respect to \(J_0\) of
\[
 h_1'(\tau)(V dy+Y dv)\wedge(V dx-Y du).
\]
The cross term is \(-YVh_1'(\tau)\operatorname{Im}(dz\wedge dw)\), so
\begin{equation}\label{eq:beta-model}
 B_\rho = h_1'(\tau)(-V^2dx\wedge dy+Y^2du\wedge dv)+o(1).
\end{equation}
Taking \(1 \le Y < a\) and using~\eqref{eq:thinband} on the support of \(B_\rho\) gives \(\left|\int B_\rho^2\right| \le C\rho^2\).

Put \(v_\rho = \beta^{2,0}/\Omega_{1,s}\), \(v_i = \lambda_{i,*}\) and \(w = v_2\circ F\). Apply~\eqref{eq:mix} to \(\beta,\alpha_{2,*}\) and to \(\alpha_{1,*},\alpha_{2,*}\). Subtracting, we get
\begin{align*}
 I_\rho-\int\omega_{1,*}\wedge F^*\omega_{2,*}
 &= \frac12\int(B_\rho^2-\omega_{1,*}^2)\\
 &\quad +\int (|v_\rho-w|^2-|v_1-w|^2) d\mu_1.
\end{align*}
For \(\tau \le 1\) we have \(v_\rho = 0\), and for \(\tau \ge 2\) we have \(v_\rho = -1/(2i)\). Hence \(v_\rho = v_1\) outside \(\{t_1 \le t \le 2\rho^2\}\) for all sufficiently large \(\rho\). This set has \(\mu_1\)-measure \(O(\rho^2)\) by~\eqref{eq:thinband}. On \(1 < \tau < 2\), Lemma~\ref{le:bands} and the expression for \(d\tau\wedge\theta_0\) give a uniform bound for \(v_\rho\). Since \(v_1\) and \(w\) are uniformly bounded, the last integral is \(O(\rho^2)\).

Together with~\eqref{eq:squarefixed} and~\eqref{eq:fixed}, these estimates give~\eqref{eq:lbound}. The function \(h_1\), the domain \(\{1 \le Y < a,1 \le \tau \le 2\}\) and the constant in~\eqref{eq:thinband} are independent of \(\varepsilon\). The errors in the approximations are bounded by one for \(\rho \ge \rho_0(\varepsilon)\). Thus \(C_0\) is independent of \(\varepsilon\).
\end{proof}

\begin{proposition}\label{pr:bounded}
The volumes of the graphs \(G_s\) are bounded as \(s \to 0\).
\end{proposition}

\begin{proof}
By Proposition~\ref{pr:graphmix}, it suffices to rule out a sequence \(s \to 0\) with \(R_s \to \infty\). Suppose such a sequence exists. We prove that \(I_\rho/\rho^2 \to 0\) for each sufficiently small fixed \(\varepsilon > 0\).

By~\eqref{eq:primitive} the \((1,1)\)-part of \(\Xi_\rho = d(F^*\eta_{2,*})\) is \(F^*\omega_{2,*}\). Hence
\[
 I_\rho = \int B_\rho\wedge\Xi_\rho.
\]
On the quotient by \(\langle A\rangle\) in the variables \(U = (Y,V)\), choose a finite smooth partition of unity near the support of \(h_1'(\tau)\), independent of \(\rho\). We may assume that each term lifts to a function \(\chi\) supported in a compact rectangle in \(\{Y > 0,0 < YV < 3\}\) on which the quotient map is injective. On each such rectangle, replacing \(B_\rho\) by the first term of~\eqref{eq:beta-model} gives an error \(o(\rho^2)\) in the integral by~\eqref{eq:trace}.

Put \(e_x = (1,0)\) and \(e_u = (0,1)\). By~\eqref{eq:mean-derivative} for \(\gamma = F^*\eta_{2,*}\),
\[
 \int_{\mathbb{T}}\Xi_\rho(e_u,\partial_v)dX_0 = -\partial_V(P_\rho e_u),\quad
 \int_{\mathbb{T}}\Xi_\rho(e_x,\partial_y)dX_0 = -\partial_Y(P_\rho e_x).
\]
Since \(dy = \rho dY\) and \(dv = \rho dV\), the contribution of \(\chi\) to \(I_\rho/\rho^2\) in the orientation \(dx\wedge dy\wedge du\wedge dv\) is, up to \(o(1)\),
\[
 \operatorname{covol}(M)
 \int \chi h_1'(\tau)
 \left(
 V^2\partial_V(P_\rho e_u)-Y^2\partial_Y(P_\rho e_x)
 \right)dY dV.
\]
Since \(\chi\) has compact support, integration by parts transfers both derivatives to the fixed coefficients without boundary terms. Lemma~\ref{le:vanish} now gives \(I_\rho/\rho^2 \to 0\).

Dividing~\eqref{eq:lbound} by \(\rho^2 = \varepsilon R_s\) and passing to the limit yields \(1/(4\varepsilon) \le C_0\), a contradiction since \(C_0\) is independent of \(\varepsilon\).
\end{proof}

\subsection{Limits of the graphs}\label{sec:graph}

As in the proof of Lemma~\ref{le:bands}, both contracted families \(\mathcal{P}_i\) are normal and Cohen--Macaulay. We identify their central fibers with \(P\).

\begin{lemma}\label{le:graph-limit}
Every sequence \(s_j \to 0\), \(s_j \ne 0\), has a subsequence along which \(G_{s_j}\) converges to the graph of an automorphism of \(P\) fixing \(e\).
\end{lemma}

\begin{proof}
Over a smaller closed disc the graphs \(G_{s_j}\) lie in a fixed compact subset of \(\mathcal{P}_1\times_\Delta\mathcal{P}_2\) by properness. Their volumes are bounded by Proposition~\ref{pr:bounded}. By Bishop's compactness theorem in the form of Barlet~\cite[pp.~25--26, Theorem~1 and the preceding discussion]{Barlet}, a subsequence converges to an effective analytic cycle \(Z\) of complex dimension two on \(P\times P\), with convergence of the supports.

\emph{The possible limits.} For the projections \(\pi_i\) of \(P\times P\), we have
\[
 (\pi_1)_*Z = [P],\quad (\pi_2)_*Z = [P].
\]
In a relative coordinate chart at a smooth point of the \(i\)-th central fiber, choose as test form \(\alpha^2\), where \(\alpha\) is a smooth semipositive \((1,1)\)-form supported in a compact subset of the chart, extended by zero and normalized by \(\int_P\alpha^2 = 1\). Write \(\pi_i\) also for the corresponding projection of the ambient fiber product and put \(\beta = \pi_i^*\alpha\). For a Hermitian form \(h\) on this fiber product, continuity of the integral of \(\beta^2\) follows from volume continuity for \(h\), \(h+\beta\) and \(h+2\beta\) and the identity
\[
 2\beta^2 = (h+2\beta)^2-2(h+\beta)^2+h^2.
\]
The integral of \(\alpha^2\) over each nearby fiber equals the integral of its pullback over the corresponding graph. Passing to the limit gives multiplicity one for \((\pi_i)_*Z\).

The surface \(P\) contains no compact curve, since the proper transform of such a curve would be a curve on the Inoue--Hirzebruch surface distinct from the components of the two contracted cycles~\cite[Section~2, Step~I]{Pinkham}. Thus each component of \(Z\) projects to a point or onto \(P\) in each factor. The two identities above imply that exactly one component dominates each factor, with degree and multiplicity one.

If the same component dominates both factors, both projections are finite. Indeed, a positive-dimensional fiber would contain a copy of \(P\) and hence coincide with the component. The projections are therefore isomorphisms by normality. Since every component dominates at least one factor, \(Z\) is the graph of an automorphism. Otherwise
\[
 Z = P\times\{a_2\}+\{a_1\}\times P
\]
for some \(a_i \in P\).

\emph{Exclusion of the reducible limit.} Suppose the latter case occurs. Choose two holomorphic functions on \(\mathcal{P}_1\) near \(a_1\) with an isolated common zero on \(P\) at \(a_1\). Together with \(s\) they give, after shrinking and rescaling, a finite map
\[
 \pi\colon W \to \Delta^2\times\Delta,\quad
 \pi^{-1}(0,0) = \{a_1\}.
\]
Choose \(W\) so that \(\overline{W}\) omits a smooth point of \(P\). The pullbacks of the coordinates on the polydisc form a system of parameters in the Cohen--Macaulay local ring at \(a_1\), hence a regular sequence. By the Auslander--Buchsbaum formula, \(\pi_*\mathcal{O}_W\) is free after shrinking. A frame restricts to a frame of \((\pi|_{W_s})_*\mathcal{O}_{W_s}\) for \(W_s = \pi^{-1}(\Delta^2\times\{s\})\).

Fix \(0 < r < r' < 1\) and put \(W_{s,r} = \pi^{-1}(\Delta_r^2\times\{s\})\). Choose a neighborhood of \(a_2\) in \(\mathcal{P}_2\) admitting a holomorphic embedding into a polydisc. For all large \(j\), \(\overline{F}_{s_j}\) maps \(P_{1,s_j}\setminus W_{s_j,r}\) into this neighborhood. Otherwise, by compactness, points of the graphs would converge along a subsequence to \((b_1,b_2) \in \Supp Z\) with \(b_1 \ne a_1\) and \(b_2 \ne a_2\), a contradiction.

Pull back the ambient coordinate functions of this neighborhood by \(\overline{F}_{s_j}\). On \(W_{s_j,r'}\setminus\overline{W}_{s_j,r}\) their coefficients in the chosen frame are holomorphic on \(\Delta_{r'}^2\setminus\overline{\Delta}_r^2\). By Hartogs' theorem the coefficients extend to \(\Delta_{r'}^2\). The resulting functions on \(W_{s_j,r'}\) agree with the original ones on the overlap and thus give global holomorphic functions on \(P_{1,s_j}\). They are constant by compactness and connectedness, contradicting injectivity of \(\overline{F}_{s_j}\) on the nonempty open set outside \(\overline{W}_{s_j,r'}\).

Each graph \(G_{s_j}\) contains the pair of points where the two sections through \(e\) meet the fibers over \(s_j\). Thus \((e,e) \in \Supp Z\), so the limiting automorphism fixes \(e\).
\end{proof}

\subsection{The automorphism induced on the central fiber}

\begin{lemma}\label{le:central-identity}
The automorphism in Lemma~\ref{le:graph-limit} is the identity.
\end{lemma}

\begin{proof}
Let \(g\) be the automorphism obtained along a subsequence \(s_j \to 0\). Using the product structures near the sections through \(e\), identify the resolutions there with the fixed resolution of \((P,e)\). Choose a component \(D_i\) of the exceptional cycle and put \(\nu = \operatorname{ord}_{D_i}\), with \(\nu(0) = +\infty\). We claim that for every nonzero \(f \in \mathcal{O}_{P,e}\),
\begin{equation}\label{eq:valuation}
 \nu(g^*f-f) > \nu(f).
\end{equation}

For \(s \ne 0\), \(F_s\) fixes \(D\) pointwise and acts on the conormal bundle of \(D_i\) by a scalar. This scalar is one, since \(F_s\) fixes the adjacent branch at a node pointwise. At a smooth point of \(D\) on \(D_i\) choose local coordinates in which \(D_i\) is given by \(u = 0\). Then \(F_s^*u \equiv u \pmod{u^2}\). Since \(F_s\) restricts to the identity on \(D_i\), the coefficient of \(u^{\nu(f)}\) in the pullback of \(f\) to the resolution is unchanged. Thus \(\nu(\overline{F}_s^*f-f) > \nu(f)\).

Choose a representative of \(f\) near \(e\). In the product coordinates, convergence of the supports of \(G_{s_j}\) to the graph of \(g\) implies uniform convergence of \(\overline{F}_{s_j}\) to \(g\) on a smaller compact neighborhood of \(e\) mapped by \(g\) into the domain of \(f\). On the fixed resolution the Cauchy integral formula in \(u\) shows that the coefficient of \(u^k\) in \(\overline{F}_{s_j}^*f-f\) converges to that in \(g^*f-f\). For \(0 \le k \le \nu(f)\) the former vanishes for every sufficiently large \(j\). This proves~\eqref{eq:valuation}.

By Pinkham's theorem recalled in Section~\ref{subsec:actions}, \(\Aut(P)\) is finite. Write \(g^* = 1+T\) on \(\mathcal{O}_{P,e}\) and let \(n\) be the order of \(g\). Then
\[
 0 = ((1+T)^n-1)f = nTf+\sum_{k = 2}^n\binom{n}{k}T^kf.
\]
If \(Tf \ne 0\), the first term has strictly smaller order than every other nonzero term by~\eqref{eq:valuation}. This is impossible. Hence \(g^* = 1\) on \(\mathcal{O}_{P,e}\), and \(g\) is the identity on \(P\).
\end{proof}

\begin{proof}[Proof of Theorem~\ref{th:ext}]
By Lemmas~\ref{le:graph-limit} and~\ref{le:central-identity}, the supports of \(G_s\) converge to the diagonal of \(P\times P\). Fix \(a \in P\) and a neighborhood \(U_2\) of \(a\) in \(\mathcal{P}_2\) embedded as a closed analytic subspace of a polydisc. There is a neighborhood \(U_1\) of \(a\) in \(\mathcal{P}_1\) such that \(\overline{F}_s(U_1\cap P_{1,s})\) lies in a fixed relatively compact subset of \(U_2\) for all sufficiently small \(s \ne 0\). Otherwise, by properness, points of the graphs would converge along a subsequence to \((a,b)\) with \(b \ne a\).

The pullbacks of the coordinates of the polydisc are bounded and hence extend across the central fiber by normality of \(\mathcal{P}_1\). By continuity the extensions satisfy the equations of \(U_2\), and the resulting maps agree on overlaps. Their restriction to \(P\) is the identity by convergence to the diagonal. Applying the same argument to the inverse gives an isomorphism over \(\Delta\).

Since \(\Delta\) is reduced, both arcs factor through \(B_{\mathrm{red}}\). The extended isomorphism defines a map \(u\colon(\Delta,0) \to (\mathcal{I},j(0))\) with \(p_i\circ u = b_i\). By Lemma~\ref{le:torelli}, \(u = j\circ b_1\). Hence \(b_2 = b_1\) and the extended isomorphism is the identity. Thus \(F_s\) is the identity off \(D\) and hence everywhere.
\end{proof}

\section{The homology of the link and the smoothing components}\label{sec:boundary}

Theorem~\ref{th:full} distinguishes the smoothing components of a fixed labeled deformation type \(\sigma\) by the characters \(\xi_C\). Although their Milnor fibers are diffeomorphic by Theorem~\ref{th:main}, we show that the inclusions of the link into these fibers induce homomorphisms on first homology with distinct kernels.

\subsection{The first homology group of the Milnor fiber}

For \(C \in \mathcal{C}_\sigma\), let \(F_C\) be a Milnor fiber and put
\[
 K_C = \ker\left(H_1(M_V,\mathbb{Z}) \to H_1(F_C,\mathbb{Z})\right).
\]
We identify \(\partial F_C\) with \(M_V\) by the trivialization near the central fiber in Section~\ref{sec:compact}. Two such trivializations agreeing at \(0\) induce the same identification on homology. Since \(C^s\) is connected, parallel transport in the family of Milnor fibers with boundary makes \(K_C\) independent of the choice of fiber.

Recall from~\eqref{eq:link} that \(T = M/(A-1)M\) is the torsion subgroup of \(H_1(M_V,\mathbb{Z})\). To distinguish the kernels \(K_C\), we first show that \(T\) maps onto \(H_1(F_C,\mathbb{Z})\).

\begin{proposition}\label{pr:homology}
The homomorphism induced by \(\partial F_C \hookrightarrow F_C\) restricts to a surjection
\[
 T \to H_1(F_C,\mathbb{Z}) \simeq \Hom(I_\sigma,\mathbb{Q}/\mathbb{Z}).
\]
\end{proposition}

\begin{proof}
Choose a marking of the compactified fiber. By~\eqref{eq:complement} and~\eqref{eq:relative}, we have an exact sequence
\begin{equation}\label{eq:mil}
 L \to R^\vee \to H_1(F_C,\mathbb{Z}) \to 0,
\end{equation}
where the first map is \(\ell \mapsto ((\ell,D_i))_i\). For this cokernel, see Gross, Hacking and Keel~\cite[Theorem~1.8]{GHK} and the discussion of the homology sequence of the pair in Hacking and Keating~\cite[Theorem~2.5]{HK}.

A transverse disc to \(D_i\) represents the element of \(R^\vee\) dual to \([D_i]\). Its boundary is a meridian of \(D_i\), whose class in \(H_1(M_V,\mathbb{Z})\) lies in \(T\) by~\eqref{eq:plumb}. These meridians generate \(H_1(F_C,\mathbb{Z})\) by~\eqref{eq:mil}. Hence \(T \to H_1(F_C,\mathbb{Z})\) is surjective.

Since \(R^{\mathrm{sat}}\) is primitive and \(L\) is unimodular, the image of \(L\) in \(R^\vee\) is \((R^{\mathrm{sat}})^\vee\). Dualizing \(0 \to R \to R^{\mathrm{sat}} \to I_\sigma \to 0\) gives
\[
 H_1(F_C,\mathbb{Z}) \simeq R^\vee/(R^{\mathrm{sat}})^\vee
 \simeq \Ext^1_{\mathbb{Z}}(I_\sigma,\mathbb{Z})
 \simeq \Hom(I_\sigma,\mathbb{Q}/\mathbb{Z}).
\]
\end{proof}

\subsection{The action of translations on the link}

By Pinkham's formula (Lemma~\ref{le:action}), a translation changes a lift of a generator of \(H_1(M_V,\mathbb{Z})/T\) by an explicitly determined element of \(T\). We use this formula to compare the kernels \(K_C\), following the argument of Park and Shin~\cite[Lemma~7.3 and the proof of Lemma~7.7]{PS}.

Choose a lift \(\ell\) of the generator corresponding to \(A\) in~\eqref{eq:link} and put \(S_C = K_C\cap T\). By Proposition~\ref{pr:homology}, the inclusion of the boundary identifies \(T/S_C\) with \(H_1(F_C,\mathbb{Z})\). Let \(c_C \in T/S_C\) correspond to the negative of the image of \(\ell\). For any representative \(t_C \in T\) of \(c_C\), we have
\begin{equation}\label{eq:kernel}
 K_C = S_C+\mathbb{Z}(\ell+t_C).
\end{equation}
Indeed, \(\ell+t_C\) lies in \(K_C\) and maps to a generator of \(H_1(M_V,\mathbb{Z})/T\). Conversely, \(K_C\cap(\ell+T) = \ell+t_C+S_C\) determines \(c_C\) once \(\ell\) is fixed. Replacing \(\ell\) by \(\ell+t\) for \(t \in T\) replaces \(c_C\) by \(c_C-[t]\). Reversing the generator and taking the lift \(-\ell\) replaces \(c_C\) by \(-c_C\).

More generally, every subgroup \(K \subset H_1(M_V,\mathbb{Z})\) with \(K\cap T = S_C\) and \(K+T = H_1(M_V,\mathbb{Z})\) has the form \(S_C+\mathbb{Z}(\ell+t)\) for a unique class \([t] \in T/S_C\). Thus \(T/S_C\) acts simply transitively on these subgroups by translation of \([t]\). This is the rank-one case of the action considered by Looijenga and Wahl~\cite[\S 6.2]{LW}. We prove in Corollary~\ref{co:kernel} that each such subgroup occurs as the kernel for exactly one smoothing component of type \(\sigma\).

\begin{lemma}[{Pinkham~\cite[p.~308, Corollary~(2)]{Pinkham}}]\label{le:action}
Let \(\widetilde{v} \in (A-1)^{-1}M\) represent \(v \in (A-1)^{-1}M/M\). The corresponding automorphism of \(P\) fixes \(T\) pointwise and sends \(\ell\) to \(\ell+[(1-A)\widetilde{v}]\) in \(H_1(M_V,\mathbb{Z})\).
\end{lemma}

\begin{proof}
As in the proof of Lemma~\ref{le:translation}, conjugation by the translation \((z,w) \mapsto (z,w)+\widetilde{v}\) on the universal cover fixes \(M\) pointwise and sends \((0,A)\) to \(((1-A)\widetilde{v},A)\) in \(M\rtimes\langle A\rangle\). Abelianization gives the formula for the class of \((0,A)\), hence for every lift \(\ell\) since any two lifts differ by an element of \(T\).
\end{proof}

\begin{corollary}\label{co:kernel}
The subgroup \(S_C\) is independent of \(C \in \mathcal{C}_\sigma\). Denote it by \(S_\sigma\). For the chosen lift \(\ell\), the map
\[
 \mathcal{C}_\sigma \to T/S_\sigma,\quad C \mapsto c_C
\]
is bijective. In particular, for \(C_1,C_2 \in \mathcal{C}_\sigma\), we have \(C_1 = C_2\) if and only if \(K_{C_1} = K_{C_2}\), and \(\#\mathcal{C}_\sigma = |H_1(F_C,\mathbb{Z})|\).
\end{corollary}

\begin{proof}
Let \(g\) be an automorphism of \(P\) induced by a translation. We first show that \(K_{g_B(C)} = g_*K_C\). Use the product trivialization of Section~\ref{sec:compact} on a collar of the link. Since \(g\) preserves the levels of \(t\) on the central fiber, the induced isomorphism on nearby fibers maps the middle level of the source collar into the target collar. Projection to the middle level gives maps of \(M_V\) which converge uniformly to \(g|_{M_V}\) as the parameter tends to \(0\). For sufficiently small parameters they are therefore homotopic to \(g|_{M_V}\). By~\eqref{eq:complement}, we may compute \(K_C\) using the inclusion of this level into \(Y_b\setminus D\). The isomorphism \(Y_b\setminus D \to Y_{g_B(b)}\setminus D\) gives the asserted equality.

By Theorem~\ref{th:main}, the translations act transitively on \(\mathcal{C}_\sigma\). Since they fix \(T\) pointwise by Lemma~\ref{le:action}, the subgroup \(K_C\cap T\) is independent of \(C\). Denote it by \(S_\sigma\).

If \(g\) corresponds to \(v\) as in Lemma~\ref{le:action}, then~\eqref{eq:kernel} gives
\[
 c_{g_B(C)} = c_C+[(1-A)\widetilde{v}] \quad\text{in } T/S_\sigma.
\]
Since \(1-A\) induces an isomorphism \((A-1)^{-1}M/M \simeq T\), the map \(C \mapsto c_C\) is surjective. Both sets have cardinality \(|I_\sigma|\) by Proposition~\ref{pr:homology} and Corollary~\ref{co:count}. Thus \(C \mapsto c_C\) is bijective, and~\eqref{eq:kernel} shows that \(K_C\) determines \(C\). This proves Theorem~\ref{main:count}.
\end{proof}

Consequently, a diffeomorphism between the Milnor fibers of distinct components of type \(\sigma\) cannot induce the identity on \(H_1(M_V,\mathbb{Z})\) under the given boundary identifications.

\section{The discriminant complement and the period domain}\label{sec:quotient}

Fix a smoothing component \(C\) of labeled deformation type \(\sigma\) and choose a character \(\Phi_0\) of \(L\) extending \(\xi_C\) and trivial on \(\Lambda\). For all sufficiently large \(H\), Theorem~\ref{th:full} and~\eqref{eq:log} identify \(\widetilde{U}_H(C)\) with \(W_{H,\xi_C}^o \simeq \mathcal{D}_H^o/\Lambda\). Consider the two maps
\[
 \mathcal{D}_H^o/\Lambda \to \mathcal{D}_H^o/\Lambda^\vee,\quad
 \mathcal{D}_H^o/\Lambda \to U_H(C).
\]
The first is induced by restriction of the extended period to \(\Lambda\), and the second by the projection \((b,m) \mapsto b\). We compute the degree of the first map and use the second to determine the monodromy on \(H_2(F_C,\mathbb{Z})\).

\subsection{The degree of the period map}

By~\eqref{eq:exp}, \(T_H^o \simeq \mathcal{D}_H^o/\Lambda^\vee\), so the first map is the period map \(q_C\).

\begin{corollary}\label{co:degree}
The degree of \(q_C\) is
\[
 |\Lambda^\vee/\Lambda| = \frac{|\det Q_D|}{|I_\sigma|^2}.
\]
\end{corollary}

\begin{proof}
The group \(\Lambda^\vee/\Lambda\) acts simply transitively on each fiber of \(q_C\) by translation. Since \(L\) is unimodular and \(R^{\mathrm{sat}}\) and \(\Lambda\) are primitive orthogonal complements, restriction to each of them gives
\[
 |\Lambda^\vee/\Lambda| = [L:R^{\mathrm{sat}}+\Lambda] = |\det R^{\mathrm{sat}}|.
\]
The formula follows from \(|\det Q_D| = [R^{\mathrm{sat}}:R]^2|\det R^{\mathrm{sat}}|\).
\end{proof}

\subsection{Changing the marking}

An element \(g \in \Gamma\) acts on markings by \(m \mapsto m\circ g^{-1}\). On \(\Lambda_{\mathbb{C}}\) the group \(\Lambda\rtimes\Gamma\) acts by \((v,g)z = v+gz\).

\begin{theorem}\label{th:group}
For all sufficiently large \(H\) there are compatible analytic isomorphisms
\[
 \widetilde{U}_H(C) \simeq \mathcal{D}_H^o/\Lambda,\quad
 U_H(C) \simeq \mathcal{D}_H^o/(\Lambda\rtimes\Gamma).
\]
\end{theorem}

\begin{proof}
The first isomorphism sends \((b,m)\) to \(z+\Lambda\), where \(\Phi_{b,m} = \Phi_z\). Since \(g \in \Gamma\) fixes each \([D_i]\), we have \(ga-a \in \Lambda\) for all \(a \in L\). Hence \(\Phi_0\circ g = \Phi_0\), so \(\Phi_{gz} = \Phi_z\circ g^{-1}\). Thus the first isomorphism is \(\Gamma\)-equivariant. Taking the quotient by \(\Gamma\) gives the second. Both isomorphisms are compatible with the inclusions for increasing \(H\) since \(\Phi_0\) is independent of \(H\).
\end{proof}

The action of \(\Lambda\rtimes\Gamma\) is free since the linear part of an element fixing \(z\) fixes the corresponding marking. It is properly discontinuous as well. Indeed, let \(K \subset \mathcal{D}_H^o\) be compact. If \((v,g)K\cap K \ne \emptyset\), only finitely many \(g\) are possible since \(\Gamma\) acts by deck transformations on \(\mathcal{D}_H^o/\Lambda\). For each such \(g\), the set \((K-gK)\cap\Lambda\) is finite. By Lemma~\ref{le:deck}, changing \(\Phi_0\) changes the first isomorphism by a translation in \(\Lambda^\vee/\Lambda\).

\subsection{The topology of the discriminant complement}

Write \(G = \Lambda \rtimes \Gamma\) and recall the complement of the affine root hyperplanes
\[
 \mathcal{D}^o = (\Lambda_{\mathbb{R}}+i\mathcal{K})\setminus
 \bigcup_{\alpha \in \mathcal{R}, k \in \mathbb{Z}}\{z:(z,\alpha) = k\}.
\]
The lattice \(Q\) in Hacking and Keating~\cite[Conjecture~1.7]{HK} is our \(\Lambda\). With their definition of \(\operatorname{Adm}\) in terms of the full generic ample cone~\cite[Section~2.2.1, before Theorem~2.5]{HK}, we have \(\operatorname{Adm} = \Gamma\). We take the closure of the generic ample cone in the positive cone before intersecting with \(\Lambda_{\mathbb{R}}\), since every ample class pairs positively with each \(D_i\). The resulting intersection has nonempty relative interior \(\mathcal{K}\) and determines the generic ample cone by Friedman~\cite[Lemma~5.8]{Fr}. Thus an isometry fixing the boundary classes preserves \(\mathcal{K}\) if and only if it preserves the generic ample cone.

\begin{corollary}\label{co:homotopy}
For all sufficiently large \(H\), the space \(U_H(C)\) is homeomorphic to \(\mathcal{D}^o/G\). The complement of the discriminant in a sufficiently small ball in \(C\) has the homotopy type of this quotient.
\end{corollary}

\begin{proof}
For \(y \in \mathcal{K}\) put \(a(y) = h(2\pi y)\). Multiplying \(y\) by a positive scalar preserves the complement of the hyperplanes, since \((x+iy,\alpha) = k\) if and only if \((x,\alpha) = k\) and \((y,\alpha) = 0\). For \(H \ge 0\) put
\[
 f_H(x+iy) = x+i\left(1+\frac{H}{a(y)}\right)y.
\]
By homogeneity, \(a(\operatorname{Im} f_H(x+iy)) = a(y)+H\). Since \(a\) is continuous and \(\Gamma\)-invariant, \(f_H\) is a \(G\)-equivariant homeomorphism from \(\mathcal{D}^o\) to \(\mathcal{D}_H^o\), with inverse given by the same formula with \(-H\) in place of \(H\). The first assertion follows from Theorem~\ref{th:group}.

For \(H' > H\), the restriction of \(f_{H'-H}\) to \(\mathcal{D}_H^o\) is a homotopy inverse of the inclusion \(\mathcal{D}_{H'}^o \subset \mathcal{D}_H^o\). Indeed, \(f_{t(H'-H)}\), \(0 \le t \le 1\), preserves both domains and gives the required equivariant homotopies. By the compatibility in Theorem~\ref{th:group}, the inclusion \(U_{H'}(C) \subset U_H(C)\) is a homotopy equivalence for \(H\) sufficiently large.

Let \(\mathcal{U}_r\) be the intersection of \(C^s\) with the open ball of radius \(r\) about \(0\) in a local embedding. By the radial trivialization in Section~\ref{subsec:labeled}, the inclusions \(\mathcal{U}_{r'} \subset \mathcal{U}_r\) are homotopy equivalences for all sufficiently small \(0 < r' < r\). Fix \(H\) as above. By Proposition~\ref{pr:cover}, for each sufficiently small \(r\) we can choose \(H' > H\) and then \(r' < r\) so that
\[
 \mathcal{U}_{r'} \subset U_{H'}(C) \subset \mathcal{U}_r \subset U_H(C).
\]
Each composite of two successive inclusions is a homotopy equivalence. The middle inclusion therefore has both a left and a right inverse in the homotopy category. Hence \(\mathcal{U}_r\) is homotopy equivalent to \(U_{H'}(C)\), as required.
\end{proof}

Together with Proposition~\ref{pr:cover} and Theorem~\ref{th:group}, this proves Theorem~\ref{main:period}.

\subsection{Monodromy on a smoothing component}

Gross, Hacking and Keel~\cite[Theorem~5.15]{GHK} showed that for a family of anticanonical pairs of the given type the image of monodromy on the Picard group is contained in \(\Gamma\). They constructed an analytic family for which equality holds. We prove equality for the compactified family over \(U_H(C)\) for every \(C \in \mathcal{C}_\sigma\). Hacking and Keating~\cite[following Remark~1.8]{HK} anticipated the action of \(\Lambda\rtimes\Gamma\) on \(H_2(F_C,\mathbb{Z})\). We determine this action explicitly and prove that it is faithful (Proposition~\ref{pr:h2}).

In Section~\ref{sec:boundary}, translations on \(\mathbb{H}\times\mathbb{C}\) induce an action of \((A-1)^{-1}M/M\) on the set of components \(\mathcal{C}_\sigma\). Translation by \(v \in \Lambda\) on \(\mathcal{D}_H^o\) preserves the extended period by~\eqref{eq:log} and hence fixes the corresponding marked point over \(U_H(C)\).

Fix \(b \in U_H(C)\) and a lift \(z \in \mathcal{D}_H^o\). In a product of loops we traverse the right factor first. For a loop \(\beta\) at \(b\), define \(\delta(\beta)\) to be the unique \(u \in \Lambda\rtimes\Gamma\) such that the lift of \(\beta\) starting at \(z\) ends at \(u^{-1}z\).

\begin{corollary}\label{co:pi}
There is an exact sequence
\[
 1 \to \pi_1(\mathcal{D}_H^o,z) \to \pi_1(U_H(C),b)
 \xrightarrow{\delta} \Lambda\rtimes\Gamma \to 1.
\]
Under the identification \(m_z\colon L \to \operatorname{Pic}Y_b\) determined by \(z\), the monodromy on \(\operatorname{Pic}Y_b\) is the composite of \(\delta\) with the projection onto \(\Gamma\).
\end{corollary}

\begin{proof}
The lift of \(\beta_1\beta_2\) ends at \(\delta(\beta_2)^{-1}\delta(\beta_1)^{-1}z\), so \(\delta\) is a homomorphism. The exact sequence follows from the connected regular covering \(\mathcal{D}_H^o \to U_H(C)\) of Theorem~\ref{th:group}.

For \(w \in \mathcal{D}_H^o\), write \((b',m_w)\) for its image in \(\widetilde{U}_H(C)\). The equivariance in Theorem~\ref{th:group} gives
\begin{equation}\label{eq:markchange}
 m_{v+gw} = m_w\circ g^{-1}.
\end{equation}
If \(\delta(\beta) = u = (v,g)\), parallel transport along \(\beta\) takes \(m_z\) to \(m_{u^{-1}z} = m_z\circ g\), proving the assertion.
\end{proof}

The homotopies in the proof of Corollary~\ref{co:homotopy} show that \(\mathcal{D}_H^o \subset \mathcal{D}^o\) induces an isomorphism on fundamental groups. For small \(r\), the same holds for \(\mathcal{U}_r \subset U_H(C)\), up to change of base point.

Engel and Friedman~\cite[Theorem~0.5(ii)]{EF} computed the monodromy on \(H_2(Y_b\setminus D,\mathbb{Z})\) for a Type~III degeneration. We compute it for every loop in \(U_H(C)\). Since \(Y_b\setminus D\) deformation retracts onto \(Y_b\setminus\operatorname{int}N(D)\), the diffeomorphism in~\eqref{eq:complement} identifies this homology group with \(H_2(F_C,\mathbb{Z})\) compatibly with parallel transport. By~\eqref{eq:relative}, we have
\[
 0 \to \mathbb{Z}\gamma \to H_2(Y_b\setminus D,\mathbb{Z})
 \to m_z(\Lambda) \to 0.
\]
The homology class \(\gamma\) of a torus about a node is invariant under parallel transport since the family is a product near \(D\). It remains to determine how transport changes a lift of a class in \(m_z(\Lambda)\).

\begin{proposition}\label{pr:h2}
In a suitable splitting \(H_2(F_C,\mathbb{Z}) = \mathbb{Z}\gamma\oplus\Lambda\), a loop with image \((v,g)\) under \(\delta\) acts by
\[
 (n,a) \mapsto (n-(v,ga),ga).
\]
In particular, the image of monodromy on \(H_2(F_C,\mathbb{Z})\) is isomorphic to \(\Lambda\rtimes\Gamma\).
\end{proposition}

\begin{proof}
For \(w \in \mathcal{D}_H^o\) over \(b'\) and \(a \in \Lambda\), let \(s_w(a)\) be the lift of \(m_w(a)\) satisfying
\begin{equation}\label{eq:liftperiod}
 \frac{1}{b_0}\int_{s_w(a)}\Omega_{b'} = (w,a).
\end{equation}
By~\eqref{int} and~\eqref{eq:log}, the normalized integral of any lift differs from \((w,a)\) by an integer. By~\eqref{eq:normalize}, adding \(\gamma\) increases the normalized integral by one. Thus~\eqref{eq:liftperiod} defines a unique additive splitting. On \(\mathcal{D}_H^o\) these splittings are preserved by parallel transport, since the integer difference for any locally constant lift is continuous and hence locally constant.

Let \(\delta(\beta) = u = (v,g)\). Transport along \(\beta\) takes \(s_z(a)\) to \(s_{u^{-1}z}(a)\), which lifts \(m_z(ga)\) by~\eqref{eq:markchange}. Since \(u^{-1}z = g^{-1}(z-v)\), equation~\eqref{eq:liftperiod} gives
\[
 s_{u^{-1}z}(a)-s_z(ga) = ((g^{-1}(z-v),a)-(z,ga))\gamma = -(v,ga)\gamma.
\]
This gives the formula in the splitting defined by \(s_z\).

If \((v,g)\) acts trivially, then \(g\) fixes both \(\Lambda\) and \(R\) pointwise. Hence \(g = 1\) since \(R+\Lambda\) has finite index in \(L\). Now \((v,a) = 0\) for every \(a \in \Lambda\), so \(v = 0\) by nondegeneracy. The last assertion follows from Corollary~\ref{co:pi}.
\end{proof}

\section{Examples}\label{sec:octagon}

We return to the cusp \((V,0)\) in the introduction. The exceptional cycle of its dual is
\[
 D = D_0+\cdots+D_7,\quad D_0^2 = -3,\quad D_i^2 = -2\quad (1 \le i \le 7).
\]
Since \(D_0\) is the unique component of \(D\) of square \(-3\), the two cyclic labelings starting at \(D_0\) differ by reversal. We determine the labeled deformation types and their lattices \(\Lambda\) to count the smoothing components and describe the configurations of rational double points on each.

\subsection{The two labeled deformation types}

Let \((Y,D)\) be an anticanonical pair with this cycle and let \(\sigma\) be its labeled deformation type. Following Friedman~\cite[Example~9.21]{Fr}, we consider the embedding of \(A_7\) in \([D]^\perp\). Put \(A = \sum_{i = 1}^7\mathbb{Z}[D_i]\) and \(N = [D]^\perp \subset L\). Since \(D^2 = -1\), \(D\cdot D_i = 0\) for \(i \ge 1\) and \([D_0] = [D]-\sum_{i = 1}^7[D_i]\), we have orthogonal decompositions
\begin{equation}\label{eq:octagon-split}
 L = \mathbb{Z}[D] \oplus N,\quad R = \mathbb{Z}[D] \oplus A,\quad A \simeq A_7,
\end{equation}
where \(A_7\) is negative definite. The lattice \(L\) is unimodular of signature \((1,10)\) since \(Y\) is rational and \(K_Y^2 = -1\). Thus \(N\) is unimodular of signature \((1,9)\). It is even since \([D] = -K_Y\) is characteristic.

Let \(S = N\cap A_{\mathbb{Q}}\). By~\eqref{eq:octagon-split}, \(R^{\mathrm{sat}} = \mathbb{Z}[D]\oplus S\), so
\[
 [S:A]^2 |\det S| = 8,\quad I_\sigma = S/A.
\]
Thus \([R^{\mathrm{sat}}:R] = [S:A]\) is one or two according as \(R\) is primitive or imprimitive in \(L\).

\begin{lemma}\label{le:octagon-existence}
Both indices occur for anticanonical pairs with the given cycle.
\end{lemma}

\begin{proof}
We use the toric model in Simonetti~\cite[Remark~2.7, Figure~1 and the proof of Corollary~2.8]{Sim}. Blow up the four nodes of the toric boundary of \(\mathbb{P}^1\times\mathbb{P}^1\), then one smooth point of the new boundary on each exceptional curve. Let \(H_0,H_1\) be the ruling classes and \(E_i,F_i\) the classes of the total transforms of the first and second exceptional curves over the \(i\)-th node, \(0 \le i \le 3\). Denote the eight boundary \((-2)\)-curves in cyclic order by \(A_0,B_0,\ldots,A_3,B_3\) and their divisor classes by the same symbols. Then
\[
 A_i = E_i-F_i,\quad B_i = H_{i\bmod 2}-E_i-E_{i+1}
\]
with \(E_4 = E_0\). Blow up a smooth point of the boundary on \(B_0\) or \(A_0\), with exceptional class \(G\). The strict transform \(D_0\) of the chosen curve has class \(B_0-G\) or \(A_0-G\), respectively.

The torsion subgroup of \(L/R\) is \(R^{\mathrm{sat}}/R\). To compute it, eliminate the four \(F_i\) using the strict transforms of the \(A_i\), and then \(H_0,H_1\) using those of \(B_2,B_3\). In the remaining generators \(E_0,E_1,E_2,E_3,G\), the relations from \(B_0,B_1\) are the rows of
\[
 \begin{pmatrix}
 1&1&-1&-1&\delta\\
 -1&1&1&-1&0
 \end{pmatrix},\quad
 \delta =
 \begin{cases}
 1 & \text{for a blowup on }B_0,\\
 0 & \text{for a blowup on }A_0.
 \end{cases}
\]
For \(\delta = 1\) one of the maximal minors is a unit. For \(\delta = 0\) they are all even, and the first two columns have determinant \(2\). Thus a blowup on \(B_0\) gives index one and a blowup on \(A_0\) gives index two.
\end{proof}

Let \(U\) denote the hyperbolic plane.

\begin{lemma}\label{le:octagon-types}
There is exactly one labeled deformation type for each index. The lattice \(\Lambda\) is isometric to \(U\oplus\langle-8\rangle\) if \([R^{\mathrm{sat}}:R] = 1\) and to \(U\oplus\langle-2\rangle\) if \([R^{\mathrm{sat}}:R] = 2\).
\end{lemma}

\begin{proof}
By Simonetti~\cite[Theorem~3.2]{Sim}, there are two deformation types after forgetting the labels. The pairs in Lemma~\ref{le:octagon-existence} represent both types since the index is invariant under deformation and relabeling. Transporting the labels along a deformation leaves only the choice of cyclic order. It therefore suffices to find a representative of each type with an automorphism fixing \(D_0\) and reversing this order.

We use the reflection argument of Simonetti~\cite[proof of Proposition~3.1]{Sim}. Choose coordinates \(x,y\) on the two factors so that \(B_0\) and \(A_0\) are the strict transforms of \(\{y = 0\}\) and of the exceptional curve over \((0,0)\), respectively. For the blowup on \(B_0\) take \((x,y) \mapsto (x^{-1},y)\), and for the blowup on \(A_0\) take \((x,y) \mapsto (y,x)\). Both involutions lift after the four corner blowups. Since the choices of smooth centers on the prescribed boundary components form a connected family, we may choose the next four centers equivariantly. Indeed, on each invariant exceptional curve the involution interchanges the two nodes and has two fixed points away from them. For the last blowup in the first case take \(x = 1\) on \(B_0\). In the second case take the fixed point on \(A_0\) distinct from its intersection with the exceptional curve of class \(F_0\). The lifted involution reverses the cyclic order and fixes \(D_0\).

By~\eqref{eq:octagon-split}, \(\Lambda\) is the orthogonal complement of \(A \simeq A_7\) in \(N\). The description of \(\Lambda\) follows from Friedman's calculation for the primitive and imprimitive embeddings~\cite[proof of Proposition~9.22 and Remark~9.24]{Fr}.
\end{proof}

\subsection{The smoothing components}

\begin{proposition}\label{pr:octagon}
The cusp \((V,0)\) has three smoothing components, one with \([R^{\mathrm{sat}}:R] = 1\) and two with \([R^{\mathrm{sat}}:R] = 2\). The latter two are isomorphic.
\end{proposition}

\begin{proof}
By Engel and Friedman~\cite[Theorem~0.2]{EF} and Lemma~\ref{le:octagon-types}, both labeled deformation types occur. Corollary~\ref{co:count} gives one smoothing component for \([R^{\mathrm{sat}}:R] = 1\) and two for \([R^{\mathrm{sat}}:R] = 2\). The latter two are isomorphic by Theorem~\ref{th:main}.
\end{proof}

For a pair with this boundary cycle, McEwan~\cite[p.~1026, after Lemma~(3.9)]{Mc93} computed \(\pi_1(Y\setminus D) \simeq \mathbb{Z}/2\mathbb{Z}\). Abelianizing and applying~\eqref{eq:relative} and the calculation in the proof of Proposition~\ref{pr:homology}, we see that this pair has index two.

When \([R^{\mathrm{sat}}:R] = 2\), the curves \(D_1,D_3,D_5,D_7\) in Lemma~\ref{le:octagon-existence} are the strict transforms of \(B_0,B_1,B_2,B_3\) in some order. Thus
\[
 w = \frac{[D_1]+[D_3]+[D_5]+[D_7]}{2}
 = H_0+H_1-\sum_{i = 0}^3 E_i.
\]
Since the boundary classes are linearly independent, \(w \notin R\). As \(2w \in R\) and \([R^{\mathrm{sat}}:R] = 2\), the class of \(w\) generates \(I_\sigma\). By Theorem~\ref{th:full} the two values of \(\xi_C(w)\) are the two square roots of \(\eta(2w)\).

By~\eqref{eq:plumb} and~\eqref{eq:octagon-split}, \(T\) is cyclic of order eight. Let \(t\) generate \(T\) and fix a lift \(\ell\) as in~\eqref{eq:kernel}. If \([R^{\mathrm{sat}}:R] = 1\), then \(K_C = H_1(M_V,\mathbb{Z})\). If \([R^{\mathrm{sat}}:R] = 2\), then \(S_\sigma\) has index two in \(T\), so \(S_\sigma = 2T\). By Corollary~\ref{co:kernel} the two kernels are \(2T+\mathbb{Z}\ell\) and \(2T+\mathbb{Z}(\ell+t)\).

\subsection{Rational double point adjacencies}

\begin{corollary}\label{co:octagon-adj}
For \([R^{\mathrm{sat}}:R] = 1\), the only nonempty configuration of rational double points on nearby fibers is \(A_1\). For \([R^{\mathrm{sat}}:R] = 2\), the nonempty configurations on each of the two smoothing components are \(A_1\), \(A_1+A_1\) and \(A_2\).
\end{corollary}

\begin{proof}
By Engel and Friedman~\cite[Theorem~0.9]{EF}, every configuration that occurs has the Dynkin type of a good sublattice. Conversely, Corollary~\ref{co:adj} realizes each such type on every smoothing component of the prescribed oriented deformation type. Since \(D^2 = -1\), every vector of square \(-2\) in \(\Lambda\) is a root by Friedman~\cite[Theorem~9.14(ii)]{Fr}. The signature of \(\Lambda\) is \((1,2)\), so a negative definite sublattice has rank at most two.

Write \(\Lambda = U\oplus\langle-m\rangle\), with \(m = 8\) if \(R\) is primitive in \(L\) and \(m = 2\) otherwise. Let \(e,f\) be an isotropic basis of \(U\) with \(e\cdot f = 1\), and let \(g\) generate the last summand. In both cases the character
\[
 ae+bf+cg \mapsto 2^{a+b}3^c
\]
has kernel \(\mathbb{Z}(e-f)\), giving \(A_1\).

If \(m = 8\), the coordinates of a root satisfy \(ab = 4c^2-1\). Thus \(a\) is odd and \(b \equiv -a \pmod{4}\). The pairing of two roots satisfies
\[
 ab'+a'b-8cc' \equiv -2aa' \equiv 2 \pmod 4.
\]
Two simple roots of \(A_1+A_1\) or \(A_2\) would have pairing \(0\) or \(1\), respectively. This excludes both cases.

For \(m = 2\), the characters \(ae+bf+cg \mapsto 2^{a+b}\) and \(ae+bf+cg \mapsto 2^{a+b-c}\) have kernels
\[
 \mathbb{Z}(e-f)+\mathbb{Z}g,\quad
 \mathbb{Z}(e-f)+\mathbb{Z}(f+g),
\]
respectively. In each case the two generators have square \(-2\). Their intersection number is \(0\) in the first case and \(1\) in the second, giving \(A_1+A_1\) and \(A_2\), respectively.
\end{proof}

Let \(C_0\) be the component with \([R^{\mathrm{sat}}:R] = 1\). Label the two components with \([R^{\mathrm{sat}}:R] = 2\) by \(C_1,C_2\) so that \(\ell \in K_{C_1}\). Put \(\theta = \xi_{C_1}(w)\). Then \(\theta^2 = \eta(2w)\) and \(\xi_{C_2}(w) = -\theta\). The dash in the first row indicates that the half-sum defining \(w\) is not integral when \(R\) is primitive in \(L\). The degrees follow from \(|\det Q_D| = 8\) and Corollary~\ref{co:degree}.
\begin{center}
\begin{tabular}{@{}lcccc@{}}
\toprule
Component & \(\xi_C(w)\) & \(K_C\) & \(\deg q_C\) & Nonempty configurations \\
\midrule
\(C_0\) & --- & \(H_1(M_V,\mathbb{Z})\) & \(8\) & \(A_1\) \\
\(C_1\) & \(\theta\) & \(2T+\mathbb{Z}\ell\) & \(2\) & \(A_1\), \(A_1+A_1\), \(A_2\) \\
\(C_2\) & \(-\theta\) & \(2T+\mathbb{Z}(\ell+t)\) & \(2\) & \(A_1\), \(A_1+A_1\), \(A_2\) \\
\bottomrule
\end{tabular}
\end{center}

\subsection{Two further examples}\label{sec:moreexamples}

In each example the two entries give the self-intersection numbers of the components of \(D_V\). The lengths \(d = -D_V^2\) of the dual cycles are \(11\) and \(10\), respectively. For each Looijenga pair considered below, Engel and Friedman~\cite[Theorem~0.2]{EF} give a smoothing realizing its deformation type. We count the smoothing components of the labeled deformation type induced by this smoothing.

\emph{The cycle \((-3,-12)\).} Friedman and Miranda~\cite[p.~212]{FM} construct a pair with the dual cycle and compute \([R^{\mathrm{sat}}:R] = 4\) and \(\Lambda \simeq \langle 2\rangle\). By Theorem~\ref{main:count} and Corollary~\ref{co:degree}, there are four smoothing components of this labeled deformation type, each with period map of degree two. The four components are isomorphic by Theorem~\ref{main:iso}. Since \(\Gamma\) preserves the positive ray and acts faithfully on \(\Lambda\), it is trivial. There are no roots, so \(\mathcal{D}_H^o\) is a half-plane and \(U_H(C)\) is a punctured disc by Theorem~\ref{th:group}.

\emph{The cycle \((-12,-2)\).} Engel and Friedman~\cite[Example~5.15]{EF} compare two pairs with the dual cycle. Friedman~\cite[Example~4.4]{FrAmple} computes the lattice of the first pair. The values of \(([R^{\mathrm{sat}}:R],|\det\Lambda|)\) are \((1,20)\) and \((2,5)\), respectively. By Theorem~\ref{main:count} and Corollary~\ref{co:degree}, the first labeled type occurs on one component with period map of degree \(20\), and the second on two components with period maps of degree \(5\). The latter two are isomorphic by Theorem~\ref{main:iso}.

\end{document}